\documentclass[11pt,a4paper,reqno]{amsart}
\usepackage[a4paper,hmargin=0.80in,vmargin=0.78in]{geometry}
\usepackage[T1]{fontenc}
\usepackage{lmodern,esint,enumitem,needspace}
\usepackage{comment,placeins}
\usepackage[dvipsnames]{xcolor}
\usepackage{amsmath,amssymb,mathtools,amsthm,booktabs,array,microtype}
\microtypesetup{expansion=false}
\usepackage[colorlinks=true,linkcolor=blue,citecolor=blue,urlcolor=blue,backref=page,linktoc=all,bookmarksdepth=3,pdfborder={0 0 0}]{hyperref}
\newcommand{\doi}[1]{\url{https://doi.org/#1}}
\hypersetup{pdftitle={Sharp logarithmic bounds and endpoint estimates for multilinear rough singular integral operators},pdfauthor={Xi Cen}}
\DeclareRobustCommand{\Thmref}[1]{\mbox{\hyperref[#1]{Theorem~\ref*{#1}}}}
\DeclareRobustCommand{\Lemref}[1]{\mbox{\hyperref[#1]{Lemma~\ref*{#1}}}}
\DeclareRobustCommand{\Propref}[1]{\mbox{\hyperref[#1]{Proposition~\ref*{#1}}}}
\DeclareRobustCommand{\Corref}[1]{\mbox{\hyperref[#1]{Corollary~\ref*{#1}}}}
\DeclareRobustCommand{\Probref}[1]{\mbox{\hyperref[#1]{Problem~\ref*{#1}}}}
\DeclareRobustCommand{\Remref}[1]{\mbox{\hyperref[#1]{Remark~\ref*{#1}}}}
\DeclareRobustCommand{\Secref}[1]{\mbox{\hyperref[#1]{Section~\ref*{#1}}}}
\DeclareRobustCommand{\Subsecref}[1]{\mbox{\hyperref[#1]{Subsection~\ref*{#1}}}}
\DeclareRobustCommand{\Subsubsecref}[1]{\mbox{\hyperref[#1]{Section~\ref*{#1}}}}
\renewcommand{\eqref}[1]{\hyperref[#1]{\textup{(\ref*{#1})}}}
\renewcommand*{\backref}[1]{}

\renewcommand*{\backrefalt}[4]{\ifnum#1>0\space{\footnotesize\color{blue}#2}\fi}
\numberwithin{equation}{section}
\newtheorem{theorem}{Theorem}[section]
\newtheorem{lemma}[theorem]{Lemma}
\newtheorem{proposition}[theorem]{Proposition}
\newtheorem{corollary}[theorem]{Corollary}
\theoremstyle{definition}
\newtheorem{problem}{Problem}
\theoremstyle{definition}
\newtheorem{remark}[theorem]{Remark}

\makeatletter
\DeclareRobustCommand{\Fullcite}[2][]{%
  \hyper@linkstart{cite}{cite.#2}%
  \begingroup
    \def\hyper@@link[##1]##2##3##4{##4}%
    \if\relax\detokenize{#1}\relax\cite{#2}\else\cite[#1]{#2}\fi
  \endgroup
  \hyper@linkend}

\makeatother
\newcommand{\R}{\mathbb R}
\newcommand{\Z}{\mathbb Z}
\newcommand{\Sph}{\mathbb S}
\newcommand{\dd}{\,\mathrm d}
\newcommand{\one}{\mathbf 1}
\newcommand{\norm}[1]{\lVert #1\rVert}
\newcommand{\av}{\fint}
\newcommand{\LL}{L\log L}
\newcommand{\BMO}{\mathrm{BMO}}

\newcommand{\dist}{\operatorname{dist}}
\newcommand{\sgn}{\operatorname{sgn}}
\makeatletter
\g@addto@macro\normalsize{%
  \setlength{\abovedisplayskip}{3.5pt plus 1pt minus 1pt}%
  \setlength{\belowdisplayskip}{3.5pt plus 1pt minus 1pt}%
  \setlength{\abovedisplayshortskip}{2pt plus 1pt}%
  \setlength{\belowdisplayshortskip}{2.5pt plus 1pt minus 1pt}%
  \setlength{\jot}{2.5pt}%
}
\makeatother
\allowdisplaybreaks[3]
\title[Sharp logarithmic bounds and endpoint estimates]{Sharp logarithmic bounds and endpoint estimates for multilinear rough singular integral operators}
\author[X. Cen]{Xi Cen}
\address{Xi Cen, School of Science, China University of Mining and Technology-Beijing, Beijing 100083, People's Republic of China}
\email{xicenmath@gmail.com}
\date{}
\makeatletter
\renewcommand\l@section{\@tocline{1}{.25em}{0pt}{}{\bfseries}}
\renewcommand\l@subsection{\@tocline{2}{0pt}{1.5pc}{5pc}{}}
\renewcommand\l@subsubsection{\@tocline{3}{0pt}{3pc}{5.5pc}{}}
\renewcommand\subsection{\@startsection{subsection}{2}{\z@}%
  {.85\baselineskip plus .2\baselineskip minus .1\baselineskip}%
  {.22\baselineskip}%
  {\normalfont\bfseries}}
\renewcommand\subsubsection{\@startsection{subsubsection}{3}{\z@}%
  {.6\baselineskip plus .2\baselineskip minus .1\baselineskip}%
  {.14\baselineskip}%
  {\normalfont\bfseries}}
\makeatother
\begin{document}
\begin{abstract}
We resolve the remaining range of the logarithmic-power question of Dosidis, Park, and Slav\'ikov\'a~\Fullcite[Trans. Amer. Math. Soc., 2026, (1.16)]{DPS}. For arbitrary $m\ge2$ and $d\ge1$, we establish $\prod_{i=1}^m L^{p_i}\to L^p$ estimates for the principal-value multilinear rough singular integral operator $T_\Omega$ and its classical maximal truncation $T_\Omega^{*}$ under the mean-zero condition on $\Omega\in L\log L(\Sph^{md-1})$, where $1<p_i\le\infty$, $1\le p<\infty$, and $1/p=\sum_{i=1}^m1/p_i$. We obtain matching quantitative lower bounds and show that for $p<1$ even weak boundedness can fail for a fixed kernel belonging to every $L(\log L)^A$, $A\ge0$. For a fixed continuous odd kernel, the principal-value and maximal truncated operators fail the bound $(L^\infty)^m\to\BMO$. We also resolve the single-$L^1$ problem for these operators posed by Honz\'ik~\Fullcite[2026, Section~5]{Honzik} on the real line, establishing $L^1\times\prod_{i=2}^m L^{p_i}\to L^{p,\infty}$ for bounded mean-zero kernels with $1<p_i\le\infty$ $(i\ge2)$ and $1/p=1+\sum_{i=2}^m1/p_i$. At $p=1$, the sharp condition is again $L\log L$. Radial square-function averaging and local Fourier decay reduce the frequency sum to one logarithm. For the weak endpoint, cancellation-weighted logarithmic Fourier sampling combines modes of equal total frequency to obtain summable decay away from the bad intervals.
\end{abstract}
\maketitle
\tableofcontents
\medskip
\section{Introduction}\label{sec:intro}
\subsection{Background and motivations}\label{subsec:background}
The linear theory singles out $L\log L$ as a natural condition on the kernel. In the multilinear setting the problem is to determine how this condition interacts with the domain and target exponents. We first study the sharpness of $L\log L$, then the failure of $(L^\infty)^m\to\BMO$, and finally the weak estimate with exactly one $L^1$ factor. The two positive results require different ways of exploiting cancellation.

Throughout the paper, $\mathbb N\coloneqq\{1,2,\ldots\}$ and $m,d\in\mathbb N$ with $m\ge2$. For $\vec{y}\coloneqq(y_1,\ldots,y_m)\in(\R^d)^m$, let $|\vec y|\coloneqq(\sum_{i=1}^m|y_i|^2)^{1/2}$ be the Euclidean norm. Given a (possibly complex-valued) function $\Omega\in L^1(\Sph^{md-1})$, define the rough kernel, homogeneous of degree $-md$,
\begin{equation}\label{def:kernel}
 K_\Omega(\vec{y})\coloneqq\frac{\Omega(\vec{y}/|\vec{y}|)}{|\vec{y}|^{md}},\qquad \vec{y}\in\R^{md}\setminus\{0\}.
\end{equation}
Write $\sigma$ for surface measure, $|\Sph^{md-1}|=\sigma(\Sph^{md-1})$ for the surface area, and $\nu\coloneqq\sigma/|\Sph^{md-1}|$ for normalized surface measure. We write $\norm\Omega_q\coloneqq\norm\Omega_{L^q(\nu)}$ for $1\le q\le\infty$ and $\vec p\coloneqq(p_1,\ldots,p_m)$. Throughout, except in off-support estimates explicitly allowing otherwise, we impose
\begin{equation}\label{meanzero}
 \int_{\Sph^{md-1}}\Omega(\theta)\dd\nu(\theta)=0.
\end{equation}
For a Schwartz tuple $\vec f\coloneqq(f_1,\ldots,f_m)$ and $x\in\R^d$, define the radially truncated multilinear rough singular integral operator $T_{\Omega,\epsilon}$ and the associated maximal truncated singular integral operator $T_\Omega^{*}$ by
\begin{align*}
 T_{\Omega,\epsilon}(\vec f)(x)&\coloneqq\int_{|\vec y|>\epsilon}K_\Omega(\vec y)\prod_{i=1}^m f_i(x-y_i)\dd\vec y,\qquad \epsilon>0,\\
 T_\Omega^{*}(\vec f)(x)&\coloneqq\sup_{\epsilon>0}|T_{\Omega,\epsilon}(\vec f)(x)|.
\end{align*}
Here $\dd\vec y=\dd y_1\cdots\dd y_m$. The integral defining $T_{\Omega,\epsilon}$ is absolutely convergent for Schwartz tuples. The principal-value multilinear rough singular integral operator is $T_\Omega(\vec f)(x)\coloneqq\lim_{\epsilon\downarrow0}T_{\Omega,\epsilon}(\vec f)(x)$.
Park~\Fullcite[Section~1]{Park} studies the classical lower radial truncation. For finite radial sums and joint convergence we also use the doubly truncated multilinear rough singular integral operator $T_{\Omega,\epsilon,R}$ and the maximal doubly truncated singular integral operator $T_\Omega^{**}$:
\begin{align}
 T_{\Omega,\epsilon,R}(\vec f)(x)&\coloneqq\int_{\epsilon<|\vec y|<R}K_\Omega(\vec y)\prod_{i=1}^m f_i(x-y_i)\dd\vec y,\quad 0<\epsilon<R<\infty,\label{defT}\\
 T_\Omega(\vec f)(x)&=\lim_{\substack{\epsilon\downarrow0\\R\uparrow\infty}}T_{\Omega,\epsilon,R}(\vec f)(x),\label{defpv}\\
 T_\Omega^{**}(\vec f)(x)&\coloneqq\sup_{0<\epsilon<R<\infty}|T_{\Omega,\epsilon,R}(\vec f)(x)|.\label{defstar}
\end{align}
Spherical cancellation and rapid decay give \eqref{defpv} on Schwartz tuples, and both maximal operators are sublinear in each argument. Grafakos, He, Honz\'ik, and Park~\Fullcite{GHHPConv} consider the linked endpoints $R=\epsilon^{-1}$. Here the endpoints vary independently.

Whenever the outer radial limits exist, $T_{\Omega,\epsilon,R}=T_{\Omega,\epsilon}-T_{\Omega,R}$. The triangle inequality and the limit $R\uparrow\infty$ yield
\[
 T_\Omega^{*}(\vec f)\le T_\Omega^{**}(\vec f)\le2T_\Omega^{*}(\vec f).
\]
Thus, on any common domain where the outer limits exist, the maximal bounds in Lebesgue, weak Lebesgue, and Lorentz spaces are equivalent up to a factor of two. Also $|T_\Omega(\vec f)|\le T_\Omega^*(\vec f)$ when the principal value exists. We state the bounds for the classical maximum and use finite radial windows to prove joint convergence. The BMO conclusions are treated directly, since the BMO seminorm is not monotone under pointwise domination.

For general tuples, whenever the finite windows are absolutely integrable, the lower truncation is interpreted as $T_{\Omega,\epsilon}=\lim_{R\uparrow\infty}T_{\Omega,\epsilon,R}$ if this limit exists. To see how joint convergence in \eqref{defpv} implies its existence, fix $x$ where that limit exists, a lower radius $\epsilon>0$, and a tolerance $\delta>0$. By the joint Cauchy criterion, choose $a,b>0$ with $a<b$ such that any two windows with lower endpoints below $a$ and upper endpoints above $b$ have values differing by less than $\delta$. Fix $0<\epsilon_0<\min(a,\epsilon)$. For $R_1,R_2>\max(b,\epsilon)$,
\[
 T_{\Omega,\epsilon,R_1}(\vec f)(x)-T_{\Omega,\epsilon,R_2}(\vec f)(x)
 =T_{\Omega,\epsilon_0,R_1}(\vec f)(x)-T_{\Omega,\epsilon_0,R_2}(\vec f)(x).
\]
The right-hand side has modulus less than $\delta$, proving convergence at the outer endpoint. If $L$ denotes the joint limit, then for sufficiently small $\epsilon$ and sufficiently large $R$, $|T_{\Omega,\epsilon,R}(\vec f)(x)-L|<\delta$. Let $R\uparrow\infty$ to obtain $|T_{\Omega,\epsilon}(\vec f)(x)-L|\le\delta$. Thus the single truncations give the same principal value. Continuity of the finite windows permits rational endpoints in $T_\Omega^{**}$. When the outer limits exist, the identity $T_{\Omega,\epsilon}-T_{\Omega,\epsilon'}=T_{\Omega,\epsilon,\epsilon'}$ for $\epsilon<\epsilon'$ gives continuity of the lower truncations as well. At the all-infinite endpoint we specify finite windows, compactly supported tests, or principal values modulo constants as appropriate. Operator norms are defined in \Subsecref{subsec:notation}.

\smallskip
\noindent\textbf{The linear theory and critical integrability.}
In the linear setting of Calder\'on and Zygmund~\Fullcite{CZ}, for $d\ge2$ and an even real mean-zero kernel the multiplier is, up to a dimensional factor,
\[
 -\int_{\Sph^{d-1}}\Omega(\theta)\log|\theta\cdot\xi|\dd\nu(\theta),\qquad \xi\ne0.
\]
The logarithmic singularity along the equator explains why $L^1$ alone does not give a uniform multiplier bound and why $L\log L$ is the natural space for $\Omega$. Seeger~\Fullcite{Seeger} proved the weak $(1,1)$ estimate under this condition. Related limiting estimates were studied by Ding and Lai~\Fullcite{DL} under an $L^1$-Dini condition and by Qin, Wu, Xue, Yang, and Zhang~\Fullcite{QWX} for $L\log L$ kernels. The linear maximal endpoint is addressed by Lai~\Fullcite{LaiMax}.

\smallskip
\noindent\textbf{From bilinear to multilinear estimates.}
Coifman and Meyer~\Fullcite{CM} treated bilinear kernels of bounded variation on the circle, and Grafakos and Torres~\Fullcite{GT} established the regular multilinear Calder\'on--Zygmund theory. For rough kernels, the method of rotations of Diestel, Grafakos, Honz\'ik, Si, and Terwilleger~\Fullcite{DGHST} connects the problem on the line to the bilinear Hilbert transform. Using tensor wavelets, Grafakos, He, and Honz\'ik~\Fullcite{GHH} obtained the initial estimate
\[
 \norm{T_\Omega}_{L^2(\R^d)\times L^2(\R^d)\to L^1(\R^d)}\lesssim_d\norm\Omega_{L^2(\Sph^{2d-1})}.
\]
Grafakos, He, and Slav\'ikov\'a~\Fullcite{GHSL} extended this estimate to $\Omega\in L^q$ for $q>4/3$. He and Park~\Fullcite{HP} extended the range to $1<p_1,p_2\le\infty$, $1/2<p<\infty$, $1/p=1/p_1+1/p_2$, under $q>\max\{4/3,p/(2p-1)\}$. For arbitrary order, Grafakos, He, Honz\'ik, and Park~\Fullcite{GHPInitial} established the initial bound $(L^2)^m\to L^{2/m}$ for $q>2m/(m+1)$.

Grafakos, He, Honz\'ik, and Park~\Fullcite{GHHP} identified the largest open strong-type region for finite exponents when $q\ge2$. Dosidis and Slav\'ikov\'a~\Fullcite[Theorem~2 and Proposition~3]{DS} extended the result to the full range $q>1$. The open region is given by:
\begin{equation}\label{polytope}
 \sum_{i\in E}\frac1{p_i}+\frac{|E|-1}{q}<|E|,\quad \varnothing\ne E\subseteq\{1,\ldots,m\},\quad\text{and}\quad \frac1p=\sum_{i=1}^m\frac1{p_i}.
\end{equation}
The corresponding boundary obstruction is given in~\Fullcite{DS}, and Park~\Fullcite{Park} established maximal bounds and almost-everywhere convergence in the open region. If all factor exponents are finite and greater than one and $p\ge1$, then \eqref{polytope} holds for every $q>1$. The limiting logarithmic integrability condition is governed by the norm growth as $q\downarrow1$.

Dosidis, Park, and Slav\'ikov\'a~\Fullcite[Theorem~3 and (1.16)]{DPS} obtained a sufficient logarithmic power for the limiting bilinear problem and asked whether it is sharp. At $(p_1,p_2,p)=(2,2,1)$ their exponent is $3/2$, compared with the linear threshold one. Dan and Xue~\Fullcite[Theorems~1.3--1.4]{DX} have since obtained the sharp exponent one for the principal value on the line when $1<p_1,p_2,p<\infty$. For arbitrary $m\ge2$, Haar~\Fullcite[Theorem~2]{Haar} gave a sufficient exponent $1+\sum_{j=1}^{m-1}a_j$, where $a_1\ge\cdots\ge a_{m+1}$ is the decreasing arrangement of $1/p_1,\ldots,1/p_m,1/p'$, with all factor exponents finite and $p\ge1$. We show that one logarithm suffices in arbitrary dimensions and orders, also at the strong $L^1$ target and for maximal truncations.

Other approaches clarify the distinction between size and geometry of the kernel. Dan, Qin, and Xue~\Fullcite{DQX} establish estimates under a fractional directional condition on the line. Bhojak and Shrivastava~\Fullcite{BS} develop local Fourier series estimates for bilinear operators. Cao, Du, and Yabuta~\Fullcite{CDY} study the open range of sparse bounds by multi-scale methods. These results concern different hypotheses or conclusions from the sharp size condition considered here.

\smallskip
\noindent\textbf{Endpoints of the domain exponents.}
When a domain exponent equals one, the usual Calder\'on--Zygmund argument uses cancellation against differences of the kernel. Regular multilinear estimates~\Fullcite{GT} and the Dini theory of Lu and Zhang~\Fullcite{LZ} exploit this mechanism. A bounded function $\Omega$ on the sphere need not have a summable modulus of continuity. Honz\'ik~\Fullcite[Theorem~1.1]{Honzik} disproves weak boundedness when at least two domain exponents equal one. The remaining question in~\Fullcite[Section~5]{Honzik} asks what happens with precisely one $L^1$ factor.

\smallskip
\noindent\textbf{Comparison with earlier results.}
\hyperref[tab:history]{Table~\ref*{tab:history}} records selected milestones in the integrability of $\Omega$ and the endpoint theory. The two boundary questions are the limiting Orlicz condition as $q\downarrow1$ and the weak estimate with one factor in $L^1$. The latter is distinct from the strong $L^1$ target with every $p_i>1$.
\begin{table}[!htbp]
\centering
\caption{Integrability of $\Omega$ and the endpoint theory.}\label{tab:history}
\small
\setlength{\tabcolsep}{4pt}
\renewcommand{\arraystretch}{1.05}
\begin{tabular}{@{}>{\raggedright\arraybackslash}p{.235\linewidth}>{\raggedright\arraybackslash}p{.225\linewidth}>{\raggedright\arraybackslash}p{.255\linewidth}>{\raggedright\arraybackslash}p{.225\linewidth}@{}}
\toprule
Work & Hypothesis on $\Omega$ & Dimension and exponents & Conclusion \\
\midrule
\multicolumn{4}{@{}l}{\textit{Linear benchmark}}\\[2pt]
Calder\'on--Zygmund \Fullcite{CZ} (1956) & $L\log L$ & $m=1$, $d\ge2$ & Strong $L^p$, $1<p<\infty$ \\
Seeger \Fullcite{Seeger} (1996) & $L\log L$ & $m=1$, $d\ge2$ & Weak $(1,1)$ \\
\midrule
\multicolumn{4}{@{}l}{\textit{Bilinear and multilinear estimates for $q>1$}}\\[2pt]
Grafakos--He--Honz\'ik \Fullcite{GHH} (2018) & $L^2$ & $m=2$, all $d$ & $L^2\times L^2\to L^1$ \\
Grafakos--He--Slav\'ikov\'a \Fullcite{GHSL} (2020) & $L^q$, $q>4/3$ & $m=2$, all $d$ & $L^2\times L^2\to L^1$ \\
He--Park \Fullcite{HP} (2023) & $q>\max\{4/3,p/(2p-1)\}$ & $m=2$, all $d$, $1<p_i\le\infty$, $1/2<p<\infty$ & Strong $T_\Omega$ \\
Grafakos--He--Honz\'ik--Park \Fullcite{GHPInitial} (2023) & $L^q$, $q>2m/(m+1)$ & All $m,d$ & $(L^2)^m\to L^{2/m}$ \\
Grafakos--He--Honz\'ik--Park \Fullcite{GHHP} (2024) & $L^q$, $q\ge2$ & All $m,d$, finite $p_i>1$, \eqref{polytope} & Strong $T_\Omega$ in the open range \\
Dosidis--Slav\'ikov\'a \Fullcite{DS} (2024) & $L^q$, $q>1$ & All $m,d$, finite $p_i>1$, \eqref{polytope} & Strong $T_\Omega$ in the open range \\
Park \Fullcite{Park} (2025) & $L^q$, $q>1$ & All $m,d$, finite $p_i>1$, \eqref{polytope} & Maximal $T_\Omega^{*}$ in the open range \\
\midrule
\multicolumn{4}{@{}l}{\textit{Critical integrability and domain endpoints}}\\[2pt]
Dosidis--Park--Slav\'ikov\'a \Fullcite{DPS} (2026) & $L(\log L)^A$, $A\ge1+\max\{1/p_1,1/p_2,1/p'\}$ & $m=2$, all $d$, $1<p_i\le\infty$, $1\le p<\infty$ & Strong $T_\Omega$ \\
Haar \Fullcite{Haar} (2025) & $L(\log L)^A$, $A\ge1+\sum_{i=1}^{m-1}a_i$ & All $m,d$, finite $p_i>1$, $1\le p<\infty$ & Strong $T_\Omega$ \\
Dan--Xue \Fullcite{DX} (2026) & $L\log L$ & $m=2$, $d=1$, finite $p_i>1$, $p>1$ & Strong $T_\Omega$, sharp log power \\
Honz\'ik \Fullcite{Honzik} (2026, v2) & $L^\infty$ & All $m,d$, at least two $p_i=1$ & Failure of weak type \\
\midrule
\multicolumn{4}{@{}l}{\textit{Results of this paper}}\\[2pt]
\textbf{\Thmref{main}} & $L\log L$ & All $m,d$, $1<p_i\le\infty$, $1\le p<\infty$ & Sharp strong estimates for both operators \\
\textbf{\Thmref{bmo}} & Fixed continuous $\Omega$ & All $m,d$, all $p_i=\infty$ & Failure of BMO and $L^\infty$ bounds \\
\textbf{\Thmref{single:thm}} & $L^\infty$ for $p<1$, $L\log L$ for $p=1$ & All $m$, $d=1$, exactly one $p_i=1$ & Weak type for both operators, sharp log power at $p=1$ \\
\bottomrule
\end{tabular}
\vspace{3pt}
\parbox{\linewidth}{\footnotesize Here $1/p=\sum_{i=1}^m1/p_i$. In Haar's result, $a_1\ge\cdots\ge a_{m+1}$ is the decreasing arrangement of $1/p_1,\ldots,1/p_m,1/p'$. All positive estimates assume \eqref{meanzero}. The listed results are selected comparisons. Sharpness refers to uniform size conditions on $\Omega$, without additional geometric or regularity assumptions.}
\end{table}

\smallskip\noindent\textbf{Radial square-function averaging and local Fourier decay.}
The shifted square-function estimates of~\Fullcite{DPS} and~\Fullcite{Haar} incur additional logarithmic powers. To remove them, we average in the radial variable before summing frequencies, retaining two factors with annular Fourier support. The Littlewood--Paley square-function bound \eqref{maskglobal} and the two-factor integral estimate \eqref{twofinite} treat finite exponents. The translated Carleson bounds \eqref{carplain} and \eqref{carweighted} treat infinite exponents. The local Fourier estimate \eqref{locdecay} treats the remaining high frequencies. By \Propref{block}, the costs of $1\le j\le N$ and $j>N$ are, respectively, $(N+1)\norm\Omega_1$ and $2^{-cN}\norm\Omega_\infty$.
Balancing these terms yields $\norm\Omega_1\log(e+\norm\Omega_\infty/\norm\Omega_1)$, and decomposition in the size of $\Omega$ gives the $L\log L$ estimate.

\smallskip\noindent\textbf{Cancellation-weighted logarithmic sampling.}
For the single-$L^1$ estimate on the line, we set $s=x-y_1$ and $t_i=x-y_i$ for $i\ge2$. Fourier expansion in $\log|(t_i-s)/(x-s)|$ separates the scales from the modes. The sampling inequality \eqref{single:sample}, combined with cancellation of the bad functions, yields the distance decay $2^{-j/2}$ in \eqref{multi:quadratic-local-est}. Only one companion position requires a global $L^2$ norm in \Propref{multi:quadratic-local}. Size truncation and localization then give the range $1<p_i\le\infty$. At the weak $L^1$ target, summing restricted integrals rather than weak quasi-norms yields the sharp logarithm.

\smallskip\noindent\textbf{A fixed-kernel obstruction at the BMO endpoint.}
When all $p_i=\infty$, a size condition on $\Omega$ alone does not imply $(L^\infty)^m\to\BMO$. We construct a fixed continuous kernel whose distant contributions accumulate on one observation region but not on another. This separates the roles of integrability and regularity.

\FloatBarrier
\subsection{The original problems and main results}\label{subsec:mainresults}
\subsubsection{Critical integrability on the sphere}\label{subsubsec:problem1}
For $A\ge0$ write $L(\log L)^A$ for the Orlicz space with Young function $t[\log(e+t)]^A$ and Luxemburg norm, with the norm specified in \Subsecref{subsec:notation}. Set $1/p'=1-1/p$ for $1\le p<\infty$. Dosidis, Park, and Slav\'ikov\'a~\Fullcite[Theorem~3, (1.16)]{DPS} proved their bilinear strong-type estimate under the conditions
\begin{equation}\label{DPS}
 A\ge1+\max\left\{\frac1{p_1},\frac1{p_2},\frac1{p'}\right\},\qquad
 1<p_1,p_2\le\infty,\quad 1\le p<\infty,\quad\text{and}\quad \frac1p=\frac1{p_1}+\frac1{p_2}.
\end{equation}
Their question after (1.16) asks whether this logarithmic power is necessary. In our notation, the question is as follows.
\begin{problem}[{Dosidis, Park, and Slav\'ikov\'a~\Fullcite[Theorem~3 and the question following (1.16)]{DPS}}]\label{criticalproblem}
Under the restrictions on the factor exponents in \eqref{DPS} with $m=2$, and the cancellation condition \eqref{meanzero}, is the sufficient logarithmic exponent in \eqref{DPS} sharp for the strong estimate of $T_\Omega$?
\end{problem}
For the range in \Probref{criticalproblem} not covered by \Fullcite{DX}, the least logarithmic power is also one. The following theorem extends the positive estimate to arbitrary multilinear order and to the classical maximal truncation $T_\Omega^{*}$. Its sharpness is established in \Corref{class}, \Corref{orlicz}, and \Remref{sharp-growth}.
\begin{theorem}\label{main}
Let $m\ge2$, $d\in\mathbb N$, $1<p_i\le\infty$ for $1\le i\le m$, and $1\le p<\infty$ with $1/p=\sum_{i=1}^m1/p_i$. If $\Omega\in L\log L(\Sph^{md-1})$ satisfies \eqref{meanzero}, then
\begin{align}\label{mainbound}
 \norm{T_\Omega}_{\prod_{i=1}^m L^{p_i}(\R^d)\to L^p(\R^d)}
 &\le \norm{T_\Omega^{*}}_{\prod_{i=1}^m L^{p_i}(\R^d)\to L^p(\R^d)}\notag\\
 &\lesssim_{m,d,\vec{p}}\norm\Omega_{L\log L(\Sph^{md-1})}.
\end{align}
The same estimate holds with $T_\Omega^{**}$ in place of $T_\Omega^{*}$. For every tuple in these spaces, the limit in \eqref{defpv} exists almost everywhere. The double truncations converge jointly in $L^p$, and the lower truncations converge in $L^p$ to the same limit as $\epsilon\downarrow0$.
\end{theorem}
In particular, the bilinear estimate at $(p_1,p_2,p)=(2,2,1)$ holds with one logarithm instead of $3/2$. We next show that both the exponent range and the integrability condition on $\Omega$ are sharp.
\begin{corollary}[Sharp strong-type range]\label{class}
Let $m\ge2$, $d\in\mathbb N$, $A\ge0$, $1\le p_i\le\infty$, and $1/p=\sum_{i=1}^m1/p_i$. Then, uniformly over $\Omega\in L(\log L)^A(\Sph^{md-1})$ satisfying \eqref{meanzero}, the estimate
\begin{equation}
 \norm{T_\Omega^{*}}_{\prod_{i=1}^m L^{p_i}(\R^d)\to L^p(\R^d)}\lesssim_{m,d,\vec{p},A}\norm\Omega_{L(\log L)^A(\Sph^{md-1})}
\end{equation}
holds if and only if
\[
 p_i>1\ (1\le i\le m),\qquad 1\le p<\infty,\qquad\text{and}\qquad A\ge1.
\]
The same characterization holds for $T_\Omega$. Moreover, for each fixed $m,d$ there exists a single real even function on the sphere
\[
 \Omega\in\bigcap_{A\ge0}L(\log L)^A(\Sph^{md-1}),\qquad \int\Omega\dd\nu=0,
\]
independent of the factor exponents, such that for every tuple $1\le p_i\le\infty$ with $1/p=\sum_{i=1}^m1/p_i$ and $0<p<1$,
\[
 \norm{T_\Omega}_{\prod_{i=1}^m L^{p_i}(\R^d)\to L^{p,\infty}(\R^d)}
 =\norm{T_\Omega^{*}}_{\prod_{i=1}^m L^{p_i}(\R^d)\to L^{p,\infty}(\R^d)}=+\infty.
\]
\end{corollary}
\begin{remark}[Sharpness of the target exponent]\label{linearremark}
The restriction $p\ge1$ in \Thmref{main} is sharp, independently of the finite logarithmic power $A$. In the proof of \Corref{class}, concentration near $y_1=\cdots=y_m$ gives one fixed $\Omega\in\bigcap_{A\ge0}L(\log L)^A$ and a fixed smooth function $f$ such that
\[
 T_\Omega(f,\ldots,f)(x)\gtrsim R^{-d}\exp[-C\sqrt{\log(e+R)}],\qquad R\le|x|\le2R.
\]
It follows that the weak $L^p$ norm is infinite for every $p<1$. This obstruction concerns finite logarithmic powers, not bounded kernels.
\end{remark}
\begin{corollary}[Sharp Orlicz condition]\label{orlicz}
Let the exponents satisfy \Thmref{main}, and let $\Phi$ be a finite continuous Young function, positive on $(0,\infty)$. Then the following conditions are equivalent:
\begin{enumerate}[label=\textup{(\roman*)},leftmargin=*]
\item\label{youngitem} $\Phi(t)\gtrsim t\log(e+t)$ for all sufficiently large $t$.
\item For every mean-zero $\Omega\in L^\Phi(\Sph^{md-1})$,
\begin{equation}\label{orliczstrong}
 \norm{T_\Omega^{*}}_{\prod_{i=1}^m L^{p_i}(\R^d)\to L^p(\R^d)}
 \lesssim_{m,d,\vec p,\Phi}\norm\Omega_{L^\Phi(\Sph^{md-1})}.
\end{equation}
\item For every such $\Omega$,
\[
 \norm{T_\Omega}_{\prod_{i=1}^m L^{p_i}(\R^d)\to L^{p,\infty}(\R^d)}
 \lesssim_{m,d,\vec p,\Phi}\norm\Omega_{L^\Phi(\Sph^{md-1})}.
\]
\end{enumerate}
The equivalence is unchanged if $T_\Omega^{*}$ is replaced by $T_\Omega$ in (ii), or $T_\Omega$ by $T_\Omega^{*}$ in (iii). If (i) fails, then there is a fixed real even mean-zero $\Omega\in L^\Phi$ for which the weak estimate fails for every tuple $1\le p_i\le\infty$ with $0<p<\infty$ and $1/p=\sum_{i=1}^m1/p_i$.
\end{corollary}
In particular, for the estimates in \Probref{criticalproblem},
\[
 \Omega\in L(\log L)^A,\qquad A\ge1,
\]
is the sharp uniform condition within this logarithmic scale. For the original bilinear range, the improvement over \eqref{DPS} is precisely $\max\{1/p_1,1/p_2,1/p'\}$ in the logarithmic exponent. Dan and Xue~\Fullcite[Theorems~1.3--1.4]{DX} obtained the exponent one for the principal value on the line with finite factor exponents and $p>1$. We include arbitrary dimension and order, the strong $L^1$ target, mixed infinite exponents, and maximal truncations.

\begin{remark}[Sharp norm dependence]\label{sharp-growth}
Under the exponent assumptions of \Thmref{main}, for $0<u\le v$ and $1<q\le2$,
\begin{align*}
 \sup_{\substack{\norm\Omega_1\le u\\\norm\Omega_\infty\le v}}
 \norm{T_\Omega^{*}}_{\prod_{i=1}^m L^{p_i}(\R^d)\to L^p(\R^d)}
 &\eqsim_{m,d,\vec p}u\log(e+v/u),\\
 \sup_{\norm\Omega_q\le1}
 \norm{T_\Omega^{*}}_{\prod_{i=1}^m L^{p_i}(\R^d)\to L^p(\R^d)}
 &\eqsim_{m,d,\vec p}(q-1)^{-1}.
\end{align*}
Both suprema are restricted to mean-zero functions on the sphere. The same comparisons hold for $T_\Omega$ by \eqref{massheightsharp}--\eqref{qsharp}, and establish the sharp norm growth.
\end{remark}
For bounded kernels the strong-type range on the line is described by \Corref{single:strong-failure}.

\subsubsection{The \texorpdfstring{$L^\infty$}{L-infinity} endpoint}\label{subsubsec:infty}
The characterization in \Corref{class} excludes $p_1=\cdots=p_m=\infty$. We now show that even $(L^\infty)^m\to\BMO$ can fail for a continuous $\Omega$. For continuous $\Omega$, its modulus of continuity on $\Sph^{md-1}$ is $\omega_\Omega(t)\coloneqq\sup_{|\theta-\theta'|\le t}|\Omega(\theta)-\Omega(\theta')|$, where both points lie on the sphere. For the BMO seminorm we use $\norm F_{\BMO}\coloneqq\sup_Q\av_Q|F-F_Q|$, with $F_Q\coloneqq\av_Q F$, modulo constants.
\begin{theorem}\label{bmo}
Let $m\ge2$ and $d\in\mathbb N$. Then there is a fixed real continuous odd $\Omega$ on $\Sph^{md-1}$ with $\norm\Omega_\infty\le1$ and
\begin{equation}\label{logmod}
 \omega_\Omega(t)\lesssim_{m,d}\frac{1}{[\log(e/t)]^{1/2}\log\log(e^e/t)\log\log\log(e^{e^e}/t)},\qquad 0<t\le1/2,
\end{equation}
for which
\begin{align}
 \norm{T_\Omega}_{(L^\infty)^m\to\BMO}&=+\infty,\notag\\
 \sup_{0<\epsilon<R<\infty}\norm{T_{\Omega,\epsilon,R}}_{(L^\infty)^m\to\BMO}&=+\infty,\notag\\
 \norm{T_\Omega^{*}}_{(L^\infty)^m\to\BMO}&=+\infty,\notag\\
 \norm{T_\Omega^{**}}_{(L^\infty)^m\to\BMO}&=+\infty.
\end{align}
All assertions of unboundedness are witnessed by smooth compactly supported tuples.
\end{theorem}
\begin{remark}\label{sizeonly}
The function $\Omega$ in \Thmref{bmo} is bounded and therefore belongs to every finite Young-function Orlicz space on the sphere. Since $\norm H_{\BMO}\le2\norm H_\infty$, the same fixed $\Omega$ satisfies
\[
 \norm{T_\Omega}_{(L^\infty)^m\to L^\infty}
 =\norm{T_\Omega^{*}}_{(L^\infty)^m\to L^\infty}=\norm{T_\Omega^{**}}_{(L^\infty)^m\to L^\infty}=+\infty.
\]
Thus boundedness of $\Omega$ does not ensure $(L^\infty)^m\to\BMO$, even when $\Omega$ is continuous. In contrast, a Dini condition on the kernel restores the principal-value BMO estimate modulo constants. See the regular-kernel theory in~\Fullcite{GT} and~\Fullcite{LZ}.
\end{remark}

\subsubsection{The single-\texorpdfstring{$L^1$}{L1} endpoint on the line}\label{subsubsec:problem2}
Honz\'ik~\Fullcite[Theorem~1.1]{Honzik} showed that boundedness may fail if at least two factor exponents equal one. The question in~\Fullcite[Section~5]{Honzik} concerns exactly one such factor.
\begin{problem}[{Honz\'ik~\Fullcite[Section~5, v2]{Honzik}}]\label{single:problem}
Let $m,d\in\mathbb N$, $m\ge2$, and let $\Omega\in L^\infty(\Sph^{md-1})$ satisfy \eqref{meanzero}. For $p_1=1$, $1<p_i\le\infty$ $(2\le i\le m)$, and $1/p=\sum_{i=1}^m1/p_i$, is $T_\Omega$ bounded from $\prod_{i=1}^mL^{p_i}(\R^d)$ to $L^{p,\infty}(\R^d)$?
\end{problem}
We resolve the one-dimensional case of \Probref{single:problem}, in the stronger maximal form, for every multilinear order and every choice of the remaining exponents. The unrestricted question in dimensions $d\ge2$ remains open. When the target exponent is one, we also determine the least Orlicz condition on $\Omega$.
\begin{theorem}\label{single:thm}
Let $m\in\mathbb N$ with $m\ge2$, let $p_1=1$, $1<p_i\le\infty$ for $2\le i\le m$, and let $1/p=1+\sum_{i=2}^m1/p_i$. If $\Omega\in L^\infty(\Sph^{m-1})$ satisfies \eqref{meanzero}, then
\begin{align}\label{single:main}
 \norm{T_\Omega}_{L^1(\R)\times\prod_{i=2}^m L^{p_i}(\R)\to L^{p,\infty}(\R)}
 &\le\norm{T_\Omega^{*}}_{L^1(\R)\times\prod_{i=2}^m L^{p_i}(\R)\to L^{p,\infty}(\R)}\notag\\
 &\lesssim_{m,\vec p}\norm\Omega_{L^\infty(\Sph^{m-1})}.
\end{align}
If $p=1$, then the boundedness assumption on $\Omega$ can be replaced by $\Omega\in L\log L(\Sph^{m-1})$. More precisely,
\begin{equation}\label{single:orlicz}
 \norm{T_\Omega^{*}}_{L^1(\R)\times(L^\infty(\R))^{m-1}\to L^{1,\infty}(\R)}\lesssim_m\norm\Omega_{L\log L(\Sph^{m-1})}.
\end{equation}
The estimates also hold for $T_\Omega^{**}$. The limit in \eqref{defpv} exists almost everywhere on the stated domains. For finite factor exponents the principal-value operator is the unique continuous extension from Schwartz tuples. The same conclusions hold after a permutation of the factor exponents.
\end{theorem}

\begin{remark}[Sharpness of the single-$L^1$ endpoint]\label{single:range-remark}
With $p_1=1$ and $1<p_i\le\infty$ for $i\ge2$, the target exponents fill the entire interval $1/m<p\le1$. For example, when $m=3$,
\[
 T_\Omega^{*}:L^1(\R)\times L^{4/3}(\R)\times L^{4/3}(\R)\longrightarrow L^{2/5,\infty}(\R).
\]
The lower endpoint $p=1/m$ requires every factor exponent to equal one and is therefore excluded by the hypothesis. Honz\'ik~\Fullcite[Theorem~1.1]{Honzik} gives failure of weak type as soon as at least two factor exponents equal one. Hence the number of $L^1$ factors matters, not just the target exponent. The positive estimate in \Thmref{single:thm} is specific to $d=1$, and the strong target fails even on this line by \Corref{single:strong-failure}.

For a finite continuous Young function $\Phi$ positive on $(0,\infty)$, the weak estimate with $\norm\Omega_{L^\Phi}$ on the right holds uniformly over mean-zero $\Omega$ if and only if $\Phi(t)\gtrsim t\log(e+t)$ for sufficiently large $t$.
The upper bound is \eqref{single:orlicz}. The fixed even kernel in the proof of \Corref{orlicz} gives failure of weak type when the growth condition fails, also for the principal value.

For $0<u\le v$ and $1<q\le2$,
\begin{align*}
 \sup_{\substack{\norm\Omega_1\le u\\\norm\Omega_\infty\le v}}
 \norm{T_\Omega^{*}}_{L^1\times(L^\infty)^{m-1}\to L^{1,\infty}}
 &\eqsim_m u\log(e+v/u),\\
 \sup_{\norm\Omega_q\le1}
 \norm{T_\Omega^{*}}_{L^1\times(L^\infty)^{m-1}\to L^{1,\infty}}
 &\eqsim_m (q-1)^{-1}.
\end{align*}
Here the functions on the sphere have mean zero, and the same comparisons hold for $T_\Omega$. Thus the two norm growth rates in \Remref{sharp-growth} persist at the weak $L^1$ endpoint.
\end{remark}
\begin{corollary}[Sharp endpoint range on the line]\label{single:strong-failure}
Let $m\ge2$, $d\in\mathbb N$, $p_1=1$, $1<p_i\le\infty$ for $2\le i\le m$, and $1/p=1+\sum_{i=2}^m1/p_i$. Then for the fixed smooth odd function on the sphere $\Omega(\theta)=(\theta_1)_1$,
\[
 \norm{T_\Omega}_{L^1\times\prod_{i=2}^m L^{p_i}\to L^p}
 =\norm{T_\Omega^{*}}_{L^1\times\prod_{i=2}^m L^{p_i}\to L^p}=+\infty.
\]
Moreover, let $d=1$, $1\le p_i\le\infty$ and $0<p<\infty$ with $1/p=\sum_{i=1}^m1/p_i$. Then, uniformly over bounded $\Omega$ satisfying \eqref{meanzero}, the weak estimate for either operator with right-hand side $\norm\Omega_\infty$ holds if and only if at most one $p_i$ equals one. The corresponding uniform strong estimate holds if and only if every $p_i>1$. In both characterizations the factor exponents may equal infinity, provided that $p<\infty$.
\end{corollary}

\subsection{Organization}\label{subsec:organization}
\Secref{sec:mainproof} states the three auxiliary propositions and derives the main results. The proof of \Thmref{main} and its sharpness are given in \Subsecref{subsec:strongrange}. The counterexample for the BMO target and the single-$L^1$ estimates are proved in \Subsecref{subsec:bmohardy} and \Subsecref{sec:single}, respectively.

\Secref{sec:aux} proves \Propref{block}. In \Subsecref{subsec:auxfreq}, the reduction in \Propref{sep:reduction} identifies a positive integral estimate sufficient for \eqref{blockest}. The proof of \eqref{highest} in \Subsecref{subsec:highproof} combines local Fourier decay \eqref{locdecay} with the summation estimate \eqref{local:sum}. The last subsection uses spherical cancellation to prove \eqref{negest}. \Secref{sec:quadratic} proves \Propref{multi:quadratic-local} through the logarithmic Fourier expansion \eqref{multi:series} and the sampling estimate \eqref{single:sample}. \Secref{sec:distribution} derives the distribution estimate from the truncation comparison \eqref{multi:compare}, the boundary estimate \eqref{multi:boundary}, and the restricted integral estimate \eqref{multi:deep-restricted}. In \Secref{sec:aux} through \Secref{sec:distribution}, the auxiliary estimates are stated before the arguments using them and justified separately.
\subsection{Notation}\label{subsec:notation}
\begin{itemize}[leftmargin=*,itemsep=2pt]
\item \textit{Vectors and indices.} We write $\vec p\coloneqq(p_1,\ldots,p_m)$, $\vec f\coloneqq(f_1,\ldots,f_m)$, and $\vec y\coloneqq(y_1,\ldots,y_m)$. The index $i$ ranges from $1$ to $m$ unless otherwise specified. In the dual form in \Secref{sec:aux}, the index $0$ denotes the test function and $q_0=p'$. In the frequency proof, $k$ is the physical scale index, $s$ the Fourier scale index, and $j=s+k$ the relative frequency index. In the proof on the line, $J$ denotes an interval, $j$ a distance index, and $\vec k\in\Z^{m-1}$ a vector of Fourier indices. These indices are local to their respective arguments.

\item \textit{Measures and Lebesgue norms.} Spatial norms are on $\R^d$ unless another space is specified. For $0<r<\infty$, $\norm h_r\coloneqq(\int|h|^r)^{1/r}$, and $\norm h_\infty\coloneqq\operatorname*{ess\,sup}|h|$. The norms of $\Omega$ use $\nu$ on $\Sph^{md-1}$.

\item \textit{Orlicz spaces on the sphere.} For a Young function $\Phi$ and measurable $h$ on $\Sph^{md-1}$, the Luxemburg norm is
\[
 \norm h_{L^\Phi(\Sph^{md-1})}\coloneqq\inf\left\{\lambda>0:\int_{\Sph^{md-1}}\Phi(|h(\theta)|/\lambda)\dd\nu(\theta)\le1\right\}.
\]
We use $\Phi_A(t)\coloneqq t[\log(e+t)]^A$ and abbreviate $L(\log L)^1$ by $L\log L$.

\item \textit{Weak Lebesgue quasi-norms.} For $0<p<\infty$, write $\norm h_{L^{p,\infty}(\R^d)}\coloneqq\norm h_{p,\infty}\coloneqq\sup_{\lambda>0}\lambda|\{x\in\R^d:|h(x)|>\lambda\}|^{1/p}$.

\item \textit{Operator norms and test functions.} For a multilinear or multi-sublinear operator $V$, write
\[
 \norm V_{\prod_{i=1}^m X_i\to Y}\coloneqq\sup_{\substack{f_i\in X_i\\0<\norm{f_i}_{X_i}\le1\ (1\le i\le m)}}\norm{V(\vec f)}_Y.
\]
The supremum is allowed to be infinite. For a BMO target, use the seminorm modulo constants. The operators are initially defined on Schwartz tuples. The positive results specify the domains on which the integral limits exist. In proving unboundedness it suffices to take Schwartz tuples, or smooth compactly supported tuples as specified in the relevant construction.

\item \textit{Cubes, intervals, and averages.} All cubes have sides parallel to the coordinate axes. Write $\ell(Q)$ for the side length, $c_Q$ for the center, $aQ$ for the concentric dilation by $a>0$, and $h_Q\coloneqq\av_Q h\coloneqq|Q|^{-1}\int_Qh(x)\dd x$. The standard dyadic grid consists of $2^{-s}(k+[0,1)^d)$, $s\in\Z$, $k\in\Z^d$. In dimension one its cubes are intervals, denoted by $J$. The symbol $\one_E$ denotes the indicator of $E$.

\item \textit{Hardy--Littlewood maximal operators.} For a locally integrable function $h$, the uncentered Hardy--Littlewood maximal operator $M$ and the directional Hardy--Littlewood maximal operator $M_v$ are defined by
\[
 Mh(x)\coloneqq\sup_{Q\ni x}\frac1{|Q|}\int_Q|h(z)|\dd z,
 \qquad
 M_vh(x)\coloneqq\sup_{r>0}\frac1{2r}\int_{-r}^r|h(x-tv)|\dd t.
\]
Here $Q$ ranges over cubes and $v\in\R^d\setminus\{0\}$. Set $M_0h\coloneqq|h|$. Both $M$ and $M_v$ are bounded on $L^r$, $1<r\le\infty$, uniformly in $v$. These auxiliary maximal functions are distinct from the maximal doubly truncated singular integral operator $T_\Omega^{**}$.

\item \textit{BMO.} The space of functions of bounded mean oscillation is denoted by $\BMO$, modulo constants with the seminorm defined in \Subsubsecref{subsubsec:infty}.

\item \textit{Conjugate exponents.} For $1\le p\le\infty$, $p'$ denotes the conjugate exponent, with $1'=\infty$ and $\infty'=1$. We use $1/\infty=0$ and interpret empty products as one.

\item \textit{Fourier transform and projections.} On $\R^n$ we use
\[
 \widehat h(\xi)\coloneqq\int_{\R^n}h(x)e^{-2\pi i x\cdot\xi}\dd x,\qquad
 P_sh\coloneqq\big[P(2^{-s}\cdot)\widehat h\big]^\vee,\quad s\in\Z.
\]
Here $n=1$, $d$, or $md$, as appropriate, and $\vee$ denotes the inverse Fourier transform with the positive exponential. The operator $P_s$ is a Fourier multiplier with symbol $P(2^{-s}\cdot)$. For a bounded compactly supported symbol $b$ on $\R^{md}$, the associated multilinear Fourier multiplier operator on Schwartz tuples is
\begin{equation}\label{def:multiplier}
 B_b(\vec f)(x)\coloneqq\int_{\R^{md}}b(\vec\xi)\prod_{i=1}^m\widehat f_i(\xi_i)e^{2\pi i x\cdot\sum_{i=1}^m\xi_i}\dd\vec\xi.
\end{equation}

\item \textit{Comparison notation.} For nonnegative quantities $a,b$, we write $a\lesssim_\Theta b$ if $a\le C_\Theta b$, and $a\eqsim_\Theta b$ if both $a\lesssim_\Theta b$ and $b\lesssim_\Theta a$. Constants may depend on the fixed dimensions and exponents. Other dependence is indicated as needed.
\end{itemize}

\section{Proofs of the main results}\label{sec:mainproof}
\subsection{Auxiliary estimates}\label{subsec:preliminary-estimates}
The positive estimates follow from three auxiliary propositions. The first controls the relative frequency of the kernel and gives the sharp logarithm. The other two control the bad functions in a Calder\'on--Zygmund decomposition on the line. More precisely,
\[
 \begin{aligned}
 \Propref{block}&\Longrightarrow\Thmref{main},\\
 \Propref{multi:quadratic-local}&\Longrightarrow\Propref{multi:bad-distribution}\Longrightarrow\Thmref{single:thm}.
 \end{aligned}
\]
The first line gives \eqref{mainbound}. The second uses \eqref{multi:quadratic-local-est} and \Propref{multi:bad-distribution} to obtain \eqref{single:main}. We first derive the main results and then prove the auxiliary propositions in \Secref{sec:aux}, \Secref{sec:quadratic}, and \Secref{sec:distribution}. For \Thmref{single:thm}, \Thmref{main} controls the good functions and \Propref{multi:bad-distribution} controls the bad functions. The construction for \Thmref{bmo} is independent of these propositions.
\subsubsection{Relative-frequency multiplier operators}\label{subsec:critical-upper}
For $\vec{\xi}=(\xi_1,\ldots,\xi_m)\in\R^{md}$, choose a nonnegative smooth radial function $\gamma$ on $\R^{md}$, supported where $1/2\le|\vec{\xi}|\le2$, with $\sum_s\gamma(2^{-s}\vec{\xi})=1$ away from zero. Write $\beta(r)\coloneqq\gamma(re)$ for a unit vector $e$. Set
\begin{align}
 K_k(\vec{y})&\coloneqq\beta(2^{-k}|\vec{y}|)K_\Omega(\vec{y}),\notag\\
 F_\Omega&\coloneqq\widehat K_0,\qquad \widehat K_k(\vec{\xi})=F_\Omega(2^k\vec{\xi}),\notag\\
 b_{k,j}(\vec{\xi})&\coloneqq\gamma(2^{-(j-k)}\vec{\xi})F_\Omega(2^k\vec{\xi}).
\end{align}
Here $K_k$ is the smooth radial piece of $K_\Omega$ at scale $2^k$, $F_\Omega$ is the Fourier transform of $K_0$, and $b_{k,j}$ is the relative-frequency multiplier symbol. For $k,j\in\Z$, define the convolution operator $T_{K_k}$ and, using \eqref{def:multiplier}, the multilinear Fourier multiplier operator $B_{k,j}$ by
\[
 T_{K_k}(\vec f)(x)\coloneqq\int K_k(\vec y)\prod_{i=1}^m f_i(x-y_i)\dd\vec y,\qquad B_{k,j}\coloneqq B_{b_{k,j}}.
\]
Thus $2^k$ is the physical scale, $2^{j-k}$ is the Fourier scale, and $2^j$ is their product, the relative frequency. The finite positive-frequency sum is controlled by \eqref{blockest}, the high-frequency tail by \eqref{highest}, and the nonpositive frequencies by \eqref{negest}. Their proofs are given in \Secref{sec:aux}.
\begin{proposition}[Relative frequencies]\label{block}
Let the exponents be as in \Thmref{main}. If $\Omega\in L^1(\Sph^{md-1})$ satisfies \eqref{meanzero}, then for every integer $N\ge1$ and $j>0$ the following estimates hold:
\begin{align}
 \left\|\sup_{a\le b}\left|\sum_{k=a}^b\sum_{j=1}^N B_{k,j}(\vec{f})\right|\right\|_p
 &\lesssim (N+1)\norm\Omega_1\prod_{i=1}^m\norm{f_i}_{p_i},\label{blockest}\\
 \left\|\sup_{a\le b}\left|\sum_{k=a}^b B_{k,j}(\vec{f})\right|\right\|_p
 &\lesssim 2^{-cj}\norm\Omega_\infty\prod_{i=1}^m\norm{f_i}_{p_i}\label{highest}
\end{align}
for some $c>0$, where the second estimate is for bounded $\Omega$. If $j\le0$, then mean zero gives
\begin{equation}\label{negest}
 \left\|\sup_{a\le b}\left|\sum_{k=a}^b B_{k,j}(\vec{f})\right|\right\|_p
 \lesssim 2^j\norm\Omega_1\prod_{i=1}^m\norm{f_i}_{p_i}.
\end{equation}
Here $a,b$ are integers.
\end{proposition}

\subsubsection{Cancellation on the line}
Write $\vec g\coloneqq(g_2,\ldots,g_m)$ for the remaining factors. Let $\mathcal J$ be a finite disjoint family of dyadic intervals, with centers $c_J$ and lengths $\ell_J$. For $\alpha>0$, let $b_J\in L^1(\R)$ for $J\in\mathcal J$, with
\begin{equation}\label{multi:bad}
 b_J=0\ \text{a.e. on }J^c,\quad \int_J b_J=0,\quad \norm{b_J}_1\le4\alpha\ell_J,\quad\text{and}\quad \Lambda=\sum_J\ell_J>0.
\end{equation}
For $j\ge1$, the distance annulus of $J$ is $E_{J,j}\coloneqq\{x:2^j\ell_J\le |x-c_J|<2^{j+1}\ell_J\}$. On this set $T_\Omega(b_J,\vec g)(x)$ denotes the ordinary off-support integral with kernel $K_\Omega$. In this subsection $\Omega$ ranges over the full indicated spaces on the sphere, and the cancellation used in the bad-function estimates is $\int_J b_J=0$ in \eqref{multi:bad}. For bounded $\Omega$, absolute convergence follows from \eqref{multi:absolute}. For $\Omega\in L\log L$ and bounded companion functions, it follows instead from the sectional identity \eqref{single:orlicz-marginal}. We use the disjoint union $\mathcal E_j\coloneqq\bigsqcup_{J\in\mathcal J}(\{J\}\times E_{J,j})$ with counting measure in $J$ and Lebesgue measure in $x$. Thus the $L^1(\mathcal E_j)$ norm is the sum of the corresponding integrals over $E_{J,j}$, regardless of overlap in $\R$.

The following proposition gives the decay in $j$ needed for the off-support integrals in \Propref{multi:bad-distribution}. Its proof is in \Secref{sec:quadratic}.
\begin{proposition}[Cancellation-weighted sampling]\label{multi:quadratic-local}
Assume \eqref{multi:bad}, let $\Omega\in L^\infty(\Sph^{m-1})$, and fix an integer $j\ge1$. Let $g_i\in L^2(\R)$ and $A_i>0$ for $2\le i\le m$. Suppose that for every $J\in\mathcal J$ there is $x_J\in E_{J,j}$ such that $(M(|g_i|^2)(x_J))^{1/2}\le A_i\qquad(2\le i\le m)$.
Then
\begin{equation}\label{multi:quadratic-local-est}
 \sum_J\int_{E_{J,j}}|T_\Omega(b_J,\vec g)(x)|\dd x
 \lesssim_m 2^{-j/2}\norm\Omega_\infty\alpha\sqrt\Lambda
 \sum_{i=2}^m\norm{g_i}_2\prod_{\substack{2\le l\le m\\l\ne i}}A_l.
\end{equation}
\end{proposition}

For a fixed kernel $\Omega$, write $T_\epsilon=T_{\Omega,\epsilon}$ and $T^{*}=T_\Omega^{*}$. To exploit cancellation on complete bad intervals, we introduce the first-variable truncated multilinear rough singular integral operator
\[
 U_\epsilon(f,\vec g)(x)\coloneqq\int_{|y_1|>\epsilon}K_\Omega(\vec y)f(x-y_1)\prod_{i=2}^m g_i(x-y_i)\dd\vec y,
\]
for $f\in L^1(\R)$, $g_i\in L^{p_i}(\R)$, and $\epsilon>0$. Its maximal operator is $U^{*}(f,\vec g)\coloneqq\sup_{\epsilon>0}|U_\epsilon(f,\vec g)|$. The cutoff in $U^{*}$ is in the first variable only, unlike the radial cutoff in $T^{*}$. For $b=\sum_J b_J$ define the absolute off-support sum
\[
 \mathcal B(x)\coloneqq\sum_J\one_{(4J)^c}(x)|T_\Omega(b_J,\vec g)(x)|,
\]
where the off-support integral is evaluated only on $(4J)^c$.

For unequal exponents, the following distribution estimate follows from \eqref{multi:quadratic-local-est} by localization. Its proof is in \Secref{sec:distribution}.
\begin{proposition}[Localization of the bad functions]\label{multi:bad-distribution}
Let $\mathcal J$ be a finite or countable disjoint family of dyadic intervals satisfying \eqref{multi:bad} with $\alpha=1$ and $\Lambda\le1$. Set $b=\sum_J b_J$, with convergence in $L^1$. Let $\norm\Omega_\infty\le1$ and $1<p_i\le\infty$ with $\norm{g_i}_{p_i}\le1$ for $2\le i\le m$. Then there is a constant $C_{m,\vec p}$ such that
\[
 |\{x:T_\Omega^{**}(b,\vec g)(x)>C_{m,\vec p}\}|\le C_{m,\vec p}.
\]
More precisely, set $F=\bigcup_{2\le i\le m,\ p_i<\infty}\{M(|g_i|^{p_i})>1\}$. For every measurable $E\subseteq F^c$ of finite measure and $j\ge1$,
\[
 \sum_J\int_{E\cap E_{J,j}}|T_\Omega(b_J,\vec g)(x)|\dd x
 \lesssim_{m,\vec p}2^{-j\delta}(1+|E|^{1/2}),
\]
where $\delta=(4m)^{-1}\min(\{1\}\cup\{p_i-1:2\le i\le m,\ p_i<2\})>0$.
\end{proposition}

\subsection{Critical integrability on the sphere}\label{subsec:strongrange}
We first prove the maximal bound for bounded mean-zero $\Omega$. A decomposition by magnitude then gives the $L\log L$ estimate. Concentration near a spherical equator gives the matching lower bounds, independently of the upper-bound proof.
\subsubsection{Proof of the critical maximal estimate}
\begin{proof}[Proof of \Thmref{main}]

For bounded nonzero $\Omega$, let $u=\norm\Omega_1>0$ and $v=\norm\Omega_\infty\ge u$. We estimate the maximal finite sums of the radial pieces by $u\log(e+v/u)$. By the partition of unity, $T_{K_k}(\vec f)=\sum_{j\in\Z}B_{k,j}(\vec f)$.
By \eqref{negest}, \eqref{blockest}, and \eqref{highest}, the three frequency ranges $j\le0$, $1\le j\le N$, and $j>N$ contribute, respectively,
\[
 u\sum_{j\le0}2^j,\qquad (N+1)u,\qquad\text{and}\qquad v\sum_{j>N}2^{-cj}.
\]
Choose
\[
 N\coloneqq\max(1,\lceil c^{-1}\log_2(e+v/u)\rceil),\quad v2^{-cN}\le u,\quad\text{and}\quad N+1\lesssim_c\log(e+v/u).
\]
By \eqref{blockest}, \eqref{highest}, and \eqref{negest},
\begin{align}
 \left\|\sup_{a\le b}\left|\sum_{k=a}^b T_{K_k}(\vec{f})\right|\right\|_p
 &\lesssim\left(u\sum_{j\le0}2^j+(N+1)u+v\sum_{j>N}2^{-cj}\right)\prod_{i=1}^m\norm{f_i}_{p_i}\notag\\
 &\lesssim u\log(e+v/u)\prod_{i=1}^m\norm{f_i}_{p_i}.\label{height}
\end{align}
For a fixed finite interval $[a,b]$, the Fourier partition reconstructs the sum over $k$ by dominated convergence on Schwartz tuples. Taking the maximum over finitely many $[a,b]$ first, then increasing this family and applying Fatou's lemma, gives \eqref{height}.

The bound \eqref{height} depends on both the integral and the supremum of the kernel. We now remove the boundedness assumption by decomposing its values and restoring mean zero on each piece. Normalize $\int |\Omega|\log(e+|\Omega|)\dd\nu\le1$. Let $E_{-1}=\{|\Omega|<1\}$ and $E_l=\{2^l\le|\Omega|<2^{l+1}\}$ for $l\ge0$. Set
\begin{align*}
 u_l&\coloneqq\int_{E_l}|\Omega|\dd\nu,\qquad
 \Omega_l\coloneqq\Omega\one_{E_l}-\int_{E_l}\Omega\dd\nu,\\
 \norm{\Omega_l}_1&\le2u_l,\qquad\text{and}\qquad \norm{\Omega_l}_\infty\lesssim 2^{\max(l,0)},\\
 \sum_{l\ge0}(l+1)u_l&\lesssim1,\qquad u_l\log(1/u_l)\le(l+1)u_l+e^{-l-2}\quad(l\ge0).
\end{align*}
For $l\ge0$ with $\norm{\Omega_l}_1>0$, the monotonicity of $u\mapsto u\log(e+B/u)$ for $B>0$ and $u_l\le1$ give
\begin{align*}
 \norm{\Omega_l}_1\log\left(e+\frac{\norm{\Omega_l}_\infty}{\norm{\Omega_l}_1}\right)
 &\lesssim u_l\log(e+2^l/u_l)\\
 &\lesssim (l+1)u_l+u_l\log(1/u_l)\\
 &\lesssim (l+1)u_l+e^{-l-2}.
\end{align*}
For $l=-1$, use $u_{-1}\le1$ and $\sup_{0<t\le1}t\log(e+1/t)<\infty$.
If $\norm{\Omega_l}_1=0$, interpret its contribution as zero. Summing over $l$ gives
\[
 \sum_{l\ge-1}\norm{\Omega_l}_1\log\left(e+\frac{\norm{\Omega_l}_\infty}{\norm{\Omega_l}_1}\right)\lesssim1.
\]
The triangle inequality in $L^p$ now yields
\begin{equation}\label{smoothmax}
 \norm{\sup_{a\le b}|\sum_{k=a}^bT_{K_k}(\vec{f})|}_p
 \lesssim \norm\Omega_{\LL}\prod_{i=1}^m\norm{f_i}_{p_i}.
\end{equation}
For each $k$, $\sum_l\Omega_l=\Omega$ in $L^1(\nu)$. By Minkowski and spatial H\"older,
\[
 \left\|T_{K_k}(\vec f)-\sum_{l=-1}^L T_{K_{\Omega_l,k}}(\vec f)\right\|_p
 \lesssim\left\|\Omega-\sum_{l=-1}^L\Omega_l\right\|_1\prod_{i=1}^m\norm{f_i}_{p_i}\longrightarrow0.
\]
Finite sums in $k$ and Fatou's lemma justify \eqref{smoothmax}.

For a fixed window $(\epsilon,R)$, let $[a,b]$ be the consecutive indices whose radial cutoffs are supported inside the window. If there are none, interpret the sum as zero. At most four remaining cutoffs meet its boundary. Thus
\[
 |T_{\Omega,\epsilon,R}(\vec f)|
 \le\left|\sum_{k=a}^bT_{K_k}(\vec f)\right|
 +4\sup_k T_{K_{|\Omega|,k}}(|\vec f|).
\]
Set $\widetilde\Omega\coloneqq|\Omega|-\norm\Omega_1$. Then $\int\widetilde\Omega\dd\nu=0$, and
\begin{align*}
 \sup_k T_{K_{|\Omega|,k}}(|\vec{f}|)
 &\le \sup_{a\le b}|\sum_{k=a}^b T_{K_{\widetilde\Omega,k}}(|\vec{f}|)|
 +\norm\Omega_1\sup_k T_{K_{1,k}}(|\vec{f}|),\\
 \sup_k T_{K_{1,k}}(|\vec{f}|)&\lesssim \prod_{i=1}^m M f_i.
\end{align*}
Consequently,
\begin{align*}
 \norm{T_\Omega^{**}(\vec f)}_p
 &\lesssim \big(\norm\Omega_{\LL}+\norm{\widetilde\Omega}_{\LL}\big)\prod_{i=1}^m\norm{f_i}_{p_i}
    +\norm\Omega_1\norm{\prod_{i=1}^m Mf_i}_p\\
 &\lesssim\norm\Omega_{\LL}\prod_{i=1}^m\norm{f_i}_{p_i},
\end{align*}
by \eqref{smoothmax}, H\"older's inequality, and the maximal theorem. This proves the bound for $T_\Omega^{**}$ and hence \eqref{mainbound} for Schwartz tuples.

We extend the maximal estimate and prove joint convergence.
Set $I=\{i:p_i<\infty\}\ne\varnothing$. For fixed $0<\epsilon<R$, write $A_{\epsilon,R}\coloneqq\{\vec y:\epsilon<|\vec y|<R\}$. Polar coordinates and H\"older give
\begin{align*}
 \int_{A_{\epsilon,R}}|K_\Omega(\vec y)|\dd\vec y
 &=|\Sph^{md-1}|\norm\Omega_1\log(R/\epsilon),\\
 \left\|\int_{A_{\epsilon,R}}|K_\Omega(\vec y)|\prod_{i=1}^m|f_i(\cdot-y_i)|\dd\vec y\right\|_p
 &\le |\Sph^{md-1}|\norm\Omega_1\log(R/\epsilon)\prod_{i=1}^m\norm{f_i}_{p_i}.
\end{align*}
In particular, all compact radial windows are absolutely integrable on a common full-measure set, by exhaustion with $(1/n,n)$. On this set, $T_{\Omega,\epsilon,R}$ is continuous in its positive endpoints.

Choose $f_i^{(n)}\in C_c^\infty$ such that, for $i\in I$, $\norm{f_i^{(n)}-f_i}_{p_i}\to0$, and, for $i\notin I$,
\[
 f_i^{(n)}\to f_i\quad\text{a.e.},\qquad\text{and}\qquad \norm{f_i^{(n)}}_\infty\le\norm{f_i}_\infty.
\]
First approximate the bounded factors. Define $h_i^{(n)}=f_i$ for $i\in I$ and $h_i^{(n)}=f_i^{(n)}$ otherwise. For each $\vec y$, let
\[
 D_n(x,\vec y)\coloneqq\prod_{i=1}^m h_i^{(n)}(x-y_i)-\prod_{i=1}^m f_i(x-y_i).
\]
Then $D_n(x,\vec y)\to0$ for almost every $x$. Moreover,
\begin{align*}
 |D_n(x,\vec y)|&\lesssim_{\vec f}\prod_{i\in I}|f_i(x-y_i)|,\\
 \left\|\prod_{i\in I}|f_i(\cdot-y_i)|\right\|_p&\le\prod_{i\in I}\norm{f_i}_{p_i}.
\end{align*}
Thus $\norm{D_n(\cdot,\vec y)}_p\to0$ by dominated convergence. By Minkowski and dominated convergence in $\vec y$,
\[
 \norm{T_{\Omega,\epsilon,R}(\vec h^{(n)})-T_{\Omega,\epsilon,R}(\vec f)}_p
 \le\int_{A_{\epsilon,R}}|K_\Omega(\vec y)|\norm{D_n(\cdot,\vec y)}_p\dd\vec y\longrightarrow0.
\]
For the finite-exponent factors, multilinearity gives
\begin{align*}
 &\norm{T_{\Omega,\epsilon,R}(\vec f^{(n)})-T_{\Omega,\epsilon,R}(\vec h^{(n)})}_p\\
 &\quad\le |\Sph^{md-1}|\norm\Omega_1\log(R/\epsilon)\sum_{i\in I}\norm{f_i^{(n)}-f_i}_{p_i}
 \prod_{l\ne i}(\norm{f_l}_{p_l}+\norm{f_l^{(n)}}_{p_l})\longrightarrow0.
\end{align*}
Hence $T_{\Omega,\epsilon,R}(\vec f^{(n)})\to T_{\Omega,\epsilon,R}(\vec f)$ in $L^p$. Along a common subsequence for all rational windows, endpoint continuity gives
\[
 T_\Omega^{**}(\vec f)(x)\le\liminf_{n\to\infty}T_\Omega^{**}(\vec f^{(n)})(x)\quad\text{a.e.}
\]
By Fatou's lemma and the uniform approximation bounds, the maximal estimate extends to the full domain.

First suppose the factors indexed by $I$ are smooth and compactly supported. Fix $L\ge1$. For $i\notin I$, set $h_i=f_i\one_{B(0,L+1)}$, and for $i\in I$, set $h_i=f_i$. All $h_i$ are bounded and compactly supported. In particular we may take $r_i=2m$ for every $i$, so that $1/r=\sum_i1/r_i=1/2$. On $B(0,L)$, $T_{\Omega,\epsilon,1}(\vec f)=T_{\Omega,\epsilon,1}(\vec h)$ for $0<\epsilon<1$.
Approximate $h_i$ by $h_i^{(n)}\in C_c^\infty$ in $L^{r_i}$. Spherical cancellation gives convergence for the smooth tuples. The oscillation of the original inner integrals on $B(0,L)$ therefore satisfies
\begin{align*}
 &\left\|\lim_{a\downarrow0}\sup_{0<\epsilon,\epsilon'<a}
 |T_{\Omega,\epsilon,1}(\vec f)-T_{\Omega,\epsilon',1}(\vec f)|\right\|_{L^r(B(0,L))}\\
 &\qquad\lesssim\norm\Omega_{\LL}\sum_{i=1}^m\norm{h_i-h_i^{(n)}}_{r_i}
 \prod_{l\ne i}(\norm{h_l}_{r_l}+\norm{h_l^{(n)}}_{r_l})\longrightarrow0.
\end{align*}
Let $L\to\infty$. This gives almost-everywhere convergence at zero.

For convergence at infinity, choose $i\in I$. At fixed $x$, compact support in position $i$ implies $r|\theta_i|\le C_x$ wherever the integrand is nonzero. Hence, for $R\ge1$,
\begin{align*}
 &\int_{|\vec y|>R}|K_\Omega(\vec y)|\prod_{l=1}^m|f_l(x-y_l)|\dd\vec y\\
 &\qquad\lesssim_{\vec f,m,d}\int_{\Sph^{md-1}}|\Omega(\theta)|\log^+\left(\frac{C_x}{R|\theta_i|}\right)\dd\nu(\theta).
\end{align*}
Since $\nu\{\theta:|\theta_i|<t\}\lesssim_{m,d}t^d$ for $0<t<1/2$, the layer-cake formula gives, for $0<\eta<d$,
\[
 \int |\theta_i|^{-\eta}\dd\nu
 \le 2^\eta+\eta\int_0^{1/2} t^{-\eta-1}\nu\{\theta:|\theta_i|<t\}\dd t<\infty.
\]
Orlicz H\"older therefore gives
\[
 \int |\Omega(\theta)|(1+\log^+(1/|\theta_i|))\dd\nu(\theta)\lesssim_{m,d}\norm\Omega_{L\log L}.
\]
For fixed $x$, the additional constant $\log^+ C_x$ is harmless. Dominated convergence shows that the tail tends to zero. Thus the joint limit exists for the present tuples.

Finally approximate only the factors with indices in $I$, leaving the bounded factors unchanged. Let $\vec f^{(n)}$ be such a tuple and define
\[
 \mathcal O(\vec f)\coloneqq\lim_{\substack{a\downarrow0\\b\uparrow\infty}}\sup_{\substack{0<\epsilon,\epsilon'<a\\R,R'>b}}|T_{\Omega,\epsilon,R}(\vec f)-T_{\Omega,\epsilon',R'}(\vec f)|.
\]
By the joint convergence of $\vec f^{(n)}$, multilinearity and the maximal double-truncation bound already proved,
\[
 \norm{\mathcal O(\vec f)}_p\lesssim\norm\Omega_{\LL}
 \sum_{i\in I}\norm{f_i-f_i^{(n)}}_{p_i}\prod_{l\ne i}(\norm{f_l}_{p_l}+\norm{f_l^{(n)}}_{p_l})\longrightarrow0.
\]
Hence $\mathcal O(\vec f)=0$ almost everywhere. Since $|T_{\Omega,\epsilon,R}(\vec f)-T_\Omega(\vec f)|\le2T_\Omega^{**}(\vec f)\in L^p$, dominated convergence proves the joint $L^p$ convergence. The outer limits and the equality of the two principal values follow from the argument in \Subsecref{subsec:background}. In particular, $|T_{\Omega,\epsilon}(\vec f)-T_\Omega(\vec f)|\le2T_\Omega^{**}(\vec f)$, so dominated convergence also gives convergence of the lower truncations in $L^p$.
\end{proof}

\subsubsection{The Orlicz threshold and sharp norm growth}\label{subsec:critical-lower}
The proof of necessity uses the logarithmic singularity of the Fourier multiplier. We first construct a single unbounded multiplier from a function in $L^\Phi$. We then use bounded equatorial bands to obtain the quantitative norm comparisons. These are two different constructions.
\begin{proof}[Proof of \Corref{orlicz} and \Remref{sharp-growth}]

If $\Phi(t)\gtrsim t\log(e+t)$ for large $t$, the Orlicz embedding $L^\Phi\subseteq\LL$ follows directly from the Luxemburg modular on the probability sphere. \Thmref{main} proves (ii), which implies (iii) by the pointwise domination $|T_\Omega|\le T_\Omega^{**}$ and the embedding $L^p\subseteq L^{p,\infty}$. We prove that (iii) fails if (i) fails.

For necessity, fix $e_0\in\Sph^{md-1}$. We will concentrate the mass of $\Omega$ where $|\theta\cdot e_0|$ is small. For bounded even functions on the sphere satisfying \eqref{meanzero}, the principal-value multiplier at $\vec{\xi}\ne0$ is
\begin{equation}\label{multiplier}
 \mu_\Omega(\vec{\xi})=-|\Sph^{md-1}|\int\Omega(\theta)\log|\theta\cdot\vec{\xi}|\dd\nu(\theta).
\end{equation}
For the radial regularization, use
\[
 \int_0^\infty e^{-\epsilon r}\frac{\cos(2\pi rt)-e^{-r}}r\dd r
 =\log(1+\epsilon)-\tfrac12\log(\epsilon^2+4\pi^2t^2).
\]
The constant vanishes by \eqref{meanzero}. For even $\Omega\in L^1$, the same formula holds in $\mathcal S'$. Indeed, for $D>0$,
\[
 \sup_{\theta\in\Sph^{md-1}}\int_{|\vec\xi|\le D}|\log|\theta\cdot\vec\xi||\dd\vec\xi<\infty.
\]
Rotation invariance and scaling bound this integral by $C_{m,d}D^{md}(1+|\log D|)$. The regularized logarithms have the same local integrable domination for $0<\epsilon<1$. Fubini and dominated convergence justify the multiplier limit against Schwartz tests. In physical space, subtract the test function at zero on the unit ball and use spherical cancellation.

Suppose $\liminf_{t\to\infty}\Phi(t)/(t\log(e+t))=0$. Choose $t_k\to\infty$ with
\begin{align*}
 \Phi(t_k)&\le 2^{-2k}t_k\log(e+t_k),\qquad a_k=2^{-k}/\Phi(t_k),\\
 a_1&<1/16,\qquad a_{k+1}<a_k/4.
\end{align*}
We can also require $\log(1/(2a_k))\gtrsim_\Phi\log(e+t_k)$ since $\Phi(t)\ge\Phi(1)t$ for $t\ge1$. Set
\[
 E_k=\{\theta:a_k<|\theta\cdot e_0|<2a_k\},\quad G=\sum_k t_k\one_{E_k},\quad\text{and}\quad \Omega=G-\int G\dd\nu.
\]
The spherical coordinate density is comparable to one near zero, and the bands are disjoint. Hence
\begin{align*}
 \int\Phi(G)\dd\nu&\lesssim\sum_k a_k\Phi(t_k)<\infty,\\
 \int G\log(1/|\theta\cdot e_0|)\dd\nu&\gtrsim\sum_k a_kt_k\log(e+t_k)=\infty.
\end{align*}
In the second line the series is bounded below by a constant times $\sum_k2^k$. Convexity and the linear lower growth of $\Phi$ imply $G\in L^1$ and $\Omega\in L^\Phi$. The function on the sphere is even and satisfies \eqref{meanzero}. For $|e-e_0|<\epsilon<1/4$, $|e|=1$, \eqref{multiplier} gives, almost everywhere,
\[
 \mu_\Omega(e)/|\Sph^{md-1}|\ge\int G(\theta)\log\frac1{|\theta\cdot e_0|+\epsilon}\dd\nu(\theta)-C_{m,d}\norm G_1.
\]
The right side tends to infinity as $\epsilon\downarrow0$. Indeed, the logarithm is increasing and bounded below by $-\log(5/4)$, and $G\in L^1$. After adding this constant, monotone convergence applies. The mean-zero multiplier is homogeneous of degree zero. Thus it is arbitrarily large throughout conical neighborhoods of $e_0$ up to null sets.

Write $e_0=(\zeta_1,\ldots,\zeta_m)$. Choose Schwartz functions $u_i$, $1\le i\le m$, with nonnegative compactly supported smooth Fourier transforms and positive integrals of those transforms. For any $1\le p_i\le\infty$ with $0<p<\infty$, use
\[
 f_{i,R}(x)=R^{-d/p_i}e^{2\pi i\zeta_i\cdot x}u_i(x/R).
\]
Their indicated norms are independent of $R$. By the multiplier formula and the change $\xi_i=\zeta_i+R^{-1}\eta_i$,
\begin{align*}
 &R^{d/p}e^{-2\pi i R x\cdot\sum_{i=1}^m\zeta_i}T_\Omega(\vec{f}_R)(Rx)\\
 &\qquad=\int_{\R^{md}}\mu_\Omega(e_0+\eta/R)\prod_{i=1}^m\widehat u_i(\eta_i)
                       e^{2\pi i x\cdot\sum_{i=1}^m\eta_i}\dd\eta.
\end{align*}
Local integrability of $\mu_\Omega$ and compact Fourier support justify the identity. The physical principal value converges locally uniformly for Schwartz tuples, so the distributional identity also holds pointwise. Given $B>0$, choose $R$ sufficiently large and then $c>0$ sufficiently small, independent of $R$, so that on the joint Fourier support
\[
 \mu_\Omega(e_0+\eta/R)\ge B\quad\text{a.e.},\qquad\text{and}\qquad \cos(2\pi x\cdot\textstyle\sum_i\eta_i)\ge\tfrac12\quad(|x|\le c).
\]
Taking the real part gives
\begin{align*}
 |T_\Omega(\vec{f}_R)(Rx)|&\ge c_1 B R^{-d/p}\quad(|x|\le c),\\
 \norm{T_\Omega(\vec{f}_R)}_{p,\infty}&\gtrsim B.
\end{align*}
This direct test avoids duality and remains valid at $p=1$ with one $L^1$ factor, or even for $p<1$. As $B$ is arbitrary, it proves failure of the weak estimate for all the specified tuples. For each Schwartz tuple, $|T_\Omega(\vec f)|\le T_\Omega^{**}(\vec f)$, so the same lower bound holds for maximal truncations.

A quantitative version follows from the thin equatorial band $E_\delta=\{|\theta\cdot e_0|<\delta\}$ and $\Omega_\delta=\one_{E_\delta}-\nu(E_\delta)$. One has
\begin{align*}
 \nu(E_\delta)&\eqsim_{m,d}\delta,\\
 \mu_{\Omega_\delta}(e_0)&\gtrsim_{m,d}\delta\log(1/\delta),\\
 \norm{\Omega_\delta}_{L(\log L)^A}&\lesssim_{m,d,A}\delta[\log(e/\delta)]^A.
\end{align*}
By continuity of the multiplier away from zero and the preceding modulation test, for every tuple with finite target exponent,
\[
 \norm{T_{\Omega_\delta}}_{\prod_{i=1}^m L^{p_i}\to L^{p,\infty}}
 \gtrsim_{m,d,\vec p}\delta\log(1/\delta).
\]
Consequently, if $0\le A<1$, then
\[
 \frac{\norm{T_{\Omega_\delta}}_{\prod_{i=1}^m L^{p_i}\to L^{p,\infty}}}{\norm{\Omega_\delta}_{L(\log L)^A}}
 \gtrsim_{m,d,\vec p,A}[\log(e/\delta)]^{1-A}\longrightarrow\infty
 \qquad(\delta\downarrow0).
\]
This is the sharpness of the logarithmic power, already for the principal value and the weak target. In the exponent range of \Thmref{main}, for $0<u\le v$ and $1<q\le2$ the quantitative comparisons are
\begin{align}
 \sup_{\substack{\norm\Omega_1\le u\\\norm\Omega_\infty\le v}}
 \norm{T_\Omega}_{\prod_{i=1}^m L^{p_i}\to L^p}&\eqsim_{d,m,\vec{p}}u\log(e+v/u),\label{massheightsharp}\\
 \sup_{\norm\Omega_q\le1}\norm{T_\Omega}_{\prod_{i=1}^m L^{p_i}\to L^p}
 &\eqsim_{d,m,\vec{p}}(q-1)^{-1}.\label{qsharp}
\end{align}
Both suprema are restricted to mean-zero functions on the sphere, and the same comparisons hold for $T_\Omega^{**}$. For the upper bounds, \Thmref{main} and the Luxemburg norm give
\[
 \norm\Omega_{\LL}\lesssim u\log(e+v/u),\qquad
 \norm\Omega_{\LL}\lesssim(q-1)^{-1}\norm\Omega_q,\quad 1<q\le2.
\]
For \eqref{massheightsharp} use $\norm\Omega_1\le u$ and $\norm\Omega_\infty\le v$. For \eqref{qsharp} use $\log(e+t)\lesssim(q-1)^{-1}(1+t^{q-1})$.

For the lower bound in \eqref{massheightsharp}, choose $a_\delta=\nu(E_\delta)=u/(C_0v)$ with $C_0$ a sufficiently large fixed constant. Then
\[
 \norm{v\Omega_\delta}_1\le2va_\delta\le u,\quad \norm{v\Omega_\delta}_\infty\le v,\quad\text{and}\quad v\mu_{\Omega_\delta}(e_0)\gtrsim u\log(e+v/u).
\]
For the lower bound in \eqref{qsharp}, choose $a_\delta=a_0e^{-1/(q-1)}$ for a fixed small $a_0>0$. We have $\norm{\Omega_\delta/(2a_\delta^{1/q})}_q\le1$, while the multiplier of the normalized function at $e_0$ is bounded below by
\[
 c a_\delta^{1-1/q}\log(1/a_\delta)\gtrsim (q-1)^{-1}.
\]
The constants remain uniform as $q\downarrow1$. The same lower bounds hold for weak targets by the direct test.

\end{proof}

\subsubsection{Failure outside the strong-type range}\label{subsec:strong-failure}
\begin{proof}[Proof of \Corref{class}]
Sufficiency follows from $L(\log L)^A\subseteq L\log L$ for $A\ge1$ and \Thmref{main}. For $A<1$ with the exponents of \Thmref{main}, the lower bound in \Subsecref{subsec:critical-lower} rules out the estimate. We now prove failure outside that exponent range. For $p<1$, let $V=\{(z,\ldots,z):z\in\R^d\}$, $W=V^\perp$, and $k=(m-1)d$. With a nonnegative smooth cutoff $\chi$ equal to one near zero and supported in $[0,1/2)$, set
\begin{align*}
 G(\theta)&=\chi(|P_W\theta|)|P_W\theta|^{-k}\exp[-\sqrt{\log(e/|P_W\theta|)}],\\
 \Omega&=G-\int G\dd\nu.
\end{align*}
Here $P_W$ is the orthogonal projection onto $W$. The values of $G$ on $P_W\theta=0$ may be set to zero. The density of $t=|P_W\theta|$ is comparable to $t^{k-1}$ near zero. For every finite $A\ge0$,
\[
 \int G[\log(e+G)]^A\dd\nu\lesssim_A\int_0^{1/2}t^{-1}[\log(e/t)]^A e^{-\sqrt{\log(e/t)}}\dd t<\infty.
\]
Take $f\in C_c^\infty(B(0,2))$, $0\le f\le1$, equal to one on $B(0,1)$. For $R$ sufficiently large and $R\le|x|\le2R$, the supports force $|\vec y|\eqsim R$. Restrict the positive contribution to $\vec{y}=(z,\ldots,z)+w$ with $|z-x|<1/4$, $1/8<|w|<1/4$. This set has fixed positive volume, all factors equal one, and $|P_W(\vec{y}/|\vec{y}|)|\eqsim R^{-1}$. The subtracted mean has absolute contribution $O(R^{-md})$. Therefore
\begin{equation}
 T_\Omega(f,\ldots,f)(x)\gtrsim R^{-d}\exp[-C\sqrt{\log(e+R)}].
\end{equation}
Consequently, on $R\le|x|\le2R$, the weak quasi-norm satisfies
\[
 \norm{T_\Omega(f,\ldots,f)}_{p,\infty}\gtrsim R^{d(1/p-1)}e^{-C\sqrt{\log(e+R)}}\longrightarrow\infty\qquad(p<1).
\]
This uses the same fixed kernel and the same test function for every exponent tuple.

If $p=1$ and some $p_i=1$, every other factor exponent is infinite. The fixed smooth odd kernel in \Corref{single:strong-failure} excludes the strong $L^1$ estimate in every dimension. See the direct proof in \Subsecref{sec:single}.

For $p=\infty$, all $p_i=\infty$. The stronger failure of the BMO estimate in \Thmref{bmo} excludes the $L^\infty$ target. Together with \Corref{orlicz} and \Thmref{main}, these tests establish \Corref{class}.
\end{proof}
\subsection{Failure of the BMO endpoint}\label{subsec:bmohardy}
\subsubsection{A fixed continuous kernel with unbounded BMO norm}\label{sec:bmo}
\begin{proof}[Proof of \Thmref{bmo}]
We construct a single kernel and bounded tuples $\vec f_B$ whose mean oscillations grow like the divergent sum $L_B=\sum_{n=1}^B b_n$, where $b_n=\frac1{n\log(e+n)}$.
The kernel will be a uniformly convergent series, while the contribution of its $n$-th Fourier group at the matching spatial scales is bounded below by $cb_n$. Set $\mathcal I=(1.95,2.05)$ and $\ell=\log(2.05/1.95)$. For a real continuous function $w$ supported in $\mathcal I$, define
\begin{equation}\label{conekernel}
 K_w(u,v)=u^{-2}w(v/u)\quad(u>0),\qquad K_w(-u,-v)=-K_w(u,v).
\end{equation}
The kernel is zero on $u=0$. Choose $0\le\psi,\chi\le1$ smooth, with $\psi$ nonzero and supported in $(1,1.05)$, and $\chi$ supported in $(1.8,2.4)$ and equal to one on $[1.9,2.2]$. Write
\[
 R_k=2\pi H16^k/\ell,\quad J_n=\{2^n,\ldots,2^{n+1}-1\},\quad\text{and}\quad a_n=2^{-n/2}b_n\quad(n\ge1),
\]
where $H$ is a positive integer. All constants below may depend on the fixed cutoffs and the dimensions. We choose $H$ after fixing a bounded observation region.

For $t\in\mathcal I$ set $z=\ell^{-1}\log(t/1.95)\in(0,1)$. Fix a nonzero $0\le\zeta\in C_c^\infty((0,1))$. For each $n$, choose signs $e_k\in\{-1,1\}$, $k\in J_n$, such that
\begin{equation}\label{Khin}
 S_n(z)=\sum_{k\in J_n}e_k e^{-iR_k\log t(z)}\quad\text{and}\quad \int_0^1|\Re S_n(z)|\dd z\gtrsim 2^{n/2}.
\end{equation}
Indeed, the real cosines have distinct integral frequencies $H16^k$ and each has squared integral $1/2$. Khintchine's inequality and the inequality $(\sum_k c_k^2)^{1/2}\ge 2^{-n/2}\sum_k c_k^2$ for $|c_k|\le1$ give \eqref{Khin} after averaging over signs.

Let $N_n=H16^{2^{n+1}-1}$ and $L_n=H16^{2^n}$. With $\widehat{\mathcal F}_N(k)=(1-|k|/N)_+$ denoting the Fej\'er multiplier on the unit circle, set
\[
 W_n=(2\mathcal F_{2N_n}-\mathcal F_{N_n})*\sgn(\Re S_n)-\int_0^1\sgn(\Re S_n).
\]
The multiplier is one on $[-N_n,N_n]$ and vanishes outside $[-2N_n,2N_n]$. Thus the smoothing retains the correlation with $S_n$ and gives
\begin{align}
 \norm{W_n}_\infty&\le4, & \norm{W_n'}_\infty&\lesssim N_n,\notag\\
 \int_0^1 W_n&=0, & W_n(z+1/L_n)&=W_n(z),\notag\\
 \int_0^1 W_n\Re S_n&=\int_0^1|\Re S_n|\gtrsim2^{n/2}.\label{Wprop}
\end{align}
Bernstein's inequality gives the derivative bound. All frequencies of $S_n$ are multiples of $L_n$, which gives the period of $W_n$. Together with its zero mean, this yields $\norm{P_n}_\infty\lesssim L_n^{-1}$ for $P_n(z)=\int_0^zW_n(v)\dd v$. Averaging $\zeta$ over intervals of length $1/L_n$ and using the same period for $W_n\Re S_n$, we obtain
\begin{align}
 \int_0^1\zeta W_n\Re S_n
 &=\left(\int_0^1\zeta\right)\left(\int_0^1 W_n\Re S_n\right)+E_n,\notag\\
 |E_n|&\lesssim L_n^{-1}\norm{\zeta'}_\infty\int_0^1|W_n\Re S_n|\lesssim L_n^{-1}2^{n/2}.\label{weightedmean}
\end{align}
For $H$ sufficiently large the first line is bounded below by $c2^{n/2}$ for a fixed $c>0$.

Define one function on the spherical interval by
\begin{equation}\label{fixedw}
 w(t)=\frac{\zeta(z)}{t}\sum_{n\ge1}a_n W_n(z)\quad\text{and}\quad z=\ell^{-1}\log(t/1.95).
\end{equation}
Uniform convergence of the kernel and divergence of the operator values require two different sums:
\[
 \sum_{n\ge1}a_n=\sum_{n\ge1}\frac{2^{-n/2}}{n\log(e+n)}<\infty,
 \qquad \sum_{n\ge1}a_n2^{n/2}=\sum_{n\ge1}\frac1{n\log(e+n)}=\infty.
\]
In particular, $\norm w_\infty\lesssim\sum_n a_n$ and $w$ is continuous. By \eqref{weightedmean},
\[
 a_n\int_0^1\zeta W_n\Re S_n\dd z\gtrsim a_n2^{n/2}=b_n.
\]
The kernel is fixed, whereas the number of scales in the test functions will increase. Extend $w$ by zero outside $\mathcal I$. For $0<h<1/2$,
\begin{align}\label{modulusseries}
 \sup_{|z-z'|\le h}\left|\sum_{n\ge1}a_n(W_n(z)-W_n(z'))\right|
 &\lesssim\sum_{n\ge1}a_n\min(1,N_nh)\notag\\
 &\lesssim \frac{1}{[\log(e/h)]^{1/2}\log\log(e^e/h)\log\log\log(e^{e^e}/h)}.
\end{align}
If $h^{-1}\ge N_1$, choose $b$ with $N_b\le h^{-1}<N_{b+1}$. The ratios of consecutive $a_n$ are bounded above and below, and $N_n$ grows faster than geometrically. Thus
\begin{align*}
 \sum_{n\le b}a_nN_nh&\lesssim a_b N_bh\le a_b,\\
 \sum_{n>b}a_n&\lesssim a_{b+1}\lesssim a_b.
\end{align*}
In this range,
\[
 \log(e/h)\eqsim 2^b,\quad \log\log(e^e/h)\eqsim b,\quad\text{and}\quad \log\log\log(e^{e^e}/h)\eqsim\log(e+b).
\]
Substitute $a_b=2^{-b/2}/(b\log(e+b))$ to obtain \eqref{modulusseries}. If $h^{-1}<N_1$, use the uniform norm. Multiplication by $\zeta(z)/t$ and the smooth change of coordinates preserve this modulus. This proves \eqref{logmod} for the restriction of \eqref{conekernel} to the sphere.

For a positive integer $B$, define on the negative half-line
\begin{align}
 f_B(-s)&=\sum_{n=1}^B\sum_{k\in J_n}e_k\psi(s/R_k)\cos(R_k\log(s/R_k)),\notag\\
 g_B(-s)&=\sum_{n=1}^B\sum_{k\in J_n}\chi(s/R_k)\cos(R_k\log(s/R_k)),\qquad s>0.
\end{align}
Extend both by zero to the nonnegative half-line. Their supports within each sum are disjoint, so these are real smooth compactly supported functions of supremum norm at most one.

Fix $R_0>2$ and consider $|x|\le2R_0$. Take $H$ large enough that $2R_0/R_2$ is smaller than the fixed support margins. In \eqref{conekernel}, the positive cone and $v/u\in\mathcal I$ force the same scale in both factors. The negative cone contributes nothing. The change $u=x+R_ks$, $v=tu$ gives $K_w(u,v)\dd u\dd v=w(t)\dd t\dd u/u$. The full $k$-th scale contributes
\begin{equation}\label{BMOscale}
 C_k(x)=\frac{e_k}{2}\Re\int_{\mathcal I}w(t)e^{-iR_k\log t}F(x,t)\dd t+O_{R_0}(\norm w_\infty/R_k),
\end{equation}
where
\begin{equation}
 F(x,t)=\int \frac{\psi(s)}s e^{-ix(1-1/t)/s}\dd s,
 \qquad F_0=\int\psi(s)\dd s/s>0.
\end{equation}
To verify \eqref{BMOscale}, let
\[
 \phi_1=R_k\log s,\qquad\text{and}\qquad \phi_2=R_k\log(ts+(t-1)x/R_k).
\]
On the support of $\psi$, the second cutoff equals one, and
\begin{align*}
 \phi_1-\phi_2&=-R_k\log t-x(1-1/t)/s+O_{R_0}(R_k^{-1}),\\
 (s+x/R_k)^{-1}&=s^{-1}+O_{R_0}(R_k^{-1}),\\
 R_k^{-1}\partial_s(\phi_1+\phi_2)&=s^{-1}+\frac{t}{ts+(t-1)x/R_k}\gtrsim1.
\end{align*}
Use $2\cos\phi_1\cos\phi_2=\cos(\phi_1-\phi_2)+\cos(\phi_1+\phi_2)$. Integration by parts in the sum of the phases gives an error $O_{R_0}(R_k^{-1})$, uniformly in $t$. This yields \eqref{BMOscale}.
Further,
\begin{equation}\label{Fbounds}
 \sup_{t\in\mathcal I}|F(x,t)-F_0|\lesssim|x|\quad(|x|\le1),\qquad
 \sup_{t\in\mathcal I}|F(x,t)|\lesssim_A(1+|x|)^{-A}\quad(A\ge1).
\end{equation}
The latter follows by repeated integration by parts in $s$, since $1-1/t$ is separated from zero.

For arbitrary $m,d$, write $u=(y_1)_1$, $v=(y_2)_1$, and let $Z\in\R^{md-2}$ collect the remaining coordinates. Choose $0\le\eta\in C_c^\infty(B(0,1))$ with integral one when $md>2$. Define
\begin{equation}\label{liftnew}
 K(u,v,Z)=u^{-md}w(v/u)\eta(Z/u)\quad(u>0)\quad\text{and}\quad K(-u,-v,-Z)=-K(u,v,Z).
\end{equation}
When $md=2$ omit $Z$ and $\eta$. The restriction to the sphere is real and odd, is supported away from $u=0$ on the sphere, and satisfies \eqref{logmod} by \eqref{modulusseries}. Extend $f_B,g_B$ in the transverse coordinates by smooth flat cutoffs of norm at most one, and take the remaining $m-2$ functions to be such cutoffs. On a fixed observation cube with $|x_1|\le 2R_0$, choose the flat region large enough, depending on $B$, that the additional cutoffs equal one on the kernel support whenever the first factor is nonzero. This is possible since $|v|+|Z|\lesssim u\lesssim 1+\max_{k\in\bigcup_{n=1}^B J_n}R_k$. Complete scales integrate out $Z$ and obey \eqref{BMOscale} with $x$ replaced by $x_1$.

We must also control incomplete spatial scales, since the maximum uses hard radial windows. For this purpose use $t=v/u$, $Z'=Z/u$, and $\tau=|\vec{y}|/R_k$. Set $A(t,Z')=(1+t^2+|Z'|^2)^{1/2}$ and $h=x_1/R_k$. Then
\begin{align*}
 u/R_k&=\tau/A(t,Z'),\quad K(\vec{y})\dd \vec{y}=w(t)\eta(Z')\dd t\dd Z'\frac{\dd\tau}{\tau},\\
 s_1&=\tau/A(t,Z')-h,\quad s_2=t\tau/A(t,Z')-h.
\end{align*}
All nonzero contributions are contained in a fixed interval $c\le\tau\le C$ with $C/c<16$. Thus the radial supports of distinct scales are disjoint. The integrand for the $k$-th scale has, in addition to the cutoffs, the cosine product of $R_k\log s_1$ and $R_k\log s_2$. On its support these logarithms are smooth. At $h=0$ their sum and difference, differentiated in $\log t$ before multiplication by $R_k$, give
\begin{equation}\label{phaseDer}
 \partial_{\log t}(\log s_1-\log s_2)=-1,
 \qquad \partial_{\log t}(\log s_1+\log s_2)=1-\frac{2t^2}{1+t^2+|Z'|^2}.
\end{equation}
The second quantity is bounded away from zero since $t>1.95$ and $|Z'|\le1$. By compactness, these lower bounds and uniform bounds for the second derivatives persist for sufficiently small $|h|$. The smooth amplitudes and their first derivatives are bounded independently of $k,\tau,Z'$. One may localize to a fixed neighborhood of their supports where the logarithms are defined and \eqref{phaseDer} is separated from zero.

Let $H_{k,n}(x,\tau)$ be the radial density of the $k$-th spatial scale with the single summand $a_n\zeta(z)W_n(z)/t$ of \eqref{fixedw}. Thus its integral against $\dd\tau/\tau$ over a subinterval gives the corresponding radial contribution. If $k>\max J_n$, integration by parts in the oscillatory exponential gives $(1+N_n)/R_k$. If $k<\min J_n$, integration by parts using $W_n=P_n'$ gives $(1+R_k)/L_n$. On $J_n$ the size bound suffices. In both integrations by parts $\zeta$ removes the boundary terms. Hence
\begin{equation}\label{offdiag}
 \int_c^C |H_{k,n}(x,\tau)|\frac{\dd\tau}{\tau}
 \lesssim_{R_0} a_n\begin{cases}
 16^{\max J_n-k},&k>\max J_n,\\
 1,&k\in J_n,\\
 16^{k-\min J_n},&k<\min J_n.
 \end{cases}
\end{equation}
Indeed $(1+N_n)/R_k\lesssim16^{\max J_n-k}$ and $(1+R_k)/L_n\lesssim16^{k-\min J_n}$. Integration in $Z'$ and $\tau$ is over a fixed compact region. The constants are uniform on the observation cube, and \eqref{fixedw} justifies summing the densities.

For each $n$, $\sum_{k>\max J_n}16^{\max J_n-k}+\sum_{k<\min J_n}16^{k-\min J_n}\le2\sum_{l\ge1}16^{-l}$. Thus the different spherical and spatial groups contribute a summable error:
\begin{equation}\label{crosssum}
 \sum_{k\ge2}\sum_{n:\ k\notin J_n}\int_c^C |H_{k,n}(x,\tau)|\frac{\dd\tau}{\tau}\lesssim_{R_0}\sum_n a_n<\infty.
\end{equation}
The integral of the absolute kernel against the bounded factors over any one spatial scale is bounded by $C_{R_0}\norm w_\infty$, uniformly in the scale. This follows directly from the fixed compact ranges of $t,Z'$ and $\tau$ and the density $|w(t)|\eta(Z')\dd t\dd Z'\dd\tau/\tau$.

At the complete scales of group $J_n$, apply \eqref{BMOscale} to the corresponding summand. By \eqref{weightedmean}, the main term at $x_1=0$ is bounded below by $cb_n$, where $c>0$ is independent of $n$. Bessel's inequality for the orthogonal exponentials yields
\begin{align}
 &\sum_{k\in J_n}\left|a_n\ell\int_0^1\zeta(z)W_n(z)e^{-iR_k\log t(z)}G(t(z))\dd z\right|\notag\\
 &\qquad\lesssim a_n |J_n|^{1/2}\norm{\zeta W_n G(t(\cdot))}_2\lesssim b_n\norm G_\infty.\label{Besselnew}
\end{align}
Using $G=F(x_1,\cdot)-F_0$ and then $G=F(x_1,\cdot)$ in \eqref{Besselnew}, the estimates \eqref{Fbounds} show that group $J_n$ contributes at least $(c-C\delta)b_n$ when $|x_1|\le\delta$, whereas its full-scale main terms on $R_0\le x_1\le2R_0$ have sum of absolute values at most $C_A R_0^{-A}b_n$. The errors in \eqref{BMOscale} sum to $O_{R_0}(1)$ over all $k$, and \eqref{crosssum} absorbs the other Fourier groups. First fix a small $\delta>0$, next a large $R_0$, and finally a sufficiently large integer $H$. With $E=[-\delta,\delta]$ and $G=[R_0,2R_0]$, the constructed tuples $\vec{f}_B$ satisfy
\begin{align}
 \inf_{x_1\in E} T_\Omega(\vec{f}_B)(x)&\ge c_0 L_B-C_{R_0},\label{nearnew}\\
 \sup_{x_1\in G}\sum_{k\in\cup_{n\le B}J_n}|C_k(x)|&\le \tfrac14c_0 L_B+C_{R_0}.\label{farnew}
\end{align}
The suprema and infima here and below are taken inside the observation cube, with the transverse coordinates in a common fixed subcube. This choice is independent of $B$.

Any radial window contains a consecutive set of complete scales and at most two incomplete scales. For an incomplete scale the bound $C_{R_0}\norm w_\infty$ follows from the density following \eqref{crosssum}. Thus \eqref{farnew} gives
\begin{equation}
 \sup_{x_1\in G} T_\Omega^{**}(\vec{f}_B)(x)\le \tfrac14c_0L_B+C_{R_0}.
\end{equation}
On $E$, a single finite radial window contains all contributing scales. The classical maximum also dominates $|T_\Omega(\vec f_B)|$ by the inner limit, since the test tuple is compactly supported. On $G$, the classical maximum is bounded above by the double maximum, and \eqref{farnew} bounds the absolute value of the principal value.

Choose a fixed cube $Q$ containing the two observation subregions $E_d,G_d$ of positive measure corresponding to $E,G$. For $U_B$ equal to any of $T_\Omega(\vec f_B)$, $T_\Omega^{*}(\vec f_B)$, and $T_\Omega^{**}(\vec f_B)$,
\begin{align}
 2\av_Q|U_B-(U_B)_Q|&\ge \frac1{|Q|^2}\int_Q\int_Q|U_B(x)-U_B(y)|\dd x\dd y\notag\\
 &\ge \frac{|E_d||G_d|}{|Q|^2}\left(\tfrac34c_0 L_B-C_{R_0}\right).
\end{align}
As $B\to\infty$,
\[
 L_B=\sum_{n=1}^B\frac1{n\log(e+n)}\longrightarrow\infty,
 \qquad \sup_{B\ge1}\prod_{i=1}^m\norm{f_{i,B}}_\infty\le1.
\]
The observation cube, $H$ and the kernel in \eqref{fixedw}--\eqref{liftnew} have been fixed independently of $B$. Multiplication by a fixed positive normalization gives $\norm\Omega_\infty\le1$ and preserves divergence. A window containing the contributing scales on $Q$ proves failure of the uniformly truncated family as well. This proves the BMO assertions of \Thmref{bmo}.
\end{proof}

\subsection{The single-\texorpdfstring{$L^1$}{L1} endpoint on the line}\label{sec:single}
Throughout this subsection $d=1$. The off-support decay is contained in \Propref{multi:quadratic-local}, and its consequence for the bad functions is \Propref{multi:bad-distribution}. We now apply the latter to a decomposition of the arguments. The estimate at the weak $L^1$ target additionally uses the restricted-integral estimate \eqref{multi:deep-restricted} from its proof.

\subsubsection{Proof of the maximal weak estimate}
\begin{proof}[Proof of \Thmref{single:thm}]
We prove \eqref{single:main} and, at the same time, the weak bound for all tuples $1<p_i\le\infty$ with $0<p<\infty$ and $1/p=\sum_{i=1}^m1/p_i$. In the case of a single $L^1$ factor, permute the variables so that $p_1=1$. Otherwise choose a finite exponent as $p_1$. Assume by homogeneity that $\norm\Omega_\infty\le1$ and $\norm{f_i}_{p_i}\le1$.

It is enough to bound the measure of a level set at one fixed height. In fact, for $a>0$ and $f_i^{(a)}(x)=a^{-1/p_i}f_i(x/a)$, homogeneity of the kernel gives
\begin{equation}\label{multi:dilation}
 \norm{f_i^{(a)}}_{p_i}=\norm{f_i}_{p_i},\qquad\text{and}\qquad T_\Omega^{**}(\vec f^{(a)})(x)=a^{-1/p}T_\Omega^{**}(\vec f)(x/a).
\end{equation}
Thus $|\{T_\Omega^{**}(\vec f)>C\}|\le C'$ implies the desired weak estimate at every height, by taking $a=(\lambda/C)^p$.

The good tuple will use \Thmref{main} with one finite exponent and all other exponents infinite. Each remaining term will use \Propref{multi:bad-distribution} with just one bad factor. We decompose each finite-exponent factor at height one. The objective is to arrange that every term is either a good tuple or a tuple with exactly one bad factor. For each finite $p_i$, perform a dyadic Calder\'on--Zygmund decomposition of $f_i$. Write $f_i=f_i^0+b_i$, where $b_i=\sum_{J\in\mathcal J_i}b_{i,J}$ and $b_{i,J}=(f_i-(f_i)_J)\one_J$. The maximal bad intervals satisfy $1<\av_J|f_i|\le2$. By Jensen's inequality,
\begin{align*}
 \sum_{J\in\mathcal J_i}|J|&\le\sum_{J\in\mathcal J_i}\int_J|f_i|^{p_i}\le1,\\
 \int_J b_{i,J}&=0,\qquad\text{and}\qquad \norm{b_{i,J}}_1\le4|J|,\\
 \norm{f_i^0}_{p_i}&\le1,\qquad\text{and}\qquad \norm{f_i^0}_\infty\le2.
\end{align*}
For an infinite exponent take $f_i^0=f_i$ and $b_i=0$. The telescoping identity retains exactly one bad factor in each term:
\begin{align}\label{multi:telescoping}
 T_{\Omega,\epsilon,R}(\vec f)&=T_{\Omega,\epsilon,R}(f_1^0,\ldots,f_m^0)\notag\\
 &\quad+\sum_{i:p_i<\infty}T_{\Omega,\epsilon,R}(f_1^0,\ldots,f_{i-1}^0,b_i,f_{i+1},\ldots,f_m).
\end{align}
Let $v=\max(2,p_1)$. The selected first good factor satisfies $\norm{f_1^0}_v\le2^{1-p_1/v}$. By \Thmref{main},
\[
 \norm{T_\Omega^{**}(f_1^0,\ldots,f_m^0)}_v
 \lesssim_{m,v}\norm\Omega_{L\log L}\norm{f_1^0}_v\prod_{i=2}^m\norm{f_i^0}_\infty\lesssim_{m,\vec p}1.
\]
Here $\norm\Omega_{L\log L}\lesssim\norm\Omega_\infty\le1$ on the probability sphere. Chebyshev's inequality gives a bound for its level set.

For the term with $b_i$, permute position $i$ to the first position. The remaining factors in \eqref{multi:telescoping} must have exponents greater than one, as required by \Propref{multi:bad-distribution}. The only original exponent equal to one can occur in the good factor $f_1^0$ when $i>1$. In that case, $\norm{f_1^0}_2^2\le\norm{f_1^0}_\infty\norm{f_1^0}_1\le2$.
Together with $\sum_{J\in\mathcal J_i}|J|\le1$, this allows \Propref{multi:bad-distribution} for every summand of \eqref{multi:telescoping}, after normalization. Zero factors give zero. Chebyshev for the good tuple and the union bound give
\[
 |\{T_\Omega^{**}(\vec f)>C_{m,\vec p}\}|\lesssim_{m,\vec p}1.
\]
By \eqref{multi:dilation}, with $a=(\lambda/C_{m,\vec p})^p$,
\[
 |\{T_\Omega^{**}(\vec f)>\lambda\}|\lesssim_{m,\vec p}\lambda^{-p}\qquad(\lambda>0).
\]
Rescaling the norms proves the weak estimate.

For $R>0$, H\"older on the dyadic annuli gives
\begin{align*}
 &\int_{|\vec y|>R}|K_\Omega(\vec y)|\prod_{i=1}^m|f_i(x-y_i)|\dd\vec y\\
 &\qquad\lesssim_m\norm\Omega_\infty\sum_{k\ge0}(2^kR)^{-m}
 \prod_{i=1}^m\int_{|y_i|\le2^{k+1}R}|f_i(x-y_i)|\dd y_i\\
 &\qquad\lesssim_{m,\vec p}\norm\Omega_\infty R^{-1/p}\prod_{i=1}^m\norm{f_i}_{p_i}.
\end{align*}
In particular the outer tail vanishes uniformly. For finite factor exponents choose Schwartz functions $f_i^{(n)}\to f_i$ in $L^{p_i}$. Let $\mathcal O_0(\vec f)$ denote the Cauchy oscillation of $T_{\Omega,\epsilon,1}(\vec f)$ as $\epsilon\downarrow0$. The smooth tuples have zero oscillation. In the all-finite case, the oscillation is bounded by twice the sum of at most $m$ maximal truncations of the telescoping differences. The weak estimate gives
\[
 \norm{\mathcal O_0(\vec f)}_{p,\infty}\lesssim_{m,\vec p}\norm\Omega_\infty
 \sum_{i=1}^m\norm{f_i-f_i^{(n)}}_{p_i}\prod_{l\ne i}(\norm{f_l}_{p_l}+\norm{f_l^{(n)}}_{p_l})\longrightarrow0.
\]
Here a finite sum in $L^{p,\infty}$ uses its quasi-triangle inequality. Hence $\mathcal O_0(\vec f)=0$ almost everywhere, and the joint limit exists. The same estimate for differences proves uniqueness of the continuous extension from Schwartz tuples.

If some $p_i=\infty$, fix $L\ge1$ and replace only those factors by $h_i=f_i\one_{[-L-1,L+1]}$. Assign a finite exponent greater than one in each replaced position. Then for $x\in[-L,L]$,
\[
 T_{\Omega,\epsilon,1}(\vec f)(x)=T_{\Omega,\epsilon,1}(\vec h)(x),\qquad 0<\epsilon<1.
\]
Apply the all-finite case and let $L\to\infty$. The outer tail estimate gives joint convergence for the original tuple. Finally, the outer tail estimate and the inner limit identify the classical principal value, and $|T_\Omega(\vec f)|\le T_\Omega^{*}(\vec f)\le T_\Omega^{**}(\vec f)$.
\end{proof}

\subsubsection{The sharp \texorpdfstring{$L\log L$}{L log L} estimate at the weak \texorpdfstring{$L^1$}{L1} target}
\begin{proof}[Proof of \eqref{single:orlicz} in \Thmref{single:thm}]
Here $p_1=1$ and $p_i=\infty$ for $2\le i\le m$. By homogeneity assume $\norm{f_1}_{L^1}\le1$, $\norm{g_i}_\infty\le1$ for $2\le i\le m$, and $\int |\Omega|\log(e+|\Omega|)\dd\nu\le1$. We write $f=f_1$ and $\vec g\coloneqq(g_2,\ldots,g_m)$. It suffices to bound the measure of a level set at a fixed height, by \eqref{multi:dilation}.

We first record the comparison between radial truncations and truncations in the first variable. If $y_1\ne0$ and $a>0$, then the change to polar coordinates, followed by the substitution $y_1=r\theta_1$, gives
\begin{align}\label{single:orlicz-marginal}
 &\int_{\R^{m-1}}\one_{\{|(y_1,\vec y')|>a\}}\,|K_\Omega(y_1,\vec y')|\dd\vec y'\notag\\
 &\quad=\frac{|\Sph^{m-1}|}{|y_1|}\int_{\substack{y_1\theta_1>0\\|\theta_1|<|y_1|/a}}|\Omega(\theta)|\dd\nu(\theta).
\end{align}
Indeed, on the hemisphere $y_1\theta_1>0$, the map $\vec y'\mapsto (y_1,\vec y')/|(y_1,\vec y')|$ has surface Jacobian
\[
 \dd\sigma(\theta)=\frac{|y_1|}{|(y_1,\vec y')|^m}\dd\vec y'.
\]
Moreover, $|(y_1,\vec y')|=|y_1|/|\theta_1|$. This proves the identity for almost every $y_1$ and gives the unrestricted bound $C_m\norm\Omega_1/|y_1|$. For $l\ge0$ define $\mu_l\coloneqq\int_{\{|\theta_1|\le2^{-l}\}}|\Omega(\theta)|\dd\nu(\theta)$.
The spherical coordinate density is bounded near zero, so $\log^+(1/|\theta_1|)$ has an exponential moment of some positive order. Orlicz H\"older gives
\begin{equation}\label{single:orlicz-mass}
 \sum_{l\ge0}\mu_l\lesssim_m\int |\Omega(\theta)|(1+\log^+(1/|\theta_1|))\dd\nu(\theta)
 \lesssim_m\norm\Omega_{L\log L}\lesssim_m1.
\end{equation}
Decomposing $0<|y_1|\le\epsilon$ into $2^{-l-1}\epsilon<|y_1|\le2^{-l}\epsilon$ and using \eqref{single:orlicz-marginal}, we get
\begin{align}\label{single:orlicz-compare}
 |T_\epsilon(f,\vec g)(x)-U_\epsilon(f,\vec g)(x)|
 &\lesssim_m \sum_{l\ge0}\frac{\mu_l}{2^{-l}\epsilon}\int_{|y_1|\le2^{-l}\epsilon}|f(x-y_1)|\dd y_1\notag\\
 &\lesssim_m Mf(x)\norm\Omega_{L\log L}.
\end{align}
All integrals are absolutely convergent at almost every $x$ for each positive $\epsilon$, since the part $|y_1|>\epsilon$ is bounded by $C_m\epsilon^{-1}\norm\Omega_1\norm f_{L^1}$. These absolute bounds hold on the common full-measure set where $Mf$ is finite, for every positive radius.

Decompose $f=f^0+b$ at height one, with $b=\sum_J b_J$ and $\Lambda=\sum_J\ell_J\le1$, as in \eqref{multi:bad}. By \Thmref{main},
\[
 \norm{T_\Omega^{**}(f^0,\vec g)}_2\lesssim_m\norm\Omega_{L\log L}\norm{f^0}_2\lesssim_m1.
\]
For $x\notin\bigcup_J4J$, use the function $\mathcal B$ defined in \Subsecref{subsec:preliminary-estimates}. Each partially retained interval meets $x-\epsilon$ or $x+\epsilon$. Using the unrestricted version of \eqref{single:orlicz-marginal} and $\epsilon\gtrsim\ell_J$ for such an interval gives
\begin{equation}\label{single:orlicz-boundary}
 \sup_{\epsilon>0}|U_\epsilon(b,\vec g)(x)|\le\mathcal B(x)+C_m\norm\Omega_1.
\end{equation}
Indeed its contribution is at most $C_m\norm\Omega_1\norm{b_J}_1/\epsilon$. This argument is valid also for countably many intervals by absolute convergence at positive truncation radii.

It remains to estimate $\mathcal B$. Let $\Psi$ be any bounded function on the sphere, not necessarily of mean zero, with $u=\norm\Psi_1>0$, $v=\norm\Psi_\infty$. For a finite measurable set $E\subseteq\R$ and $j\ge1$, set $I_j(\Psi,E)\coloneqq\sum_J\int_{E\cap E_{J,j}}|T_\Psi(b_J,\vec g)(x)|\dd x$.
For $s\in J$, the restriction $x\in E_{J,j}$ gives $3R_J/4\le|x-s|\le9R_J/4$, where $R_J=2^j\ell_J$. Integrating first in the other variables, using the unrestricted marginal bound, and then in $x$ gives
\begin{equation}\label{single:orlicz-shellmass}
 I_j(\Psi,E)\lesssim_m\sum_J\norm{b_J}_1 u\lesssim_m u\Lambda.
\end{equation}
On the other hand, \eqref{multi:deep-restricted}, with all remaining exponents equal to infinity and with $\Psi/v$ in place of $\Omega$, gives
\[
 I_j(\Psi,E)\lesssim_m v2^{-j\delta}(1+|E|^{1/2}),\qquad \delta=1/(4m).
\]
Combining the two estimates and extending to countable families by monotone convergence yields
\[
 I_j(\Psi,E)\lesssim_m\min\{u\Lambda,v2^{-j\delta}(1+|E|^{1/2})\}.
\]
Choose $N=\lceil\delta^{-1}\log_2(e+v/u)\rceil$. Since $v2^{-N\delta}\le u$, summation gives
\begin{align}\label{single:orlicz-restricted}
 \sum_{j\ge1}I_j(\Psi,E)&\lesssim_m Nu\Lambda+v2^{-N\delta}(1+|E|^{1/2})\notag\\
 &\lesssim_m u\log(e+v/u)+u|E|^{1/2}.
\end{align}
The bound for the zero function is immediate.

Now let $\Psi_{-1}=\Omega\one_{\{|\Omega|<1\}}$ and $\Psi_k=\Omega\one_{\{2^k\le|\Omega|<2^{k+1}\}}$ for $k\ge0$. With $u_k=\norm{\Psi_k}_1$, $v_k=\norm{\Psi_k}_\infty$, the same modular estimate as in the proof of \eqref{smoothmax} gives
\[
 \sum_{k\ge-1}u_k\log(e+v_k/u_k)\lesssim1\quad\text{and}\quad \sum_{k\ge-1}u_k\le1.
\]
Zero layers contribute zero. For each $x$ outside $J$ the unrestricted marginal bound and $\norm{b_J}_1<\infty$ justify summing the integrals of the layers. Tonelli and \eqref{single:orlicz-restricted} therefore give
\begin{equation}\label{single:orlicz-B}
 \int_E\mathcal B(x)\dd x\le\sum_{k\ge-1}\sum_{j\ge1}I_j(\Psi_k,E)\lesssim_m 1+|E|^{1/2}.
\end{equation}
Apply the restricted-integral estimate to $E=\{\mathcal B>1\}\cap[-L,L]$ and let $L\uparrow\infty$. We get $|\{\mathcal B>1\}|\lesssim_m1$. The size of $\bigcup_J4J$, the weak maximal estimate for $Mb$, \eqref{single:orlicz-compare} and \eqref{single:orlicz-boundary} show that $T_\Omega^{**}(b,\vec g)$ has a level set of bounded measure at a fixed height. Together with the good-function estimate and dilation this proves \eqref{single:orlicz}.

Define the bounded mean-zero approximations
\[
 \Omega^{(n)}=\Omega\one_{\{|\Omega|\le n\}}-\int\Omega\one_{\{|\Omega|\le n\}}\dd\nu
\]
For each $\lambda>0$, dominated convergence for $\Phi_1(t)=t\log(e+t)$ gives
\[
 \int\Phi_1\left(\frac{|\Omega|\one_{\{|\Omega|>n\}}}{\lambda}\right)\dd\nu\longrightarrow0,
 \qquad\text{and}\qquad \norm{\Omega-\Omega^{(n)}}_{L\log L}\longrightarrow0.
\]
The marginal bound and \eqref{single:orlicz-compare} for $|\Omega|$ give absolute integrability on every compact window where $Mf<\infty$. Since the bounded kernels have a joint limit, the Cauchy oscillation $\mathcal O_\Omega$ over rational windows satisfies
\begin{align*}
 \mathcal O_\Omega(f,\vec g)&\le2T_{\Omega-\Omega^{(n)}}^{**}(f,\vec g),\\
 |\{\mathcal O_\Omega(f,\vec g)>\lambda\}|&\lesssim_m\lambda^{-1}\norm{\Omega-\Omega^{(n)}}_{L\log L}\longrightarrow0\qquad(\lambda>0).
\end{align*}
Endpoint continuity extends the zero oscillation to all windows.
\end{proof}

For the norm comparisons in \Remref{single:range-remark}, take a bounded $\Omega$ with $\norm\Omega_1\le u$ and $\norm\Omega_\infty\le v$. The Luxemburg estimate used in the proof of \eqref{massheightsharp} gives $\norm\Omega_{L\log L}\lesssim u\log(e+v/u)$.
For $1<q\le2$, the inequality $t\log(e+t)\lesssim (q-1)^{-1}(t+t^q)$ and convexity give $\norm\Omega_{L\log L}\lesssim (q-1)^{-1}\norm\Omega_q$.
Thus \eqref{single:orlicz} gives both upper bounds in \Remref{single:range-remark}. For the lower bounds, take the same even equatorial bands $\Omega_\delta$ and the same choices of their widths and normalizations as in the proof of \eqref{massheightsharp}--\eqref{qsharp}. The modulation test there gives the lower bound in the weak target, with $p_1=1$, $p_i=\infty$ for $i\ge2$, and $p=1$. This weak-target test proves both comparisons for the principal value and, by domination, for its maximal truncation.

\subsubsection{Sharpness of the weak endpoint}
\begin{proof}[Proof of \Corref{single:strong-failure}]
Let $d\ge1$, $S=\sum_{i=2}^m1/p_i$, and $1/p=1+S$. Take the fixed smooth odd function $\Omega(\theta)=(\theta_1)_1$ on the sphere. Choose $\varphi\in C_c^\infty(B(0,1))$, $\varphi\ge0$, and $\int\varphi=1$. For $0<\delta<2^{-12}$ set $N=\log(1/\delta)$ and
\[
 f_{1,\delta}(z)=\delta^{-d}\varphi(z/\delta),\qquad
 f_{i,\delta}(z)=N^{-1/p_i}\chi_\delta(z)|z|^{-d/p_i}\quad(2\le i\le m),
\]
where $0\le\chi_\delta\le1$ is smooth, vanishes outside $\delta<|z|<2$ and equals one for $2\delta\le|z|\le1$. For $p_i=\infty$ interpret both powers as one. Then $\norm{f_{1,\delta}}_1=1$ and $\norm{f_{i,\delta}}_{p_i}\lesssim_{d,p_i}1$.
For $x_1>|x|/2$ and $16\delta\le r=|x|\le1/4$, the sign of the kernel is nonnegative throughout the domain where the first factor is nonzero. In the variables $z_i=x-y_i$, restrict $z_1$ to $B(0,\delta)$ and $z_i$ to $B(x,r/8)$ for $i\ge2$. Then $|\vec y|\eqsim_{m,d}r$, $(y_1)_1\gtrsim r$, and $K_\Omega(\vec y)\gtrsim r^{-md}$. Consequently
\[
 T_\Omega(\vec f_\delta)(x)\gtrsim N^{-S}r^{-d/p}.
\]
The integrals are separated from the singularity by the support of the first factor. In polar coordinates on the indicated cone,
\[
 \norm{T_\Omega(\vec f_\delta)}_p^p\gtrsim N^{-Sp}\int_{16\delta}^{1/4}\frac{\dd r}{r}
 \gtrsim N^{1-Sp}=N^p.
\]
Thus the norm tends to infinity at least linearly in $N$. The same is true for the maximal truncation, which dominates the absolute value of the principal value on these smooth tuples.

For $d=1$, the bounded case of \Thmref{single:thm} and its proof give the weak estimate for every tuple with at most one $L^1$ factor. Honz\'ik~\Fullcite[Theorem~1.1]{Honzik} gives failure when at least two exponents equal one. This proves the weak characterization.

We prove the strong characterization for $p_i>1$ directly from the weak estimates, retaining any infinite exponents. Normalize $\norm\Omega_\infty\le1$, $\norm{f_i}_{p_i}\le1$, and let $I=\{i:p_i<\infty\}$. Since $p<\infty$, $I\ne\varnothing$. Fix $1<q_i^-<p_i<q_i^+<\infty$ for $i\in I$. For $\lambda>0$, split each finite-exponent factor into
\[
 f_i^-=f_i\one_{\{|f_i|>\lambda^{p/p_i}\}}\quad\text{and}\quad f_i^+=f_i\one_{\{|f_i|\le\lambda^{p/p_i}\}}.
\]
By multilinearity of each truncation and the triangle inequality inside the supremum, the distribution at height $2^{|I|}\lambda$ is bounded by the sum of the distributions at height $\lambda$ of these finitely many tuples. In a fixed tuple write $q_i=q_i^-$ or $q_i^+$ according to the choice of factor, $q_i=\infty$ outside $I$, and $1/q=\sum_{i\in I}1/q_i$. Denote the selected function by $h_i(\lambda)$ for $i\in I$ and set
\[
 F_i(\lambda)=\lambda^{p(p_i-q_i)/p_i}\int|h_i(\lambda)|^{q_i}.
\]
The weak estimate for this tuple, multiplied by $\lambda^p$, is bounded by $C\prod_{i\in I}F_i(\lambda)^{q/q_i}$, because
\[
 \sum_{i\in I}\frac{q}{q_i}=1,\qquad
 \sum_{i\in I}\frac{q}{q_i}\frac{p(p_i-q_i)}{p_i}=p-q.
\]
By Tonelli, for either choice in a finite-exponent position,
\[
 \int_0^\infty F_i(\lambda)\frac{\dd\lambda}{\lambda}
 =\frac{p_i}{p|p_i-q_i|}\int|f_i|^{p_i}\lesssim_{p_i,q_i,p}1.
\]
H\"older's inequality in $\dd\lambda/\lambda$ now gives
\[
 \int_0^\infty\lambda^{p-1}|\{T_\Omega^{**}(\vec f)>2^{|I|}\lambda\}|\dd\lambda\lesssim_{m,\vec p}1.
\]
The distribution formula for the $L^p$ quasi-norm proves the strong bound, also for $p<1$. The fixed smooth kernel $\Omega(\theta)=(\theta_1)_1$ and the functions $f_{i,\delta}$ constructed above give failure when precisely one exponent equals one, while the weak counterexamples already exclude strong boundedness when at least two equal one. Hence the strong characterization holds on the line for all the stated exponents.
\end{proof}

\section{\texorpdfstring{Proof of \Propref{block}}{Proof of Proposition 2.1}}\label{sec:aux}
We prove \eqref{blockest}, \eqref{highest}, and \eqref{negest} in \Propref{block}. The first gives the logarithm in \eqref{height}, and the last two give summable tails.

\subsection{\texorpdfstring{Proof of \eqref{blockest}}{Proof of (2.2)}}\label{subsec:auxfreq}
\label{subsec:freqdecomp}
For \eqref{blockest}, we use the following reduction to one-variable Fourier projections. Fix a finite interval $I$ of physical indices and a finite set $J$ of relative frequencies. For each $x$, choose integers $a(x),b(x)\in I$ with $a(x)\le b(x)$. For a boundedly supported dual test function $h$, set
\begin{equation}\label{maskdef}
 \begin{gathered}
 h_k=h\one_{\{a(x)\le k\le b(x)\}},\qquad f_0=h,\\
 q_i=p_i\ (1\le i\le m),\quad q_0=p',\quad\text{and}\quad \sum_{i=0}^m\frac1{q_i}=1.
 \end{gathered}
\end{equation}
Every finite $q_i$ is greater than one. At least two are finite. Write $s=j-k$ and $w_k(r)\coloneqq\beta(2^{-k}r)$. For a smooth compactly supported symbol $P_i$ on $\R^d$, let $P_{i,s}f\coloneqq[P_i(2^{-s}\cdot)\widehat f]^\vee$, as in \Subsecref{subsec:notation}. A symbol supported away from the origin is called annular. A symbol supported in a fixed ball is called low-pass. Define
\[
 g_{i,s,j}=P_{i,s}f_i\quad(1\le i\le m)\quad\text{and}\quad g_{0,s,j}=P_{0,s}h_{j-s}.
\]
In particular, the projection at position $0$ acts on $h_{j-s}$.
\begin{proposition}[Reduction to one-variable projections]\label{sep:reduction}
Let $I$, $J$, $h$, and the exponents be as above. Then the linearized form
\begin{equation}\label{sep:linear}
 \sum_{j\in J}\sum_{k\in I}\int_{\R^d}B_{k,j}(\vec f)(x)h_k(x)\dd x
\end{equation}
is a finite sum of rapidly convergent Fourier series of forms of the type
\begin{equation}\label{sep:signed}
 \sum_{j\in J}\sum_s\int_{\R^d}\int_{\R^{md}}K_{j-s}(\vec y)\prod_{i=1}^m g_{i,s,j}(x-y_i)g_{0,s,j}(x)\dd\vec y\dd x.
\end{equation}
In each term there are two distinct annular positions $u,v\in\{0,\ldots,m\}$, at least one in $\{1,\ldots,m\}$. The other symbols are smooth and supported in fixed balls. The constants in smooth-symbol estimates grow at most polynomially in the Fourier series indices. Consequently the absolute value of \eqref{sep:signed} is bounded by a dimensional constant times
\begin{equation}\label{positive:form}
 \int_{\Sph^{md-1}}|\Omega(\theta)|\sum_{j\in J}\mathcal I_j(\theta)\dd\nu(\theta),
\end{equation}
where $\theta=(v_1,\ldots,v_m)$, $v_0=0$, and the positive radial integral is defined by
\begin{equation}\label{positive:integral}
 \mathcal I_j(\theta)\coloneqq\sum_s\int_0^\infty\int_{\R^d}w_{j-s}(r)\prod_{i=0}^m|g_{i,s,j}(x-rv_i)|\dd x\frac{\dd r}{r}.
\end{equation}
\end{proposition}
For $J=\{1,\ldots,N\}$ let $K=N+1$, and for $J=\{j\}$ with $j\le0$ let $K=1$. We claim that, uniformly for all $|v_i|\le1$ with $v_0=0$,
\begin{equation}\label{positive:bound}
 \sum_{j\in J}\mathcal I_j(\theta)\lesssim K\prod_{i=0}^m\norm{f_i}_{q_i}.
\end{equation}
For $|v_i|\le1$ we retain the definition \eqref{positive:integral}. By the decay of the projection kernels, for $x\in Q$ with $\ell(Q)=2^{-s}$,
\begin{equation}\label{cell}
 |g_{i,s,j}(x)|\lesssim\inf_Q Mf_i\quad(0\le i\le m).
\end{equation}

\label{subsec:square}
We use the following square-function estimates, including those for the interval-restricted test functions $h_{j-s}$.
\begin{lemma}[Square functions with interval masks]\label{masksquare}
With $h_k$ as in \eqref{maskdef}, let $P$ be a smooth annular symbol, let $h\in L^t$, $1<t<\infty$, and let $j$ be fixed. Then
\begin{equation}\label{maskglobal}
 \left\|\left(\sum_s|P_sh_{j-s}|^2\right)^{1/2}\right\|_t\lesssim_t\norm h_t.
\end{equation}
If $h\in L^\infty$ and $Q$ is a cube, then for $1<t<\infty$ and fixed $j,k$,
\begin{align}
 \left\|\left(\sum_{2^{-s}\le\ell(Q)}|P_sh_k|^2\right)^{1/2}\right\|_{L^t(Q)}&\lesssim |Q|^{1/t}\norm h_\infty,\label{masklocali}\\
 \left\|\left(\sum_{2^{-s}\le\ell(Q)}|P_sh_{j-s}|^2\right)^{1/2}\right\|_{L^t(Q)}&\lesssim |Q|^{1/t}\norm h_\infty.\label{masklocalj}
\end{align}
The same assertions hold when the masked functions are replaced by a fixed function.
\end{lemma}

\label{subsec:energy}
If $q_v=\infty$, the estimates \eqref{carplain} and \eqref{carweighted} below replace \eqref{maskglobal}. For a selected factor $f_v\in L^\infty$, write $H_{s,j-s}\coloneqq g_{v,s,j}$ and $H_*=\norm{f_v}_\infty$. To account for the radial shifts, define
\begin{align}
 A_s(z)&\coloneqq\sum_{j\in J}\int_0^\infty w_{j-s}(r)|H_{s,j-s}(z+rc)|^2\frac{\dd r}{r},\notag\\
 A_{s,w}(z)&\coloneqq\sum_{j\in J}\int_0^\infty w_{j-s}(r)|H_{s,j-s}(z+rc)|^2w(z-ra)\frac{\dd r}{r}.\label{radial:averages}
\end{align}
Here $a,c\in\R^d$ have lengths bounded by two and $w\ge0$ is a test function. These are the unweighted and weighted radial averages of $|H_{s,j-s}|^2$.
\begin{lemma}[Translated Carleson estimate]\label{car}
Let $Q$ be a cube. Then the unweighted averages in \eqref{radial:averages} satisfy
\begin{equation}\label{carplain}
 \sum_{2^{-s}\le\ell(Q)}\int_Q A_s\lesssim K|Q|H_*^2.
\end{equation}
If $w\ge0$, $w\in L^t$, and $1<b<t<\infty$, then
\begin{align}
 \sum_{2^{-s}\le\ell(Q)}\int_Q A_{s,w}&\lesssim_b K|Q|H_*^2\inf_Q W,\label{carweighted}\\
 W&=[M((M_{a+c}w)^b)]^{1/b}+[M_a(M(w^b))]^{1/b}\quad\text{and}\quad \norm W_t\lesssim_{b,t}\norm w_t.\notag
\end{align}
\end{lemma}

\begin{lemma}[Carleson embedding]\label{embed}
For the averages in \eqref{radial:averages}, let $G\ge0$ and write $G_s(z)\coloneqq\inf_{Q_s(z)}G$, where $Q_s(z)$ is the dyadic cube of side $2^{-s}$ containing $z$. Then the following estimates hold. If $1<u\le2$ and $G\in L^u$, then
\begin{equation}\label{embsmall}
 \norm{(\sum_s G_s^2 A_s)^{1/2}}_u\lesssim\sqrt K H_*\norm G_u.
\end{equation}
If $u>2$, $G\in L^u$, $t=(u/2)'$, $w\ge0$, $w\in L^t$, and $1<b<t$, then
\begin{equation}\label{emblarge}
 \sum_s\int G_s^2 A_{s,w}\lesssim K H_*^2\norm G_u^2\norm w_t.
\end{equation}
If $G\in L^1$, then
\begin{equation}\label{embone}
 \sum_s\int G_s A_s\lesssim K H_*^2\norm G_1.
\end{equation}
\end{lemma}

Let $l\ge1$ be an integer, $v\in\R^d$, $F_i\ge0$, and $v_i\in\R^d$ for $1\le i\le l$, with local indices $i$. Suppose
\[
 2\le b<\infty,\quad 1<r_i<\infty,\quad \alpha_i\ge0,\quad\text{and}\quad \frac2b+\sum_{i=1}^l\frac{\alpha_i}{r_i}=1.
\]
For arbitrary $t_s>0$ and measurable $U_s$, we claim that
\begin{align}\label{radial}
 &\sum_s\int_{1/2}^2\int |U_s(x+rt_sv)|^2\prod_{i=1}^l F_i(x+rt_sv_i)^{\alpha_i}\dd x\dd r\notag\\
 &\qquad\lesssim \norm{(\sum_s|U_s|^2)^{1/2}}_b^2\prod_{i=1}^l\norm{F_i}_{r_i}^{\alpha_i}.
\end{align}
If an accompanying factor has exponent $\infty$, its supremum is taken outside the integral before applying \eqref{radial}. An unused position can be represented by a zero power.

Suppose $q_u,q_v<\infty$. Set $F_i\coloneqq CM f_i$ for $i\ne u,v$, $t_s=2^{j-s}$, and $S_a\coloneqq(\sum_s|g_{a,s,j}|^2)^{1/2}$ for $a=u,v$. We claim that
\begin{align}\label{twofinite}
 &\sum_s\int_0^\infty\int_{\R^d}w_{j-s}(r)|g_{u,s,j}(x-rv_u)g_{v,s,j}(x-rv_v)|
 \prod_{i\ne u,v}F_i(x-rv_i)\dd x\frac{\dd r}{r}\notag\\
 &\qquad\lesssim\norm{S_u}_{q_u}\norm{S_v}_{q_v}\prod_{i\ne u,v}\norm{F_i}_{q_i}.
\end{align}

Write $t=q_u<\infty$, $q_v=\infty$, $U_{s,j}\coloneqq g_{u,s,j}$, and $H_{s,j-s}\coloneqq g_{v,s,j}$. Let $\mathcal F$ be the finite positions other than $u,v$, and set $\lambda_i=t'/q_i$ for $i\in\mathcal F$. Thus $\sum_{i\in \mathcal F}\lambda_i=1$. Since $1/t<1$, $\mathcal F\ne\varnothing$. For each fixed $i\in\mathcal F$ and each nonnegative $G\in L^{t'}$, write $G_s(z)\coloneqq\inf_{Q_s(z)}G$. We claim that
\begin{align}\label{oneinf}
 &\sum_{j\in J}\sum_s\int\!\int w_{j-s}(r)|U_{s,j}(x-rv_u)H_{s,j-s}(x-rv_v)|
 G_s(x-rv_i)\dd x\frac{\dd r}{r}\notag\\
 &\qquad\lesssim K\norm{f_u}_tH_*\norm G_{t'}.
\end{align}
We prove \eqref{radial}, \eqref{twofinite}, and \eqref{oneinf}, as well as \Propref{sep:reduction} and \Lemref{masksquare}--\Lemref{embed}, after the proof of \eqref{blockest}.

\begin{proof}[\textnormal{\bfseries Proof of \eqref{blockest}}]
By \Propref{sep:reduction} and $L^p$ duality, it suffices to prove \eqref{positive:bound}.

If $q_u,q_v<\infty$, then \eqref{cell}, \eqref{twofinite}, and \eqref{maskglobal}, including its fixed-function version, give
\[
 \mathcal I_j(\theta)\lesssim\prod_{i=0}^m\norm{f_i}_{q_i}\quad\text{and}\quad
 \sum_{j\in J}\mathcal I_j(\theta)\lesssim K\prod_{i=0}^m\norm{f_i}_{q_i}.
\]

If $q_u<\infty=q_v$, take $G=(CM f_i)^{1/\lambda_i}$ in \eqref{oneinf} for each $i\in\mathcal F$. Denote the corresponding left side by $I_i$. Since $t'/\lambda_i=q_i$, H\"older's inequality on the positive measure containing the selected factors and \eqref{oneinf} give, apart from the unselected $L^\infty$ norms,
\[
 \prod_{i\in\mathcal F}I_i^{\lambda_i}
 \lesssim K\norm{f_u}_tH_*\prod_{i\in\mathcal F}\norm G_{t'}^{\lambda_i}
 \lesssim K\norm{f_u}_tH_*\prod_{i\in\mathcal F}\norm{f_i}_{q_i}.
\]
Including the remaining supremum norms yields
\[
 \sum_{j\in J}\mathcal I_j(\theta)\lesssim K\prod_{i=0}^m\norm{f_i}_{q_i}.
\]
Interchange $u,v$ if $q_v<\infty=q_u$.

If $q_u=q_v=\infty$, let $\mathcal F\coloneqq\{i:0\le i\le m,\ q_i<\infty\}$. Since $\sum_{i\in\mathcal F}1/q_i=1$, we can separate the finite positions by H\"older. Set $F_i=CMf_i$ and $F_{i,s}(z)\coloneqq\inf_{Q_s(z)}F_i$. The constant $K$ is defined before \eqref{positive:bound}.
By \eqref{cell}, the product at all unselected positions is bounded by the product of $F_{i,s}$ at finite positions and the supremum norms at the other positions. To estimate the finite-position product, define
\begin{align*}
 I_i&=\sum_{j\in J}\sum_s\int_0^\infty\int_{\R^d}
 w_{j-s}(r)|g_{u,s,j}(x-rv_u)g_{v,s,j}(x-rv_v)|\\
 &\hspace{35mm}\times F_{i,s}(x-rv_i)^{q_i}\dd x\frac{\dd r}{r}
 \qquad(i\in\mathcal F).
\end{align*}
By H\"older on the positive measure containing the two selected factors,
\[
 \sum_{j\in J}\mathcal I_j(\theta)
 \lesssim\prod_{i\in\mathcal F} I_i^{1/q_i}
 \prod_{\substack{i\notin\mathcal F\\i\ne u,v}}\norm{f_i}_\infty.
\]
For a fixed $i\in\mathcal F$, translate to $z=x-rv_i$. For $a\in\{u,v\}$ write
\[
 D_a=\sum_{j\in J}\sum_s\int_0^\infty\int_{\R^d}
 w_{j-s}(r)|g_{a,s,j}(z+r(v_i-v_a))|^2 F_{i,s}(z)^{q_i}\dd z\frac{\dd r}{r}.
\]
The estimate \eqref{embone} in \Lemref{embed}, applied with $G=F_i^{q_i}$, gives
\[
 D_a\lesssim K\norm{f_a}_\infty^2\norm{F_i}_{q_i}^{q_i}
 \qquad(a=u,v).
\]
Consequently,
\begin{align*}
 I_i&\le D_u^{1/2}D_v^{1/2}
 \lesssim K\norm{f_u}_\infty\norm{f_v}_\infty\norm{f_i}_{q_i}^{q_i},\\
 \sum_{j\in J}\mathcal I_j(\theta)&\lesssim K\norm{f_u}_\infty\norm{f_v}_\infty
 \prod_{i\in\mathcal F}\norm{f_i}_{q_i}
 \prod_{\substack{i\notin\mathcal F\\i\ne u,v}}\norm{f_i}_\infty\\
 &=K\prod_{i=0}^m\norm{f_i}_{q_i}.
\end{align*}
Thus \eqref{positive:bound} holds uniformly in the directions and the interval endpoints. By \eqref{positive:form} and the coefficient summability in \Propref{sep:reduction},
\[
 \left|\sum_{j=1}^N\sum_{k\in I}\int B_{k,j}(\vec f)h_k\right|
 \lesssim (N+1)\norm\Omega_1\norm h_{p'}\prod_{i=1}^m\norm{f_i}_{p_i}.
\]
Choose the measurable endpoints maximizing the finite sum at each $x$ and absorb its complex phase into the test function. Taking the supremum over $\norm h_{p'}\le1$ gives the finite version of \eqref{blockest}, including $p=1$. Exhaust $\Z$ by increasing intervals $I$ and use monotone convergence of the maxima.
\end{proof}

We prove the auxiliary estimates in the order in which their hypotheses are established. The reduction \Propref{sep:reduction} and the bound \eqref{cell} are justified first.
\begin{proof}[Proof of \Propref{sep:reduction}]

To obtain the two annular positions in \Propref{sep:reduction}, let $C_0$ be a smooth cutoff equal to one on $B(0,2)$ and supported in $B(0,3)$. Let $L_0$ equal one on $B(0,\eta)$ and vanish outside $B(0,2\eta)$, with $\eta=(100m)^{-1}$. Set $\Gamma_0=C_0(1-L_0)$. On the joint annulus $1/2\le|\vec\zeta|\le2$, the product $\prod_{i=1}^m(\Gamma_0(\zeta_i)+L_0(\zeta_i))$ equals one. Thus
\begin{equation}\label{sep:cutoffs}
 \gamma(\vec\zeta)=\sum_{D\subseteq\{1,\ldots,m\}}\gamma(\vec\zeta)\prod_{i\in D}\Gamma_0(\zeta_i)\prod_{i\notin D}L_0(\zeta_i).
\end{equation}
The term $D=\varnothing$ in \eqref{sep:cutoffs} vanishes since $2\eta\sqrt m<1/2$. If two arguments are annular, they already provide the required pair. If only the $u$-th argument is annular, then
\[
 |\zeta_u|\ge\sqrt{1/4-4(m-1)\eta^2},\qquad
 \left|\sum_{i=1}^m\zeta_i\right|\ge|\zeta_u|-2(m-1)\eta>1/4.
\]
Thus the dual position supplies the second annular factor. We insert the corresponding test projection before expanding $\gamma$. When two actual arguments are selected, the test projection is low-pass.

For the separated form \eqref{sep:signed}, use the normalized frequency $\vec\zeta=2^{-s}\vec\xi$, where $s=j-k$. Choose a smooth Fourier multiplier symbol $P$ for the dual test function, equal to one at $-\sum_{i=1}^m\zeta_i$ on the relevant part of the joint annulus. Choose $P$ annular if the dual position is selected, and low-pass otherwise. For a fixed period $L>8$,
\[
 \gamma(\vec\zeta)=\sum_{\vec n\in\Z^{md}}c_{\vec n}e^{2\pi i\vec n\cdot\vec\zeta/L},\qquad |c_{\vec n}|\lesssim_D(1+|\vec n|)^{-D}\quad(D>0).
\]
Here the expansion is on the period cube. The individual cutoffs have support inside this cube, so no other period enters. For each choice of low and annular cutoffs, insert the dual projection $P_{0,s}$ with $P_0=P$ in the notation preceding \Propref{sep:reduction}. The resulting symbols of $P_{i,s}$, in the normalized variable of each actual argument, are of the form
\[
 \Gamma_0(\xi_i)e^{2\pi i n_i\cdot\xi_i/L}\qquad\text{or}\qquad L_0(\xi_i)e^{2\pi i n_i\cdot\xi_i/L}.
\]
Their projection estimates have at most polynomial growth in $n_i$, by the usual Schwartz-kernel bounds. It suffices to treat one separated term with two selected annular positions $u,v$, at least one of which belongs to $\{1,\ldots,m\}$.

Multiplying by $F_\Omega(2^{j-s}\vec\xi)$ with physical index $k=j-s$ gives the multiplier associated with $K_{j-s}$. Fourier inversion and the bilinear dual pairing now give \eqref{sep:signed} for each separated term. The rapid decay of the coefficients absorbs the polynomial growth of the symbol seminorms. Polar coordinates in \eqref{sep:signed}, followed by the triangle inequality, give \eqref{positive:form}.
\end{proof}
\begin{proof}[Proof of \eqref{cell}]
With $x\in Q$, $\ell(Q)=2^{-s}$, the Schwartz-kernel estimate gives, for a sufficiently large $D>d$,
\begin{align*}
 |g_{i,s,j}(x)|&\lesssim_D\sum_{l\ge0}2^{-l(D-d)}\av_{2^{l+2}Q}|f_i|\\
 &\lesssim\inf_Q Mf_i.
\end{align*}
For the masked test in \eqref{maskdef}, use $|h_k|\le|h|$. The constants grow at most polynomially in the modulation.
\end{proof}

\begin{proof}[Proof of \Lemref{masksquare}]
Let $P_s^{\mathrm t}$ denote the transpose of $P_s$ for the bilinear pairing $\int hU$, with symbol $P(-2^{-s}\xi)$. By the interval condition,
\begin{align*}
 \left|\sum_s\int P_s h_{j-s}(x)U_s(x)\dd x\right|
 &\le\int |h(x)|\sup_{A\le B}\left|\sum_{s=A}^B P_s^{\mathrm t}U_s(x)\right|\dd x.
\end{align*}
For fixed $x$, the condition $a(x)\le j-s\le b(x)$ is an interval condition in $s$. We can therefore estimate it through differences of prefixes. Split $s$ into finitely many residue classes $\mathcal C$ so that consecutive annuli in each class are separated. Write $F_{\mathcal C}=\sum_{s\in\mathcal C}P_s^{\mathrm t}U_s$. A smooth low-pass symbol can be chosen equal to one on the support of $P_s^{\mathrm t}$ and zero on the support of the next projection in that class. Thus the prefix ending at $s\in\mathcal C$ is a low-pass projection of $F_{\mathcal C}$ at scale $2^s$. In particular,
\[
 \sup_{A\le B}\left|\sum_{s=A}^B P_s^{\mathrm t}U_s\right|\lesssim\sum_{\mathcal C}MF_{\mathcal C}.
\]
By the Littlewood--Paley inequality for sums with annular Fourier support and the vector-valued Hardy--Littlewood maximal inequality,
\begin{align*}
 \norm{F_{\mathcal C}}_{t'}
 &\lesssim\left\|\left(\sum_{s\in\mathcal C}|P_s^{\mathrm t}U_s|^2\right)^{1/2}\right\|_{t'}
 \lesssim\left\|\left(\sum_s|U_s|^2\right)^{1/2}\right\|_{t'},\\
 \left\|\sup_{A\le B}\left|\sum_{s=A}^B P_s^{\mathrm t}U_s\right|\right\|_{t'}
 &\lesssim\sum_{\mathcal C}\norm{MF_{\mathcal C}}_{t'}
 \lesssim\left\|\left(\sum_s|U_s|^2\right)^{1/2}\right\|_{t'}.
\end{align*}
By duality this proves \eqref{maskglobal}. To prove \eqref{masklocali} and \eqref{masklocalj}, set $h^{\rm loc}=h\one_{3Q}$ and $h^{\rm far}=h\one_{(3Q)^c}$. By the Littlewood--Paley square-function inequality for the fixed mask and \eqref{maskglobal} for the varying mask, for $v_s=k$ or $v_s=j-s$,
\[
 \left\|\left(\sum_{2^{-s}\le\ell(Q)}|P_s(h^{\rm loc}\one_{\{a(x)\le v_s\le b(x)\}})|^2\right)^{1/2}\right\|_{L^t(Q)}
 \lesssim_t\norm{h^{\rm loc}}_t\lesssim |Q|^{1/t}\norm h_\infty.
\]
For the far part, on $Q$,
\[
 |P_s(h_k\one_{(3Q)^c})|\lesssim_B (2^s\ell(Q))^{-B}\norm h_\infty
 \qquad(2^{-s}\le\ell(Q)).
\]
The far contribution is at most
\[
 |Q|^{1/t}\norm h_\infty\left(\sum_{2^{-s}\le\ell(Q)}(2^s\ell(Q))^{-2B}\right)^{1/2}\lesssim |Q|^{1/t}\norm h_\infty.
\]
This proves \eqref{masklocali} and \eqref{masklocalj}. The fixed-function case is identical with the masks removed.
\end{proof}

\begin{proof}[Proof of \Lemref{car}]
Write $\ell=\ell(Q)$. To prove \eqref{carweighted}, split the radial integral as follows:
\[
 r\le\ell:\ \text{fix }j\text{ and use }\eqref{masklocalj},\qquad
 r>\ell:\ \text{fix }k=j-s\text{ and use }\eqref{masklocali}.
\]
In the first range we count relative frequencies. In the second we count dyadic radial intervals. Both counts are bounded by a constant times $K$.

For $r\le\ell$, change variables $u=z+rc\in Q^*$ for a fixed dilation $Q^*$. The radial integral of $w(u-r(a+c))$ on $[2^{j-s-1},2^{j-s+1}]$ against $\dd r/r$ is bounded by $C M_{a+c}w(u)$. Then \eqref{masklocalj} and H\"older give
\begin{align*}
 &\sum_{j\in J}\int_{Q^*}\sum_{2^{-s}\le\ell}|H_{s,j-s}(u)|^2 M_{a+c}w(u)\dd u\\
 &\qquad\lesssim_b K|Q|H_*^2\left(\av_{Q^*}(M_{a+c}w)^b\right)^{1/b}.
\end{align*}

For $r>\ell$, fix $k=j-s$. The support of $w_k(r)$ forces $2^{k-1}\le r\le2^{k+1}$. Retain the restriction $2^{-s}\le\ell$. By H\"older on $Q$ and the local estimate \eqref{masklocali} on $Q+rc$,
\begin{align*}
 &\int_Q\sum_{\substack{s:\,2^{-s}\le\ell\\k+s\in J}}|H_{s,k}(z+rc)|^2w(z-ra)\dd z\\
 &\quad\le\left\|\left(\sum_{2^{-s}\le\ell}|H_{s,k}|^2\right)^{1/2}\right\|_{L^{2b'}(Q+rc)}^2
       \left(\int_{Q-ra} w^b\right)^{1/b}\\
 &\quad\lesssim_b |Q|H_*^2\left(\av_{Q-ra}w^b\right)^{1/b}.
\end{align*}
For $z_0\in Q$, $\av_{Q-ra}w^b\le M(w^b)(z_0-ra)$. Also, since $2^{-s}\le\ell$ and $j\le N$, $r\le2^{N+1}\ell$ in the positive block. For the nonpositive singleton, $r\le2\ell$. For each $k$ whose radial support meets $r>\ell$,
\[
 \int_{2^{k-1}}^{2^{k+1}}[M(w^b)(z_0-ra)]^{1/b}\frac{\dd r}{r}
 \lesssim [M_a(M(w^b))(z_0)]^{1/b}.
\]
At a given $r$ at most three $k$ occur, and the number of dyadic intervals in $\ell<r\le2^{N+1}\ell$ is $O(N+1)$. The sum of the large-$r$ terms is therefore bounded by $CK|Q|H_*^2[M_a(M(w^b))(z_0)]^{1/b}$. Taking the infimum over $z_0\in Q$ after adding the small-$r$ bound proves \eqref{carweighted}. The same arguments with $w=1$ give \eqref{carplain}. Finally,
\[
 \norm{[M((M_{a+c}w)^b)]^{1/b}}_t+\norm{[M_a(M(w^b))]^{1/b}}_t
 \lesssim_{b,t}\norm w_t,
\]
by the maximal inequalities at exponents $t$ and $t/b>1$.
\end{proof}

\begin{proof}[Proof of \Lemref{embed}]
For \eqref{embsmall}--\eqref{embone}, set $E_k=\{G\ge2^k\}$ and $\mathcal D_k=\{Q:2^k\le\inf_QG<2^{k+1}\}$ for $k\in\Z$. Define
\[
 V_k(z)=\sum_{Q\in\mathcal D_k}\one_Q(z)A_{s(Q)}(z)\quad\text{and}\quad \ell(Q)=2^{-s(Q)}.
\]
Let $\mathcal M_k$ be the maximal cubes of $\mathcal D_k$. Since $|E_k|<\infty$, they are disjoint, each $Q\in\mathcal D_k$ is contained in one of them, and
\[
 V_k\one_{E_k^c}=0,\qquad \sum_{Q_0\in\mathcal M_k}|Q_0|\le|E_k|.
\]
Applying \eqref{carplain} and \eqref{carweighted} on $Q_0\in\mathcal M_k$ gives
\[
 \int V_k\lesssim K H_*^2|E_k|,\qquad
 \sum_{Q\in\mathcal D_k}\int_Q A_{s(Q),w}\lesssim K H_*^2\int_{E_k}W.
\]
For $1<u\le2$, subadditivity and H\"older on $E_k$ yield
\begin{align*}
 \int(\sum_sG_s^2A_s)^{u/2}
 &\lesssim\sum_k 2^{ku}\int_{E_k}V_k^{u/2}\\
 &\le\sum_k2^{ku}|E_k|^{1-u/2}\left(\int V_k\right)^{u/2}\\
 &\lesssim K^{u/2}H_*^u\sum_k2^{ku}|E_k|\lesssim K^{u/2}H_*^u\norm G_u^u.
\end{align*}
For $u>2$, the weighted cube estimate \eqref{carweighted} gives
\[
 \sum_s\int G_s^2A_{s,w}\lesssim K H_*^2\sum_k2^{2k}\int_{E_k}W
 \lesssim K H_*^2\int G^2W.
\]
By H\"older and the $L^t$ estimate for $W$ in \Lemref{car},
\[
 \int G^2 W\le\norm G_u^2\norm W_{(u/2)'}\lesssim\norm G_u^2\norm w_{(u/2)'},
\]
This proves \eqref{emblarge}. For \eqref{embone}, the same grouping gives
\[
 \sum_s\int G_s A_s\lesssim KH_*^2\sum_k2^k|E_k|\lesssim KH_*^2\norm G_1.
\]
\end{proof}

\begin{proof}[Proof of \eqref{radial}]
Omit the zero powers in \eqref{radial} and translate to $y=x+rt_sv$. If no powers remain, $b=2$ and Fubini gives \eqref{radial}. Otherwise, let $l$ be the number of remaining powers. Choose $e_i$ by
\[
 \frac1{e_i}=\frac{\alpha_i}{r_i}+\frac{2}{bl},\qquad \sum_i\frac1{e_i}=1,\qquad\text{and}\qquad\frac{r_i}{\alpha_i e_i}>1.
\]
For every $t_s>0$, an average over $1/2\le r\le2$ along $rt_s(v_i-v)$ is bounded by a constant times $M_{v_i-v}$, including the zero direction. H\"older now gives
\begin{align*}
 &\int_{1/2}^2\prod_i F_i(y+rt_s(v_i-v))^{\alpha_i}\dd r\\
 &\qquad\lesssim\prod_i[M_{v_i-v}(F_i^{\alpha_i e_i})(y)]^{1/e_i},\\
 &\sum_s\int_{1/2}^2\int |U_s(x+rt_sv)|^2\prod_iF_i(x+rt_sv_i)^{\alpha_i}\dd x\dd r\\
 &\qquad\lesssim\int\sum_s|U_s(y)|^2\prod_i[M_{v_i-v}(F_i^{\alpha_i e_i})(y)]^{1/e_i}\dd y\\
 &\qquad\le\norm{(\sum_s|U_s|^2)^{1/2}}_b^2\prod_i\norm{M_{v_i-v}(F_i^{\alpha_i e_i})}_{r_i/(\alpha_i e_i)}^{1/e_i}\\
 &\qquad\lesssim\norm{(\sum_s|U_s|^2)^{1/2}}_b^2\prod_i\norm{F_i}_{r_i}^{\alpha_i}.
\end{align*}
The directional maximal theorem applies since $r_i/(\alpha_i e_i)>1$, with a constant uniform in the scales $t_s$ and directions.
\end{proof}

\begin{proof}[Proof of \eqref{twofinite}]
Rescale $r=t_s t$ on the support of $w_{j-s}$, where $1/2\le t\le2$. Since $1/q_u+1/q_v\le1$, either $q_u,q_v\ge2$, or one exponent is less than two.

If $q_u,q_v\ge2$, set $b_0=\sum_{0\le i\le m,\ i\ne u,v}1/q_i$. For $b_0>0$ choose $\lambda=(1/2-1/q_u)/b_0\in[0,1]$. Then
\[
 \frac{2}{q_u}+2\lambda b_0=1,\qquad\text{and}\qquad \frac{2}{q_v}+2(1-\lambda)b_0=1.
\]
To apply Cauchy--Schwarz, write $\widetilde g_i=g_{i,s,j}(x-rt_sv_i)$ and $\widetilde F_i=F_i(x-rt_sv_i)$. All integrals in the following display are over $1/2\le r\le2$ and $x\in\R^d$. Set $S_a\coloneqq(\sum_s|g_{a,s,j}|^2)^{1/2}$ for $a=u,v$. By \eqref{radial},
\begin{align*}
 &\sum_s\iint |\widetilde g_u\widetilde g_v|\prod_{i\ne u,v}\widetilde F_i\dd x\dd r\\
 &\quad\le\left(\sum_s\iint |\widetilde g_u|^2\prod_{i\ne u,v}\widetilde F_i^{2\lambda}\dd x\dd r\right)^{1/2}
 \left(\sum_s\iint |\widetilde g_v|^2\prod_{i\ne u,v}\widetilde F_i^{2(1-\lambda)}\dd x\dd r\right)^{1/2}\\
 &\quad\lesssim \norm{S_u}_{q_u}\prod_{i\ne u,v}\norm{F_i}_{q_i}^{\lambda}
 \norm{S_v}_{q_v}\prod_{i\ne u,v}\norm{F_i}_{q_i}^{1-\lambda}\\
 &\quad=\norm{S_u}_{q_u}\norm{S_v}_{q_v}\prod_{i\ne u,v}\norm{F_i}_{q_i}.
\end{align*}
This is \eqref{twofinite}. For $b_0=0$, $q_u=q_v=2$, and the same conclusion follows directly by Cauchy--Schwarz.

If $1<q_u<2<q_v$, translate to $y=x-rv_u$, take the square at the other position and dualize in $L^{q_u'/2}$. By Cauchy--Schwarz in $(s,r)$ and spatial H\"older, the positive form for fixed $j$ is bounded by
\[
 C\norm{\Big(\sum_s|g_{u,s,j}|^2\Big)^{1/2}}_{q_u}\norm{D}_{q_u'},
\]
where
\[
 D(y)^2=\sum_s\int_0^\infty w_{j-s}(r)|g_{v,s,j}(y+r(v_u-v_v))|^2
 \prod_{i\ne u,v}F_i(y+r(v_u-v_i))^2\frac{\dd r}{r}.
\]
Dualizing the square of the second norm with $w\in L^{(q_u'/2)'}$ gives the reciprocal identity
\[
 \frac2{q_v}+2\sum_{\substack{0\le i\le m\\i\ne u,v}}\frac1{q_i}+\frac1{(q_u'/2)'}=1.
\]
Since $q_u'>2$, $L^{q_u'/2}$ is a Banach space. Rescale $r=t_st$, so $\dd r/r=\dd t/t$ on $1/2\le t\le2$. In \eqref{radial}, the square exponent is $q_v$, the remaining factors have power $2$, and $w$ has power $1$. The displayed identity is the exponent relation in \eqref{radial}. For $S_v=(\sum_s|g_{v,s,j}|^2)^{1/2}$,
\begin{align*}
 \norm D_{q_u'}^2
 &=\sup_{\substack{w\ge0\\\norm w_{(q_u'/2)'}\le1}}\int_{\R^d}D(y)^2w(y)\dd y\\
 &\lesssim \norm{S_v}_{q_v}^2\prod_{i\ne u,v}\norm{F_i}_{q_i}^2.
\end{align*}
Taking square roots and multiplying by the $u$-square norm proves \eqref{twofinite}. Interchange $u,v$ when $q_v<2$.
\end{proof}

\begin{proof}[Proof of \eqref{oneinf}]

We first establish
\begin{equation}\label{joint:square}
 \left\|(\sum_{s,j}|U_{s,j}|^2)^{1/2}\right\|_t\lesssim\sqrt K\norm{f_u}_t.
\end{equation}
For ordinary projections, $U_{s,j}$ is independent of $j$, so the fixed-function version of \eqref{maskglobal} gives \eqref{joint:square}. If $U_{s,j}=P_sh_{j-s}$, take a finite array $V_{s,j}$ of test functions. Transposition and the interval condition in \eqref{maskdef} give
\begin{align*}
 \left|\sum_{s,j}\int P_sh_{j-s}V_{s,j}\right|
 &\le\int |h|\sum_{j\in J}\sup_{A\le B}\left|\sum_{s=A}^BP_s^{\mathrm t}V_{s,j}\right|\\
 &\le\sqrt K\norm h_t\left\|\left(\sum_{j\in J}\sup_{A\le B}\left|\sum_{s=A}^BP_s^{\mathrm t}V_{s,j}\right|^2\right)^{1/2}\right\|_{t'}.
\end{align*}
For each residue class $\mathcal C$ from the proof of \Lemref{masksquare}, let $F_{\mathcal C,j}=\sum_{s\in\mathcal C}P_s^{\mathrm t}V_{s,j}$. The interval bound in the proof of \Lemref{masksquare} and the vector-valued maximal theorem yield
\begin{align*}
 \left\|\left(\sum_j\sup_{A\le B}\left|\sum_{s=A}^BP_s^{\mathrm t}V_{s,j}\right|^2\right)^{1/2}\right\|_{t'}
 &\lesssim\sum_{\mathcal C}\left\|\left(\sum_j|MF_{\mathcal C,j}|^2\right)^{1/2}\right\|_{t'}\\
 &\lesssim\sum_{\mathcal C}\left\|\left(\sum_j|F_{\mathcal C,j}|^2\right)^{1/2}\right\|_{t'}\\
 &\lesssim\left\|\left(\sum_{s,j}|V_{s,j}|^2\right)^{1/2}\right\|_{t'}.
\end{align*}
The last inequality is the Littlewood--Paley inequality for sums with annular Fourier support, applied to the $\ell^2(J)$-valued functions $(P_s^{\mathrm t}V_{s,j})_{j\in J}$. Duality gives \eqref{joint:square}.

If $t\ge2$, translate to $z=x-rv_i$ and write
\[
 D(z)=\left(\sum_{s,j}\int w_{j-s}(r)|U_{s,j}(z+r(v_i-v_u))|^2\frac{\dd r}{r}\right)^{1/2}.
\]
If $t=2$, Fubini gives $\norm{D}_2^2\lesssim\sum_{s,j}\norm{U_{s,j}}_2^2$. If $t>2$, take $w\ge0$ with $\norm w_{(t/2)'}\le1$. Changing variables and averaging in $r$ gives
\begin{align*}
 \int D^2w&\lesssim\int\sum_{s,j}|U_{s,j}|^2 M_{v_i-v_u}w\\
 &\lesssim\left\|\left(\sum_{s,j}|U_{s,j}|^2\right)^{1/2}\right\|_t^2
 \norm{M_{v_i-v_u}w}_{(t/2)'}\lesssim K\norm{f_u}_t^2.
\end{align*}
Thus $\norm{D}_t\lesssim\sqrt K\norm{f_u}_t$. By Cauchy--Schwarz in $(s,j,r)$, H\"older and \eqref{embsmall}, the left side of \eqref{oneinf} is at most
\[
 \int D(z)\left(\sum_s G_s(z)^2 A_s(z)\right)^{1/2}\dd z
 \lesssim \norm D_t\sqrt K H_*\norm G_{t'}\lesssim K\norm{f_u}_tH_*\norm G_{t'},
\]
with $c=v_i-v_v$ in $A_s$.

If $1<t<2$, the required dual exponent is now $t'>2$, so we replace \eqref{embsmall} by the weighted estimate \eqref{emblarge}. Translate to the finite annular position $y=x-rv_u$. Cauchy--Schwarz separates the joint finite square from
\[
 \left(\sum_{s,j}\int w_{j-s}(r)|H_{s,j-s}(y+r(v_u-v_v))|^2G_s(y+r(v_u-v_i))^2\frac{\dd r}{r}\right)^{1/2}.
\]
Write $D_i(y)$ for the last displayed square function. With $a=v_u-v_i$ and $c=v_i-v_v$, change variables $z=y+ra$. By \eqref{emblarge},
\begin{align*}
 \norm{D_i}_{t'}^2
 &=\sup_{\substack{w\ge0\\\norm w_{(t'/2)'}\le1}}\int D_i(y)^2w(y)\dd y\\
 &=\sup_{\substack{w\ge0\\\norm w_{(t'/2)'}\le1}}\sum_s\int G_s(z)^2 A_{s,w}(z)\dd z\\
 &\lesssim K H_*^2\norm G_{t'}^2.
\end{align*}
Consequently the left side of \eqref{oneinf} is bounded by
\[
 \left\|(\sum_{s,j}|U_{s,j}|^2)^{1/2}\right\|_t\norm{D_i}_{t'}
 \lesssim K\norm{f_u}_t H_*\norm G_{t'}.
\]
This proves \eqref{oneinf} in the remaining range.
\end{proof}

\subsection{\texorpdfstring{Proof of \eqref{highest}}{Proof of (2.3)}}\label{subsec:highproof}
To prove \eqref{highest}, take $J=\{j\}$ with $j>0$ in \eqref{maskdef} and \Propref{sep:reduction}.
Fix $j\ge1$, $t_s=2^{j-s}$, $\lambda=2^j$. At each scale let $Q$ run over dyadic cubes of side $t_s$ and $\omega_Q$ be a smooth compactly supported translated and dilated partition of unity. For $B>3d+3$ and $1<r<2$, define the weighted local $L^r$ averages
\begin{equation}\label{local:averages}
 E_{i,Q,r}=\left(\frac1{|Q|}\int_{\R^d}|g_{i,s,j}(x)|^r(1+|x-c_Q|/t_s)^{-B}\dd x\right)^{1/r}.
\end{equation}
For the separated term, define the localized form
\begin{equation}\label{local:form}
 \Lambda_Q=\int_{\R^d}\omega_Q(x)\int_{\R^{md}}K_{j-s}(\vec y)
 \prod_{i=1}^m g_{i,s,j}(x-y_i)\,g_{0,s,j}(x)\dd\vec y\dd x.
\end{equation}
Summing $\Lambda_Q$ over $s,Q$ gives \eqref{sep:signed}. Rescaling $Q$ to a unit cube gives frequency $t_s2^s=2^j$. We use the following two estimates.
\begin{lemma}[Local Fourier decay]\label{localsmooth}
Let $1<r<2$ and let \eqref{local:averages} and \eqref{local:form} be as above. Then there exists $c_r>0$ such that
\begin{equation}\label{locdecay}
 |\Lambda_Q|\lesssim_r 2^{-c_rj}\norm\Omega_\infty |Q|\prod_{i=0}^m E_{i,Q,r}.
\end{equation}
\end{lemma}

For $1<r<\min(2,\min_{q_i<\infty}q_i)$, let $\mathcal D_s$ denote the dyadic cubes of side $t_s$.
\begin{lemma}[Summation of local averages]\label{local:sum:lemma}
Let the projections, local averages, and $r$ satisfy the conditions above. Then
\begin{equation}\label{local:sum}
 \sum_s\sum_{Q\in\mathcal D_s}|Q|\prod_{i=0}^m E_{i,Q,r}\lesssim\prod_{i=0}^m\norm{f_i}_{q_i}.
\end{equation}
\end{lemma}
\begin{proof}[\textnormal{\bfseries Proof of \eqref{highest}}]
By \Lemref{localsmooth}, \Lemref{local:sum:lemma}, and the decomposition \eqref{sep:signed},
\begin{align*}
 \sum_s\sum_{Q\in\mathcal D_s}|\Lambda_Q|
 &\lesssim 2^{-c_rj}\norm\Omega_\infty\sum_s\sum_{Q\in\mathcal D_s}|Q|\prod_{i=0}^m E_{i,Q,r}\\
 &\lesssim 2^{-c_rj}\norm\Omega_\infty\norm h_{p'}\prod_{i=1}^m\norm{f_i}_{p_i}.
\end{align*}
Summing the rapidly decaying Fourier coefficients, taking the dual norm as in the proof of \eqref{blockest}, and exhausting the physical indices give \eqref{highest}.
\end{proof}
\begin{proof}[Proof of \Lemref{local:sum:lemma}]
Fix $1<r<\min(2,\min_{q_i<\infty}q_i)$. For unselected positions, \eqref{cell} gives a local envelope
\[
 E_{i,Q,r}\lesssim\inf_Q F_i,\quad F_i=[M((M f_i)^r)]^{1/r},\quad\text{and}\quad\norm{F_i}_{q_i}\lesssim\norm{f_i}_{q_i}.
\]
For $x\in Q\in\mathcal D_s$, summation over dilates of $Q$ gives $E_{i,Q,r}\lesssim [M(|g_{i,s,j}|^r)(x)]^{1/r}$.
For a finite-exponent annular position, the vector-valued maximal inequality at $q_i/r>1$ and $2/r>1$, followed by \eqref{maskglobal} and its fixed-function version, gives
\begin{equation}\label{finiteenergy}
 \left\|\left(\sum_s\sum_{Q\in\mathcal D_s}\one_Q E_{i,Q,r}^2\right)^{1/2}\right\|_{q_i}
 \lesssim\left\|(\sum_s|g_{i,s,j}|^2)^{1/2}\right\|_{q_i}\lesssim\norm{f_i}_{q_i}.
\end{equation}
For an annular position with $q_i=\infty$, we use the following Carleson bound, uniform in $j$:
\begin{equation}\label{physicalcar}
 \sum_{Q\subseteq Q_0}|Q|E_{i,Q,r}^2\lesssim |Q_0|\norm{f_i}_\infty^2.
\end{equation}
Set $a_Q=|Q|E_{i,Q,r}^2$. We use the following two consequences of the Carleson bound \eqref{physicalcar}. If $1<u<\infty$ and $G\ge0$ belongs to $L^u$, then
\begin{equation}\label{physical:squareembedding}
 \left\|\left(\sum_Q\one_Q(a_Q/|Q|)(\inf_Q G)^2\right)^{1/2}\right\|_u
 \lesssim \norm{f_i}_\infty\norm G_u.
\end{equation}
If $G\ge0$ belongs to $L^1$, then
\begin{equation}\label{physical:oneembedding}
 \sum_Q a_Q\inf_QG\lesssim\norm{f_i}_\infty^2\norm G_1.
\end{equation}
In the following sums, $Q$ runs over $\bigcup_s\mathcal D_s$. For $i=u,v$, set
\[
 S_i(x)=\left(\sum_s\sum_{Q\in\mathcal D_s}\one_Q(x)E_{i,Q,r}^2\right)^{1/2}.
\]
For the remaining positions let
\[
 G=\prod_{i\ne u,v}F_i,\qquad G_Q=\inf_Q G,\qquad\text{and}\qquad \frac1b=\sum_{i\ne u,v}\frac1{q_i}.
\]
Then $1/q_u+1/q_v+1/b=1$ and $\norm G_b\lesssim\prod_{i\ne u,v}\norm{f_i}_{q_i}$. Write $\mathcal L=\sum_Q|Q|\prod_{i=0}^m E_{i,Q,r}$. If $q_u,q_v<\infty$, then by Cauchy--Schwarz and \eqref{finiteenergy},
\begin{align*}
 \mathcal L&\lesssim\int S_u S_v G\le\norm{S_u}_{q_u}\norm{S_v}_{q_v}\norm G_b\\
 &\lesssim\prod_{i=0}^m\norm{f_i}_{q_i}.
\end{align*}
If $q_u<\infty=q_v$, then $b=q_u'$ and \eqref{physical:squareembedding} for the $v$-th position gives
\begin{align*}
 \mathcal L&\lesssim\int S_u\left(\sum_Q\one_Q E_{v,Q,r}^2G_Q^2\right)^{1/2}\\
 &\lesssim\norm{S_u}_{q_u}\norm{f_v}_\infty\norm G_{q_u'}\lesssim\prod_{i=0}^m\norm{f_i}_{q_i}.
\end{align*}
Interchange $u,v$ if $q_v<\infty=q_u$. Finally, if $q_u=q_v=\infty$, then $b=1$. By \eqref{physical:oneembedding} at both selected positions,
\begin{align*}
 \mathcal L&\lesssim\left(\sum_Q |Q|E_{u,Q,r}^2G_Q\right)^{1/2}\left(\sum_Q |Q|E_{v,Q,r}^2G_Q\right)^{1/2}\\
 &\lesssim\norm{f_u}_\infty\norm{f_v}_\infty\norm G_1\lesssim\prod_{i=0}^m\norm{f_i}_{q_i}.
\end{align*}
This proves \eqref{local:sum}. The cube and embedding bounds \eqref{physicalcar}--\eqref{physical:oneembedding} used here are justified below.
\end{proof}

It remains to prove \eqref{physicalcar}--\eqref{physical:oneembedding} and \eqref{locdecay}.

\begin{proof}[Proof of \eqref{physicalcar}]
Since $r<2$, the square of the local $L^r$ average is bounded by the weighted second moment, with a fixed constant for the normalization of the weight. Write $L=\ell(Q_0)$. At fixed $t_s\le L$, the spatial decay factors satisfy
\[
 \sum_{\substack{Q\subseteq Q_0\\\ell(Q)=t_s}}(1+|x-c_Q|/t_s)^{-B}
 \lesssim (1+\dist(x,Q_0)/L)^{-(B-d)}.
\]
In fact the full lattice sum is uniformly bounded. If $\dist(x,Q_0)\ge L$, the left side is at most $C(L/t_s)^d(1+\dist(x,Q_0)/t_s)^{-B}$, which gives the stated decay. Consequently,
\begin{align*}
 \sum_{Q\subseteq Q_0}|Q|E_{i,Q,r}^2
 &\lesssim \int\sum_{s:t_s\le L}|g_{i,s,j}(x)|^2(1+\dist(x,Q_0)/L)^{-(B-d)}\dd x\\
 &\lesssim\sum_{l\ge0}2^{-l(B-d)}\int_{2^{l+2}Q_0}\sum_{s:t_s\le L}|g_{i,s,j}(x)|^2\dd x\\
 &\lesssim |Q_0|\norm{f_i}_\infty^2\sum_{l\ge0}2^{-l(B-2d)}.
\end{align*}
Here $2^{-s}\le t_s\le L$, so \eqref{masklocalj} and the fixed-function version of that estimate apply on every $2^{l+2}Q_0$. Since $B>2d$, the geometric sum is finite. This proves \eqref{physicalcar} uniformly in the relative frequency $j$.

\end{proof}
\begin{proof}[Proof of \eqref{physical:squareembedding} and \eqref{physical:oneembedding}]
For $G\in L^1$, the level-set grouping of \Lemref{embed} with the cube bound \eqref{physicalcar} gives
\[
 \sum_Q a_Q\inf_QG\lesssim\norm{f_i}_\infty^2\sum_k2^k|\{G\ge2^k\}|\lesssim\norm{f_i}_\infty^2\norm G_1.
\]
This is \eqref{physical:oneembedding}. If $1<u\le2$, set $V_k=\sum_{Q:\,2^k\le\inf_QG<2^{k+1}}\one_Q a_Q/|Q|$ and $E_k=\{G\ge2^k\}$. By \eqref{physicalcar}, $\int V_k\lesssim
orm{f_i}_\infty^2|E_k|$. As in the proof of \eqref{embsmall},
\begin{align*}
 \int\left(\sum_Q\one_Q\frac{a_Q}{|Q|}(\inf_QG)^2\right)^{u/2}
 &\lesssim\sum_k2^{ku}|E_k|^{1-u/2}(\int V_k)^{u/2}\\
 &\lesssim
orm{f_i}_\infty^u\sum_k2^{ku}|E_k|\lesssim
orm{f_i}_\infty^u
orm G_u^u.
\end{align*}
This proves \eqref{physical:squareembedding} for $1<u\le2$. If $u>2$, let $w\ge0$ with $\norm w_{(u/2)'}\le1$. Since $(\inf_QG)^2\av_Qw\le\inf_Q(G^2Mw)$, \eqref{physical:oneembedding} and the maximal theorem yield
\begin{align*}
 \sum_Q a_Q(\inf_QG)^2\av_Q w
 &\lesssim\norm{f_i}_\infty^2\int G^2Mw\\
 &\lesssim\norm{f_i}_\infty^2\norm G_u^2.
\end{align*}
Taking the supremum over $w$ proves \eqref{physical:squareembedding} for $u>2$.
\end{proof}
\begin{proof}[Proof of \Lemref{localsmooth}]
Translate by $c_Q$ and rescale by $t_s$ in \eqref{local:form}. The resulting frequency is $\lambda=2^j$. Choose an annular position $i_0\in\{1,\ldots,m\}$ and an even smooth annular symbol $\kappa$ equal to one on the rescaled frequency support. Define the convolution kernel $\kappa_\lambda=\mathcal F^{-1}[\kappa(\cdot/\lambda)]$ and set
\[
 w_B(x)=(1+|x|)^{-B},\qquad
 \widetilde g_i=\begin{cases}\kappa_\lambda*g_i,&i=i_0,\\g_i,&i\ne i_0.\end{cases}
\]
For the original band-limited functions $\widetilde g_i=g_i$. Denote the rescaled form with the inserted projection by $\Lambda(g_0,\ldots,g_m)$. We estimate this multilinear form on $L^1(w_B)$ and $L^2(w_B)$ in order to obtain \eqref{locdecay} by interpolation. On the support of the spatial cutoff and the compact annular kernel, $x$ and $z_i=x-y_i$ belong to a fixed ball $D$. Hence
\[
 |\Lambda|\lesssim\norm\Omega_\infty\int_D|\widetilde g_0(x)|\dd x\prod_{i=1}^m\int_D|\widetilde g_i(z_i)|\dd z_i
 \lesssim\norm\Omega_\infty\prod_{i=0}^m\norm{\widetilde g_i}_{L^1(w_B)}.
\] For $a=1,2$,
\begin{align*}
 w_B(x+z)&\le (1+|z|)^B w_B(x),\\
 \norm{\kappa_\lambda*g}_{L^a(w_B)}&\le\norm g_{L^a(w_B)}\int |\kappa_\lambda(z)|(1+|z|)^{B/a}\dd z\\
 &\lesssim \norm g_{L^a(w_B)}.
\end{align*}
Writing $\check\kappa=\mathcal F^{-1}\kappa$, we have $\kappa_\lambda(z)=\lambda^d\check\kappa(\lambda z)$. Since $\lambda\ge1$,
\[
 \int |\kappa_\lambda(z)|(1+|z|)^{B/a}\dd z
 \le\int |\check\kappa(z)|(1+|z|)^{B/a}\dd z<\infty.
\]
Thus
\[
 |\Lambda|\lesssim\norm\Omega_\infty\prod_{i=0}^m\norm{g_i}_{L^1(w_B)}.
\]
For the $L^2(w_B)$ estimate in \eqref{locdecay}, we first prove the coefficient bounds \eqref{seqdecay} and \eqref{low:coefficients}.

For the all-$L^2$ bound, take a sufficiently large fixed period $P_0$. The Fourier coefficients of the compact annular kernel are $b_{\mathbf k}=F_\Omega(\mathbf k/P_0)$ up to a fixed factor. Parseval and radial integration give
\begin{align*}
 \norm b_{\ell^2}&\lesssim\norm\Omega_\infty,\\
 |b_{\mathbf k}|&\lesssim\norm\Omega_\infty(1+|\mathbf k|)^{-1}.
\end{align*}
For the second inequality, the smooth radial cutoff gives
\begin{align*}
 |b_{\mathbf k}|&\lesssim\norm\Omega_\infty\int_{\Sph^{md-1}}(1+|\theta\cdot\mathbf k/P_0|)^{-2}\dd\nu(\theta)\\
 &\lesssim_{m,d,P_0}\norm\Omega_\infty(1+|\mathbf k|)^{-1}.
\end{align*}
For $\mathbf k\ne0$, write $u=\theta\cdot\mathbf k/|\mathbf k|$. Its density is bounded on $[-1/2,1/2]$, so
\[
 \int_{\Sph^{md-1}}(1+|\theta\cdot\mathbf k/P_0|)^{-2}\dd\nu(\theta)
 \lesssim\int_{-1/2}^{1/2}(1+|\mathbf k||u|/P_0)^{-2}\dd u+(1+|\mathbf k|/P_0)^{-2}
 \lesssim (1+|\mathbf k|)^{-1}.
\]
Thus, for $r_*=2m/(m-1)$ and any fixed $c_*>0$,
\begin{equation}\label{seqdecay}
 \norm{b\one_{\{|\mathbf k|\ge c_*\lambda\}}}_{\ell^{r_*}}
 \le\norm{b}_{\ell^2}^{2/r_*}\norm{b\one_{\{|\mathbf k|\ge c_*\lambda\}}}_{\ell^\infty}^{1-2/r_*}
 \lesssim\lambda^{-1/m}\norm\Omega_\infty.
\end{equation}

For arbitrary $m+1$ sequences $a_i$, set $t_*=2m/(m+1)$. Since
\[
 \frac1{r_*}+\frac1{t_*}=1\qquad\text{and}\qquad \sum_{i=0}^m\frac{t_*}{2}=m,
\]
H\"older and discrete Young imply
\begin{equation}\label{resonance}
 \sum_{k_1,\ldots,k_m}|b_{\mathbf k}|\prod_{i=1}^m|a_{i,k_i}|
 |a_{0,h-\sum_{i=1}^m k_i}|\le\norm b_{\ell^{r_*}}\prod_{i=0}^m\norm{a_i}_{\ell^2}.
\end{equation}
Indeed, with $h\in\Z^d$ fixed,
\begin{align*}
 \left(\sum_{\vec k}\prod_{i=1}^m |a_{i,k_i}|^{t_*}|a_{0,h-\sum_i k_i}|^{t_*}\right)^{1/t_*}
 &=\big[(|a_0|^{t_*}*\cdots*|a_m|^{t_*})(h)\big]^{1/t_*}\\
 &\le\prod_{i=0}^m\big\||a_i|^{t_*}\big\|_{2/t_*}^{1/t_*}=\prod_{i=0}^m\norm{a_i}_{\ell^2}.
\end{align*}

Choose a fixed $\eta\in C_c^\infty$ equal to one on all arguments of the local integral. Take the period large enough to contain these supports and the support of the annular kernel. Expand the localized functions on this period cube, using the projected function in position $i_0$. First take Fej\'er means of the localized functions and the kernel. Each Fourier coefficient of a mean is the original coefficient times a number in $[0,1]$, so the estimates below remain uniform. The means converge in $L^2$ on the period cube. The kernel means are uniformly bounded by $C\norm\Omega_\infty$. Continuity in the product of the local $L^1$ norms, followed by dominated convergence along an almost everywhere convergent subsequence of the kernel means, justifies the limit. If $a_{i,k}$ are the localized coefficients and $\omega_h$ the coefficients of the spatial cutoff, then
\[
 \norm{a_i}_{\ell^2}\lesssim\norm{g_i}_{L^2(w_B)}\ (0\le i\le m),\qquad\text{and}\qquad \sum_h|\omega_h|<\infty.
\]

Only the selected argument $i_0$ needs a frequency restriction. Let $c>0$ be smaller than the inner radius of the inserted annular projection. For $|k|/P_0\le c\lambda$, transpose that projection onto $\eta$ times the Fourier exponential. The resulting Fourier transform is
\[
 \kappa(\xi/\lambda)\widehat\eta(\xi+k/P_0).
\]
The two frequencies are separated by a constant multiple of $\lambda$. Denote this product by $b_{\lambda,k}(\xi)$. For any integer $L\ge0$ and $D>0$, Schwartz decay on the annulus and the product rule give
\[
 \sum_{|\alpha|\le L}\norm{\partial_\xi^\alpha b_{\lambda,k}}_1\lesssim_{D,L}\lambda^{d-D}.
\]
Choose $D>A+d$ and $L\ge N$. Fourier inversion and integration by parts then bound the inverse transform by $C_{A,N}\lambda^{-A}(1+|x|)^{-N}$. More explicitly, for its coefficient $a_{i_0,k}$ and $2N>B+d$,
\begin{align*}
 |a_{i_0,k}|&\lesssim_{A,N}\lambda^{-A}\norm{g_{i_0}}_{L^2(w_B)}\left(\int_{\R^d}(1+|x|)^{B-2N}\dd x\right)^{1/2},\\
 \sum_{|k|/P_0\le c\lambda}|a_{i_0,k}|^2&\lesssim_{A,N}\lambda^{d-2A}\norm{g_{i_0}}_{L^2(w_B)}^2.
\end{align*}
Choose $A>d/2+1/m$. Taking square roots gives
\begin{equation}\label{low:coefficients}
 \left(\sum_{|k|/P_0\le c\lambda}|a_{i_0,k}|^2\right)^{1/2}
 \lesssim\lambda^{d/2-A}\norm{g_{i_0}}_{L^2(w_B)}
 \le\lambda^{-1/m}\norm{g_{i_0}}_{L^2(w_B)}.
\end{equation}

Set $a_{i_0}^{\rm low}=a_{i_0}\one_{\{|k|/P_0\le c\lambda\}}$ and $b^{\rm high}=b\one_{\{|\mathbf k|\ge cP_0\lambda\}}$. Splitting the sum in \eqref{resonance} at $|k_{i_0}|=cP_0\lambda$ gives
\begin{align*}
 |\Lambda|&\lesssim\sum_h|\omega_h|\left(\norm{b^{\rm high}}_{\ell^{r_*}}\prod_{i=0}^m\norm{a_i}_{\ell^2}
 +\norm b_{\ell^{r_*}}\norm{a_{i_0}^{\rm low}}_{\ell^2}\prod_{i\ne i_0}\norm{a_i}_{\ell^2}\right)\\
 &\lesssim\lambda^{-1/m}\norm\Omega_\infty\prod_{i=0}^m\norm{g_i}_{L^2(w_B)},
\end{align*}
by \eqref{seqdecay} and \eqref{low:coefficients}. We have proved
\[
 \begin{aligned}
 |\Lambda|&\lesssim\norm\Omega_\infty\prod_{i=0}^m\norm{g_i}_{L^1(w_B)},\\
 |\Lambda|&\lesssim\lambda^{-1/m}\norm\Omega_\infty\prod_{i=0}^m\norm{g_i}_{L^2(w_B)}.
 \end{aligned}
\]
Interpolate on the common measure $w_B(x)\dd x$, with $1/r=(1-\vartheta)+\vartheta/2$. Since $\vartheta=2(1-1/r)$, this gives
\[
 |\Lambda|\lesssim_r\lambda^{-c_r}\norm\Omega_\infty\prod_{i=0}^m\norm{g_i}_{L^r(w_B)}\quad\text{and}\quad c_r=\frac{2(1-1/r)}m.
\]
Scaling back proves \eqref{locdecay}.
\end{proof}

\subsection{\texorpdfstring{Proof of \eqref{negest}}{Proof of (2.4)}}\label{subsec:lowproof}
We use spherical cancellation to gain the factor $2^j$ in the positive-form estimate \eqref{positive:bound}.
\begin{proof}[\textnormal{\bfseries Proof of \eqref{negest}}]
For $J=\{j\}$ with $j\le0$, \eqref{positive:bound} holds with $K=1$. Since $\int\Omega\dd\nu=0$, subtract the product at zero shift:
\begin{align*}
 &\prod_{i=1}^m g_{i,s,j}(x-rv_i)-\prod_{i=1}^m g_{i,s,j}(x)\\
 &\quad=-r2^s\int_0^1\sum_{l=1}^m (2^{-s}v_l\cdot\nabla g_{l,s,j})(x-\tau rv_l)
 \prod_{i\ne l}g_{i,s,j}(x-\tau rv_i)\dd\tau.
\end{align*}
On the support of $w_{j-s}$, $r2^s\le2^{j+1}$. The normalized derivative has symbol $2\pi i(v_l\cdot\xi)P(\xi)$ whenever the original symbol is $P(\xi)$. It therefore remains in the same annular or low-pass class, with uniform bounds for $|v_l|\le1$.

Apply \eqref{positive:bound} with directions $\tau v_i$ and the singleton $J=\{j\}$. For each separated term,
\begin{align*}
 &\left|\sum_s\int_{\R^d}\int_{\R^{md}} K_{j-s}(\vec y)
 \prod_{i=1}^m g_{i,s,j}(x-y_i)g_{0,s,j}(x)\dd\vec y\dd x\right|\\
 &\qquad\lesssim 2^j\int_0^1\norm\Omega_1\prod_{i=0}^m\norm{f_i}_{q_i}\dd\tau
 =2^j\norm\Omega_1\prod_{i=0}^m\norm{f_i}_{q_i}.
\end{align*}
Summation of the Fourier coefficients and duality prove \eqref{negest}. Together with \eqref{blockest} and \eqref{highest}, this completes the proof of \Propref{block}.
\end{proof}

\section{\texorpdfstring{Proof of \Propref{multi:quadratic-local}}{Proof of Proposition 2.2}}\label{sec:quadratic}\label{subsec:auxline}
We first state \eqref{single:sample}, \eqref{multi:series}, and \eqref{multi:fiber}, then prove \eqref{multi:quadratic-local-est} using them.
\subsection{Sampling estimate and logarithmic Fourier expansion}\label{sec:singleaux}\label{subsec:multi-group}
Let $k\in\Z$ and $\kappa=2\pi/16$. For $a\in C_c^\infty(\R\setminus\{0\})$ set
\begin{equation}\label{log:integral}
 G_{k,a}(s,\rho)\coloneqq\rho^{-1/2}\int g(t)a((t-s)/\rho)e^{ik\kappa\log|(t-s)/\rho|}\dd t,
 \qquad n_k=1+|k|.
\end{equation}
Here $G_{k,a}$ is the logarithmically modulated convolution integral used for sampling, with scale $\rho>0$ and amplitude $a$ extended by zero at the origin. The integer $n_k$ measures the size of the mode, including the zero mode.

\begin{lemma}[Logarithmic Fourier sampling]\label{single:sampling}
Let $N\ge1$, $g\in L^2(\R)$, and let $\mathcal J$ be a finite disjoint family of dyadic intervals. Set $\rho_J=N\ell_J$ for $J\in\mathcal J$. Then, for every $k\in\Z$,
\begin{equation}\label{single:sample}
 \sum_J\sup_{s\in J}|G_{k,a}(s,\rho_J)|^2
 \lesssim_a (1+N/n_k)\norm g_2^2.
\end{equation}
\end{lemma}

By homogeneity take $\norm\Omega_\infty=1$. Fix $j\ge1$ and set $r=2^j$, $R_J=r\ell_J$. Split $E_{J,j}$ into the two intervals $Q_J=\{x:R_J\le\sigma_0(x-c_J)<2R_J\}$ with $\sigma_0\in\{-1,1\}$. For $s\in J$, $x\in Q_J$, and $\vec t=(t_2,\ldots,t_m)$, use $v_i=(t_i-s)/(x-s)$ for $i\ge2$. Then
\begin{align*}
 K_\Omega(x-s,x-t_2,\ldots,x-t_m)&=|x-s|^{-m}a_{\sigma_0}(\vec v),\\
 a_{\sigma_0}(\vec v)&=\frac{\Omega\big(\sigma_0(1,1-v_2,\ldots,1-v_m)/\sqrt{1+\sum_{i=2}^m(1-v_i)^2}\big)}{(1+\sum_{i=2}^m(1-v_i)^2)^{m/2}}.
\end{align*}
Choose a nonnegative $\vartheta\in C_c^\infty((1/2,2))$ with $\sum_{h\in\Z}\vartheta(2^{-h}t)=1$ for $t>0$. For each $i\ge2$, choose $h_i\in\Z$ and $\sigma_i\in\{-1,1\}$, corresponding to the scale of $|v_i|$ and the sign of $t_i-s$. Set
\[
 \begin{gathered} \rho_i=2^{h_i}R_J,\quad N_i=r2^{h_i},\quad\text{and}\quad \tau_i=\min(r,N_i),\\ H=\max(0,h_2,\ldots,h_m),\qquad\text{and}\qquad A_{\vec h}=2^{-mH}.\end{gathered}
\]
On $(-8,8)^{m-1}$ define
\[
 q_{\vec h}(\vec w)=a_{\sigma_0}((\sigma_0\sigma_i2^{h_i}e^{w_i})_{i=2}^m)\prod_{i=2}^m\vartheta(e^{w_i}).
\]
Extend this function periodically with period $16$ in each variable. With $\kappa=2\pi/16$, let $c_{\vec k}$, $\vec k=(k_2,\ldots,k_m)\in\Z^{m-1}$, be its Fourier coefficients.
Choose $\eta\in C_c^\infty((1/8,8))$ equal to one on $[1/4,5]$, and use $a_i(u)=\eta(\sigma_i u)$ in the logarithmically modulated integrals $G_{k,a_i}$ defined in \eqref{log:integral}, with function $g_i$ in place of $g$. Write $G_{i,k}(s)=G_{k,a_i}(s,\rho_i)$.
\begin{lemma}[Fourier representation of the off-support kernel]\label{off:fourier}
Let the signs, scales, and functions satisfy the conditions above, with $s\in J$ and $x\in Q_J$. Then
\begin{equation}\label{multi:coeff}
 \sum_{\vec k}|c_{\vec k}|^2\lesssim_m A_{\vec h}^2.
\end{equation}
The contribution of these scales and signs to the integral in the companion variables is
\begin{equation}\label{multi:series}
 |x-s|^{-m}\prod_{i=2}^m\sqrt{\rho_i}
 \sum_{\vec k}c_{\vec k}\,e^{-i\kappa(\sum_{i=2}^m k_i)\log(|x-s|/R_J)}\prod_{i=2}^mG_{i,k_i}(s).
\end{equation}
For an amplitude $a\in C_c^\infty(\R\setminus\{0\})$ supported in one of the fixed compact half-line intervals used above, the logarithmic convolution integral \eqref{log:integral} also satisfies
\begin{equation}\label{multi:packet}
 \sum_k|G_{k,a}(s,\rho)|^2\lesssim_a\int_{|t-s|\le8\rho}|g(t)|^2\dd t.
\end{equation}
The series in \eqref{multi:series} converges absolutely for locally square-integrable companion functions.
\end{lemma}

To estimate the $s$-derivative of \eqref{multi:series}, for each $\vec k$ choose the least index $i\in\{2,\ldots,m\}$ satisfying
\[
 \frac{n_{k_i}}{\tau_i}=\max_{2\le l\le m}\frac{n_{k_l}}{\tau_l}\quad\text{and}\quad n_k=1+|k|.
\]
This defines the partition $(\mathcal K_i)_{i=2}^m$, independent of $J$. For a finite set $\mathcal K\subseteq\mathcal K_i$, denote by $L_{\mathcal K}(s,x)$ the expression in \eqref{multi:series} restricted to $\mathcal K$. Set $B_{J,\mathcal K}(x)=\one_{Q_J}(x)\int_J b_J(s)L_{\mathcal K}(s,x)\dd s$.

For any finite array $d_{\vec k}$ and sequences $z_{l,k}$, Cauchy--Schwarz on each set $\sum_{l=2}^m k_l=n$ gives
\begin{align}\label{multi:fiber}
 &\sum_{n\in\Z}\left|\sum_{\substack{\vec k\in\mathcal K\\\sum_{l=2}^m k_l=n}}d_{\vec k}\prod_{l=2}^m z_{l,k_l}\right|^2\notag\\
 &\qquad\le\left(\prod_{\substack{2\le l\le m\\l\ne i}}\sum_{k\in\Z}|z_{l,k}|^2\right)
       \sum_{\vec k\in\mathcal K}|d_{\vec k}|^2|z_{i,k_i}|^2.
\end{align}

\subsection{\texorpdfstring{Proof of \eqref{multi:quadratic-local-est}}{Proof of (2.6)}}\label{subsec:localquadratic}
\begin{proof}[Proof of \eqref{multi:quadratic-local-est}]
Apply \Lemref{off:fourier} to each set of signs and ratio scales. The grouping inequality \eqref{multi:fiber} leaves one square sum, to which we apply \eqref{single:sample} after using $\int_J b_J=0$. The remaining sums in the scale variables will be geometric. The target distance decay is $2^{-j/2}$. Assume $\norm\Omega_\infty=1$, as above. Fix the signs and the indices $h_2,\ldots,h_m$ in \eqref{multi:series}. Let $w(h)=2^{h/2}$ for $h\le0$ and $w(h)=2^h$ for $h>0$. For every $s\in J$ and each of the smooth amplitudes $a_l,a_l',a_l/u$ in the expansion \eqref{multi:series}, \eqref{multi:packet} and the assumption at $x_J$ imply
\begin{align}\label{multi:local-packets}
 \sum_k|G_{k,a}(s,\rho_l)|^2
 &\lesssim\int_{|t-s|\le8\rho_l}|g_l(t)|^2\dd t\notag\\
 &\lesssim \max(R_J,\rho_l) A_l^2.
\end{align}
The integration interval is contained in an interval centered at $x_J$ of length at most $C\max(R_J,\rho_l)$, since $|x_J-c_J|<2R_J$. In particular,
\[
 \sqrt{\rho_l}\left(\sum_k|G_{k,a}(s,\rho_l)|^2\right)^{1/2}\lesssim R_J w(h_l) A_l.
\]
We apply \eqref{multi:local-packets} and its displayed consequence to every position except $i$. Write $D_i=\prod_{l\ne i,\ l\ge2}w(h_l)A_l$. Fix a finite set $\mathcal K\subseteq\mathcal K_i$. If $N_i\ge1$, apply \eqref{multi:fiber} and Parseval with the local norms in \eqref{multi:local-packets}. Set
\[
 P_{J,k}=\sum_{a\in\{a_i,a_i',a_i/u\}}\sup_{s\in J}|G_{k,a}(s,\rho_i)|^2.
\]
For fixed $s\in J$, write $z=\log(|x-s|/R_J)$. On $Q_J$, $|\mathrm dx/\mathrm dz|=R_Je^z\eqsim R_J$, and $z$ ranges over a fixed bounded interval inside $(-8,8)$. For any finite array $(a_n)$,
\[
 \int_{Q_J}\left|\sum_n a_ne^{-in\kappa z}\right|\dd x
 \lesssim R_J\left(\int_{-8}^8\left|\sum_n a_ne^{-in\kappa z}\right|^2\dd z\right)^{1/2}
 \lesssim R_J\left(\sum_n|a_n|^2\right)^{1/2}.
\]
Use this with the coefficients grouped by $n=\sum_{l=2}^m k_l$. By \eqref{multi:fiber}, their square sum is bounded by the product of the local square sums in the unselected positions and the weighted square sum in position $i$. For the derivative,
\begin{align*}
 \partial_sG_{l,k}(s)&=-\rho_l^{-1}\big(G_{k,a_l'}(s,\rho_l)+ik\kappa G_{k,a_l/u}(s,\rho_l)\big),\\
 \frac{n_{k_l}}{\rho_l}&\le\frac{n_{k_i}}{\ell_J\tau_i},\qquad
 \frac{1+|\sum_{l=2}^m k_l|}{R_J}\lesssim_m\frac{n_{k_i}}{\ell_J\tau_i}.
\end{align*}
Here $a_l/u$ denotes the smooth amplitude $u\mapsto a_l(u)/u$. Both the derivatives of $G_{l,k}$ in \eqref{log:integral} and the derivative of the phase in \eqref{multi:series} are controlled by the selected normalized frequency $n_{k_i}/(\ell_J\tau_i)$. Applying \eqref{multi:fiber} to each derivative term gives
\begin{align}
 \int_{Q_J}|L_{\mathcal K}(s,x)|\dd x&\lesssim_m D_i\frac{\sqrt{\rho_i}}{R_J}
 \left(\sum_{\vec k\in\mathcal K}|c_{\vec k}|^2 P_{J,k_i}\right)^{1/2},\label{off:size}\\
 \int_{Q_J}|\partial_s L_{\mathcal K}(s,x)|\dd x&\lesssim_m D_i\frac{\sqrt{\rho_i}}{R_J\ell_J\tau_i}
 \left(\sum_{\vec k\in\mathcal K}|c_{\vec k}|^2 n_{k_i}^2P_{J,k_i}\right)^{1/2}.\label{off:derivative}
\end{align}

Write $d_k=\min(1,n_k/\tau_i)$ and split
\[
 \mathcal K^+=\{\vec k\in\mathcal K:n_{k_i}>\tau_i\},\qquad
 \mathcal K^-=\{\vec k\in\mathcal K:n_{k_i}\le\tau_i\}.
\]
For $\mathcal K^+$ use \eqref{off:size}. For $\mathcal K^-$, the cancellation condition \eqref{multi:bad} and \eqref{off:derivative} give
\begin{align*}
 B_{J,\mathcal K^-}(x)
 &=\one_{Q_J}(x)\int_J b_J(s)\int_{c_J}^{s}\partial_u L_{\mathcal K^-}(u,x)\dd u\dd s,\\
 \norm{B_{J,\mathcal K^-}}_1
 &\le\ell_J\norm{b_J}_1\sup_{s\in J}\int_{Q_J}|\partial_s L_{\mathcal K^-}(s,x)|\dd x.
\end{align*}
For the derivative bound only the modes with $n_{k_i}\le\tau_i$ are used. Thus the loss $n_{k_i}/\tau_i$ is at most one. Combining \eqref{off:size} for $\mathcal K^+$ with \eqref{off:derivative} and \eqref{multi:bad} for $\mathcal K^-$ yields
\[
 \norm{B_{J,\mathcal K}}_1\lesssim_m D_i\norm{b_J}_1\frac{\sqrt{\rho_i}}{R_J}
 \left(\sum_{\vec k\in\mathcal K}|c_{\vec k}|^2d_{k_i}^2P_{J,k_i}\right)^{1/2}.
\]

Since $\sum_J\norm{b_J}_1\le4\alpha\Lambda$ and $\norm{b_J}_1\rho_i/R_J^2\le4\alpha N_i/r^2$, Cauchy--Schwarz in $J$ and \Lemref{single:sampling} give
\begin{align*}
 \sum_J\norm{B_{J,\mathcal K}}_1
 &\lesssim_m D_i\alpha\sqrt\Lambda\frac{\sqrt{N_i}}r
 \left(\sum_{\vec k\in\mathcal K}|c_{\vec k}|^2d_{k_i}^2\sum_JP_{J,k_i}\right)^{1/2}\\
 &\lesssim_m D_i\alpha\sqrt\Lambda\norm{g_i}_2\frac{\sqrt{N_i}}r
 \left(\sum_{\vec k\in\mathcal K}|c_{\vec k}|^2d_{k_i}^2(1+N_i/n_{k_i})\right)^{1/2}\\
 &\lesssim_m D_i A_{\vec h}\alpha\sqrt\Lambda\norm{g_i}_2\frac{\sqrt{N_i}}r\sqrt{1+N_i/\tau_i}.
\end{align*}
The last line follows from \eqref{multi:coeff} and the elementary inequality below for $n,\tau>0$ and $N>0$:
\begin{equation}\label{sampling:compensation}
 \min(1,n/\tau)^2(1+N/n)
 =\begin{cases}
 (n/\tau)^2+Nn/\tau^2,&n\le\tau,\\
 1+N/n,&n>\tau
 \end{cases}
 \le1+N/\tau.
\end{equation}
Thus \eqref{sampling:compensation} bounds the product of the squared cancellation factor $d_k^2$ and the sampling factor $1+N_i/n_k$ in \eqref{single:sample}. The right side is independent of the Fourier mode. It remains to express it in terms of the spatial scales. Since $N_i=r2^{h_i}$ and $\tau_i=\min(r,N_i)$,
\begin{align*}
 \frac{\sqrt{N_i}}r\sqrt{1+N_i/\tau_i}
 &=r^{-1/2}2^{h_i/2}\sqrt{1+2^{\max(0,h_i)}}\\
 &\lesssim r^{-1/2}w(h_i).
\end{align*}
The factor $r^{-1/2}=2^{-j/2}$ is the distance decay in \eqref{multi:quadratic-local-est}. The remaining scale factor $w(h_i)$ is paired with the Fourier coefficient bound in \eqref{multi:coeff}. It remains to treat $\rho_i<\ell_J$ before summing the scales $h_l$ in \eqref{multi:series}.

If $N_i<1$, then $\rho_i<\ell_J$ and the integrand defining $G_{i,k}(s)$ in \eqref{log:integral} is supported in a fixed dilation of $J$. In particular,
\[
 \sup_{s\in J}\sum_k|G_{i,k}(s)|^2
 \lesssim\int_{17J}|g_i(t)|^2\dd t
 \lesssim\ell_J\inf_J M(|g_i|^2).
\]
For all $l\ne i$ use \eqref{multi:local-packets}. Cauchy--Schwarz in the entire coefficient array, followed by integration over $Q_J$, gives
\[
 \sum_J\norm{B_{J,\mathcal K}}_1\lesssim_m D_i A_{\vec h}\frac{\sqrt{N_i}}r
 \sum_J\norm{b_J}_1\inf_J(M(|g_i|^2))^{1/2}.
\]
Disjointness of $J$, \eqref{multi:bad}, and the weak $L^2$ bound for $(M(|g_i|^2))^{1/2}$ give
\[
 \sum_J\norm{b_J}_1\inf_J(M(|g_i|^2))^{1/2}
 \lesssim\alpha\int_{\bigcup_J J}(M(|g_i|^2))^{1/2}\lesssim\alpha\sqrt\Lambda\norm{g_i}_2.
\]
This again yields $C_m D_i A_{\vec h}r^{-1/2}w(h_i)\alpha\sqrt\Lambda\norm{g_i}_2$.

In both cases the coefficient of $r^{-1/2}\alpha\sqrt\Lambda\norm{g_i}_2\prod_{l\ne i,\ l\ge2}A_l$ is bounded by $C_m A_{\vec h}\prod_{l=2}^m w(h_l)$. The sum of these coefficients is finite. Indeed, for each integer $H_0\ge0$,
\[
 \sum_{h\le H_0}w(h)=\sum_{h\le0}2^{h/2}+\sum_{1\le h\le H_0}2^h\lesssim 2^{H_0}.
\]
Grouping the scale vectors by $H_0=\max(0,h_2,\ldots,h_m)$ gives
\begin{align*}
 \sum_{\vec h\in\Z^{m-1}} A_{\vec h}\prod_{l=2}^m w(h_l)
 &\le\sum_{H_0\ge0}2^{-mH_0}\left(\sum_{h\le H_0}w(h)\right)^{m-1}\\
 &\lesssim_m\sum_{H_0\ge0}2^{-H_0}<\infty.
\end{align*}
For fixed scales and signs, \eqref{multi:coeff} and \eqref{multi:packet} give the absolute convergence of \eqref{multi:series}, uniformly dominated for $s\in J$ by the product of the corresponding local $L^2$ norms. Dominated convergence against $b_J$ and Fatou's lemma therefore give the same estimate for all modes. For $x\in E_{J,j}$, absolute convergence follows from the annular bound
\[
 \int_{\R^{m-1}}|K_\Omega(x-s,x-t_2,\ldots,x-t_m)|\prod_{i=2}^m|g_i(t_i)|\dd\vec t
 \lesssim_m\norm\Omega_\infty |x-s|^{-(m+1)/2}\prod_{i=2}^m\norm{g_i}_2.
\]
The partitions in the ratio variables are nonnegative. Hence their integral sums converge by absolute integrability. Summing the estimates over the signs, the selected positions, and the scale vectors gives
\begin{align*}
 \sum_J\int_{E_{J,j}}|T_\Omega(b_J,\vec g)|\dd x
 &\lesssim_m 2^{-j/2}\norm\Omega_\infty\alpha\sqrt\Lambda
 \sum_{i=2}^m\norm{g_i}_2\prod_{l\ne i,\ l\ge2}A_l,
\end{align*}
by the preceding geometric sum. This is \eqref{multi:quadratic-local-est}.
\end{proof}

\subsection{Proofs of the auxiliary Fourier and sampling estimates}
\begin{proof}[Proof of \Lemref{off:fourier}]
Parseval and $|a_{\sigma_0}(\vec v)|\lesssim_m(1+\max_i|v_i|)^{-m}$ give \eqref{multi:coeff}. The coefficients depend only on the signs and $\vec h$, not on $J$.
Indeed, the logarithmic variables of the Fourier series are $\log|(t_i-s)/\rho_i|-\log(|x-s|/R_J)$ and belong to $(-8,8)$ on the support of $a_i((t_i-s)/\rho_i)$. On the support of the original cutoffs in the ratio variables these amplitudes equal one. The Fourier series in $L^2$ may be paired with the product of the transformed functions in the remaining variables. To prove \eqref{multi:packet}, on the chosen half-line write $t=s+\sigma\rho e^z$. Then
\[
 G_{k,a}(s,\rho)\coloneqq\int_{-8}^8 \rho^{1/2}g(s+\sigma\rho e^z)a(\sigma e^z)e^z e^{ik\kappa z}\dd z.
\]
Parseval on the interval of length $16$ bounds the square sum by a constant times $\int |g(s+\sigma\rho e^z)|^2\rho e^{2z}|a(\sigma e^z)|^2\dd z$, which is bounded by the right side of \eqref{multi:packet}. For bounded $g$, the right side is at most $C\rho\norm g_\infty^2$. For locally square-integrable $g_i$, all the square sums are finite. In particular,
\[
 \sum_{\vec k}|c_{\vec k}|\prod_{i=2}^m|G_{i,k_i}(s)|
 \le\left(\sum_{\vec k}|c_{\vec k}|^2\right)^{1/2}\prod_{i=2}^m\left(\sum_{k_i}|G_{i,k_i}(s)|^2\right)^{1/2}<\infty.
\]
This proves the absolute convergence in \eqref{multi:series}.

\end{proof}

\begin{proof}[Proof of \Lemref{single:sampling}]
The goal is the factor $1+N/n_k$ in \eqref{single:sample}. We first remove the mean of the oscillating kernel, so its Fourier transform vanishes at zero. The mean-zero part satisfies the dyadic square estimate \eqref{single:dyadfourier}, of order $n_k^{-1}$. Combining the two Plancherel estimates in \eqref{single:energy} transfers the gain to intervals of different lengths.

For $k=0$, the support of $a$ and $N\ge1$ give $\sup_{s\in J}|G_{0,a}(s,\rho_J)|\lesssim_a\rho_J^{1/2}\inf_J Mg$. Disjointness of $J$ yields
\[
 \sum_J\sup_J|G_{0,a}|^2\lesssim_a N\sum_J\int_J(Mg)^2\lesssim_a N\norm g_2^2.
\]

Let $n=|k|\ge1$. Choose $\chi\in C_c^\infty(\R\setminus\{0\})$ of integral one and set
\[
 \phi_k(v)=a(v)e^{ik\kappa\log|v|},\qquad \mu_k=\int\phi_k,\qquad\text{and}\qquad\psi_k=\phi_k-\mu_k\chi.
\]
The mean-zero correction gives $\widehat\psi_k(0)=0$, which is needed to sum the small relative frequencies. The phase $\varphi(v)=k\kappa\log|v|-2\pi\zeta v$ satisfies
\[
 \varphi'(v)=k\kappa/v-2\pi\zeta,\qquad |\varphi''(v)|=|k|\kappa/v^2\eqsim_a n
\]
on each half of the support of $a$. The second derivative estimate gives $|\widehat\phi_k(\zeta)|\lesssim_a n^{-1/2}$ uniformly in $\zeta$. For fixed $0<c<C$ depending on the support, integration by parts gives, for every $A\ge1$,
\begin{align*}
 |\widehat\phi_k(\zeta)|+|\widehat\phi_k'(\zeta)|&\lesssim_{a,A}n^{-A} && (|\zeta|\le cn),\\
 |\widehat\phi_k(\zeta)|&\lesssim_{a,A}|\zeta|^{-A} && (|\zeta|\ge Cn).
\end{align*}
As $|\mu_k|\lesssim_A n^{-A}$ and $\widehat\psi_k(0)=0$, the corrected multiplier satisfies
\[
 |\widehat\psi_k(\zeta)|\lesssim_{a,A}
 \begin{cases}n^{-A}\min(1,|\zeta|),&|\zeta|\le cn,\\ n^{-1/2},&cn<|\zeta|<Cn,\\ |\zeta|^{-A},&|\zeta|\ge Cn.\end{cases}
\]
For $\xi\ne0$, set $u_\rho=|\rho\xi|$ on the dyadic progression. The estimates above give
\begin{align*}
 \sum_{u_\rho\le cn}(1+u_\rho^2/n^2)|\widehat\psi_k(\rho\xi)|^2
 &\lesssim_A n^{-2A}(1+\log(e+n)),\\
 \sum_{cn<u_\rho<Cn}(1+u_\rho^2/n^2)|\widehat\psi_k(\rho\xi)|^2&\lesssim n^{-1},\\
 \sum_{u_\rho\ge Cn}(1+u_\rho^2/n^2)|\widehat\psi_k(\rho\xi)|^2&\lesssim_A n^{-2A}.
\end{align*}
For the small scales, the factor $\min(1,u_\rho)$ gives a geometric series when $u_\rho\le1$. There are $O(1+\log(e+n))$ dyadic scales with $1<u_\rho\le cn$. The middle range has boundedly many scales, and the last range is geometric. Taking $A\ge3$ gives
\begin{equation}\label{single:dyadfourier}
 \sup_{\xi\in\R}\sum_{\rho\in N2^{\Z}}
 (1+|\rho\xi|^2/n^2)|\widehat\psi_k(\rho\xi)|^2\lesssim_a n^{-1}.
\end{equation}
For $\xi=0$ every summand is zero.

Let $H_\rho(s)=\rho^{-1/2}\int g(t)\psi_k((t-s)/\rho)\dd t$. For $\ell_J=\rho/N$, average the fundamental theorem of calculus for $|H_\rho|^2$ over a starting point of $J$. This gives
\begin{align*}
 \sup_J|H_\rho|^2&\le\ell_J^{-1}\int_J|H_\rho|^2+2\int_J|H_\rho||H_\rho'|,\\
 \sum_{J:\ell_J=\rho/N}\sup_J|H_\rho|^2&\le (N/\rho)\norm{H_\rho}_2^2+2\norm{H_\rho}_2\norm{H_\rho'}_2.
\end{align*}
Since $\widehat H_\rho(\xi)=\rho^{1/2}\widehat\psi_k(-\rho\xi)\widehat g(\xi)$, Plancherel gives
\begin{align*}
 \sum_\rho\rho^{-1}\norm{H_\rho}_2^2
 &=\int|\widehat g(\xi)|^2\sum_\rho|\widehat\psi_k(-\rho\xi)|^2\dd\xi,\\
 \sum_\rho\rho\norm{H_\rho'}_2^2
 &=4\pi^2\int|\widehat g(\xi)|^2\sum_\rho|\rho\xi|^2|\widehat\psi_k(-\rho\xi)|^2\dd\xi.
\end{align*}
Apply \eqref{single:dyadfourier} to obtain
\begin{align}
 \sum_\rho \rho^{-1}\norm{H_\rho}_2^2&\lesssim n^{-1}\norm g_2^2,\notag\\
 \sum_\rho \rho\norm{H_\rho'}_2^2&\lesssim n\norm g_2^2.\label{single:energy}
\end{align}
Summing the interval estimates and applying Cauchy--Schwarz with the two weights in \eqref{single:energy}, we obtain
\begin{align*}
 \sum_J\sup_J|H_{\rho_J}|^2&\le N\sum_\rho\rho^{-1}\norm{H_\rho}_2^2
 +2\Big(\sum_\rho\rho^{-1}\norm{H_\rho}_2^2\Big)^{1/2}
 \Big(\sum_\rho\rho\norm{H_\rho'}_2^2\Big)^{1/2}\\
 &\lesssim (N/n+1)\norm g_2^2.
\end{align*}
The removed mean is controlled by the zero-mode argument, with $\chi$ in place of $a$. Since $|\mu_k|\lesssim_a n^{-1}$,
\[
 |\mu_k|^2N\norm{Mg}_2^2\lesssim_a (N/n)\norm g_2^2.
\]
Adding the two contributions and using $n_k=1+n\eqsim n$ proves \eqref{single:sample}.
\end{proof}

\begin{proof}[Proof of \eqref{multi:fiber}]
For fixed $n$, the remaining indices determine $k_i=n-\sum_{l\ne i}k_l$. Cauchy--Schwarz gives
\[
 \sum_{\substack{\vec k\in\mathcal K\\\sum_l k_l=n}}\prod_{l\ne i}|z_{l,k_l}|^2
 \le\prod_{l\ne i}\sum_{k\in\Z}|z_{l,k}|^2.
\]
Summation in $n$ of the other squared factor gives \eqref{multi:fiber}.
\end{proof}

\section{\texorpdfstring{Proof of \Propref{multi:bad-distribution}}{Proof of Proposition 2.3}}\label{sec:distribution}\label{subsec:distribution-proof}
For \Propref{multi:bad-distribution}, we use the truncation estimates \eqref{multi:compare}--\eqref{multi:boundary} and the restricted integral estimate \eqref{multi:deep-restricted}. Throughout this section $d=1$. Under the assumptions of \Propref{multi:bad-distribution}, set
\[
 S=\sum_{i=2}^m1/p_i,\quad p=(1+S)^{-1},\quad E_0=\bigcup_J4J,\quad F=\bigcup_{\substack{2\le i\le m\\p_i<\infty}}\{M(|g_i|^{p_i})>1\}.
\]
The bad functions $b=\sum_J b_J$ and their off-support sum $\mathcal B$ are defined in \Subsecref{subsec:preliminary-estimates}. In particular, $\norm b_1\le4$ and $|E_0|\le4$.
\begin{lemma}[Comparison of truncations]\label{bad:compare:lemma}
Let $1<p_i\le\infty$ for $2\le i\le m$, $f\in L^1(\R)$, and $g_i\in L^{p_i}(\R)$. Assume $\Omega\in L^\infty(\Sph^{m-1})$. Then for every $\epsilon>0$,
\begin{equation}\label{multi:absolute}
 \int_{|\vec y|>\epsilon}|K_\Omega(\vec y)f(x-y_1)\prod_{i=2}^m g_i(x-y_i)|\dd\vec y
 \lesssim_{m,\vec p}\norm\Omega_\infty\epsilon^{-1-S}\norm f_1\prod_{i=2}^m\norm{g_i}_{p_i}.
\end{equation}
The two truncations in \Subsecref{subsec:preliminary-estimates} satisfy
\begin{equation}\label{multi:compare}
 \sup_{\epsilon>0}|T_\epsilon(f,\vec g)-U_\epsilon(f,\vec g)|\lesssim_m\norm\Omega_\infty Mf\prod_{i=2}^m Mg_i.
\end{equation}
Under the normalized assumptions of \Propref{multi:bad-distribution}, for almost every $x\notin E_0$,
\begin{equation}\label{multi:boundary}
 U^*(b,\vec g)(x)\le\mathcal B(x)+C_m\prod_{i=2}^m Mg_i(x).
\end{equation}
\end{lemma}
\begin{lemma}[Restricted integrals of the bad functions]\label{bad:restricted:lemma}
Under the assumptions of \Propref{multi:bad-distribution}, let $E\subseteq F^c$ have finite measure and $j\ge1$. Then
\begin{equation}\label{multi:deep-restricted}
 \sum_J\int_{E\cap E_{J,j}}|T_\Omega(b_J,\vec g)(x)|\dd x\lesssim_{m,\vec p}2^{-j\delta}(1+|E|^{1/2}),
\end{equation}
where
\begin{equation}\label{multi:delta}
 \delta=\frac1{4m}\min\big(\{1\}\cup\{p_i-1:2\le i\le m,\ p_i<2\}\big)>0.
\end{equation}
\end{lemma}
\begin{proof}[Proof of \Propref{multi:bad-distribution}]
We apply \eqref{multi:deep-restricted} to the bad-function integrals. The weak maximal theorem gives $|F|\lesssim_m1$.
For $f$ normalized by $\norm{f}_{L^1(\R)}\le1$ and $\norm{g_i}_{p_i}\le1$, the product in \eqref{multi:compare} has the following distribution estimate. Since $p(1+S)=1$,
\begin{align*}
 \left\{Mf\prod_{i=2}^m Mg_i>\lambda\right\}
 &\subseteq\{Mf>\lambda^p\}\cup\bigcup_{\substack{2\le i\le m\\p_i<\infty}}\{Mg_i>\lambda^{p/p_i}\},\\
 \left|\left\{Mf\prod_{i=2}^m Mg_i>\lambda\right\}\right|&\lesssim_{m,\vec p}\lambda^{-p}.
\end{align*}
Since $\norm b_1\le4$, the displayed distribution estimate applied to $b/4$ bounds the level sets of the maximal-function term in \eqref{multi:compare} at every fixed positive height.

For $S>0$, H\"older's inequality gives $\norm{\prod_{i=2}^m Mg_i}_{1/S}\lesssim1$. For $S=0$, the product is bounded by one. This term has a level set of bounded measure at every fixed positive height if $S>0$, and is bounded by a dimensional constant if $S=0$.

For every measurable $E\subseteq F^c$ of finite measure, summing \eqref{multi:deep-restricted} in $j$ gives
\[
 \int_E\mathcal B(x)\dd x\lesssim_{m,\vec p}1+|E|^{1/2}.
\]
Take $E=(\{\mathcal B>1\}\setminus F)\cap[-L,L]$. Then $|E|\lesssim_{m,\vec p}1+|E|^{1/2}$.
For $|E|\ge1$, divide by $|E|^{1/2}$ to obtain $|E|^{1/2}\lesssim_{m,\vec p}1$. The same bound holds when $|E|<1$. Hence $|E|\lesssim_{m,\vec p}1$, uniformly in $L$. Let $L\uparrow\infty$ and use $|F|\lesssim_m1$ to obtain $|\{\mathcal B>1\}|\lesssim_{m,\vec p}1$.

By \eqref{multi:compare}, \eqref{multi:boundary}, and $|E_0|\le4$, for sufficiently large $C_{m,\vec p}$,
\begin{align*}
 |\{T^{*}(b,\vec g)>C_{m,\vec p}\}|&\lesssim_{m,\vec p}1,\\
 |\{T_\Omega^{**}(b,\vec g)>2C_{m,\vec p}\}|&\lesssim_{m,\vec p}1.
\end{align*}
The second line uses the pointwise comparison $T_\Omega^{**}\le2T^{*}$ from \Subsecref{subsec:background}. For a countable family, $\sum_J\norm{b_J}_1\le4$. Hence \eqref{multi:absolute} gives convergence of the truncated integrals of finite subfamilies. Fatou's lemma for rational truncations gives the same bound for the whole family.
\end{proof}

\subsection{Proof of the truncation comparison}
\begin{proof}[Proof of \Lemref{bad:compare:lemma}]
Indeed, with $D_k=2^k\epsilon$, the absolute integral is bounded by
\begin{align*}
 &C_m\norm\Omega_\infty\sum_{k\ge0}D_k^{-m}\norm{f}_{L^1(\R)}\prod_{i=2}^m\int_{|y_i|\le2D_k}|g_i(x-y_i)|\dd y_i\\
 &\quad\lesssim_{m,\vec p}\norm\Omega_\infty\norm{f}_{L^1(\R)}\prod_{i=2}^m\norm{g_i}_{p_i}\sum_{k\ge0}D_k^{-1-S}.
\end{align*}
The summable bound also gives continuity in positive truncation radii by dominated convergence.

On the difference of the two regions, $|y_1|\le\epsilon$ and $|\vec y|>\epsilon$. Integrating $f$ over $|y_1|\le\epsilon$ and the companion variables over $|y_i|\le2^{k+1}\epsilon$ gives
\[
 \sup_{\epsilon>0}|T_\epsilon(f,\vec g)-U_\epsilon(f,\vec g)|\lesssim_m\norm\Omega_\infty Mf\prod_{i=2}^m Mg_i.
\]
The annular bound in \eqref{multi:compare} follows from
\[
 \sum_{k\ge0}(2^k\epsilon)^{-m}\epsilon(2^k\epsilon)^{m-1}=\sum_{k\ge0}2^{-k}=2.
\]
For $E_0=\bigcup_J4J$ and $x\notin E_0$, a partially retained bad interval meets one of the two points $x\pm\epsilon$. There are at most two such intervals, and $\epsilon\ge3\ell_J/2$ for each of them. The absolute integral on its retained portion is bounded by
\[
 C_m\norm{b_J}_1\epsilon^{-1}\prod_{i=2}^m Mg_i(x)
 \lesssim_m\prod_{i=2}^m Mg_i(x),
\]
by summing the absolute kernel over dyadic annuli in the remaining variables. Every complete interval contributes its ordinary off-support integral. Using \eqref{multi:absolute} to integrate the countable sum at each radius, we obtain
\[
 U^{*}(b,\vec g)(x)\le\mathcal B(x)+C_m\prod_{i=2}^m Mg_i(x).
\]
\end{proof}
\subsection{Proof of the restricted integral estimate}
\begin{proof}[Proof of \Lemref{bad:restricted:lemma}]
It suffices first to consider a finite family of bad intervals. The case $|E|=0$ is immediate. The proof of \eqref{multi:deep-restricted} reduces to the quadratic estimate \eqref{multi:quadratic-local-est} by truncating the companion functions in size and then restricting them to one common set.
On $F^c$ we have $Mg_i\le1$. Fix $E\subseteq F^c$ of finite positive measure. For $j\ge1$, let $r=2^j$, $R_J=r\ell_J$, and $H=r^{1/(4m)}$. Write $s=x-y_1$ and $t_i=x-y_i$ for $2\le i\le m$. For $x\in E\cap E_{J,j}$, integration over annuli centered at $x$ gives
\begin{equation}\label{multi:goodset-size}
 |T_\Omega(b_J,\vec g)(x)|\lesssim_m\frac{\norm{b_J}_1}{R_J}.
\end{equation}
Indeed, for $s\in J$ and $x\in E\cap E_{J,j}$, we have $|x-s|\eqsim R_J$. Hence
\begin{align*}
 \int_{\R^{m-1}}|K_\Omega(x-s,x-t_2,\ldots,x-t_m)|\prod_{i=2}^m|g_i(t_i)|\dd\vec t
 &\lesssim_m \sum_{k\ge0}(2^kR_J)^{-m}\prod_{i=2}^m\int_{|t-x|\le C2^kR_J}|g_i(t)|\dd t\\
 &\lesssim_m R_J^{-1}\sum_{k\ge0}2^{-k}\prod_{i=2}^m Mg_i(x)\lesssim_m R_J^{-1}.
\end{align*}
If one variable satisfies $|t_i-c_J|>HR_J$ and $H\ge4$, then $|t_i-x|>(H-2)R_J\ge HR_J/2$. Thus the sum starts at $2^k\gtrsim H$. For $1\le H<4$ use the full sum. With $D_{J,H}=\{\vec t:\max_{i\ge2}|t_i-c_J|>HR_J\}$, the two bounds give
\begin{equation}\label{multi:tail}
 \int_{D_{J,H}}|K_\Omega(x-s,x-t_2,\ldots,x-t_m)|\prod_{i=2}^m|g_i(t_i)|\dd\vec t\lesssim_m(HR_J)^{-1}.
\end{equation}
Integrating the full size bound against $|b_J(s)|$ gives \eqref{multi:goodset-size}.

For $2\le i\le m$, set
\[
 g_{i,H}=\begin{cases}
 g_i\one_{\{|g_i|\le H\}},&1<p_i<2,\\
 g_i,&2\le p_i\le\infty.
 \end{cases}
\]
The cutoff height $H$ balances the error in \eqref{multi:amp-error} against the bound obtained from \eqref{multi:quadratic-local-est}. For $x\in F^c$ and $1<p_i<2$, we have
\begin{align}
 M(g_i-g_{i,H})(x)&\le H^{1-p_i}M(|g_i|^{p_i})(x)\le H^{1-p_i},\label{multi:largeamp}\\
 M(|g_{i,H}|^2)(x)&\le H^{2-p_i}M(|g_i|^{p_i})(x)\le H^2.\label{multi:smallamp}
\end{align}
For $2\le p_i\le\infty$, on $F^c$,
\[
 M(|g_{i,H}|^2)\le
 \begin{cases}
 [M(|g_i|^{p_i})]^{2/p_i},&p_i<\infty,\\
 \norm{g_i}_\infty^2,&p_i=\infty
 \end{cases}
 \le1.
\]
Together with \eqref{multi:smallamp}, this gives $M(|g_{i,H}|^2)\le H^2$ for every $2\le i\le m$. By multilinearity, the difference of the two integrals is a sum of terms with a factor $g_i-g_{i,H}$. In the annulus estimate leading to \eqref{multi:goodset-size}, this factor gains $H^{1-p_i}$. Since $|E_{J,j}|=2R_J$,
\begin{equation}\label{multi:amp-error}
 \sum_J\int_{E\cap E_{J,j}}|T_\Omega(b_J,\vec g)-T_\Omega(b_J,(g_{i,H})_{i=2}^m)|\dd x
 \lesssim_m\Lambda\sum_{i:p_i<2}H^{1-p_i}.
\end{equation}
Every power $1-p_i$ in \eqref{multi:amp-error} is negative.

If $|E\cap E_{J,j}|<R_J/H$, then \eqref{multi:goodset-size} gives
\[
 \int_{E\cap E_{J,j}}|T_\Omega(b_J,\vec g)|\lesssim_m\frac{\norm{b_J}_1}{R_J}|E\cap E_{J,j}|
 \lesssim_m H^{-1}\ell_J.
\]
Summing over these intervals costs $C_mH^{-1}\Lambda$. For the remaining intervals, $|E\cap E_{J,j}|\ge R_J/H$. Set $V_H=\{t:M\one_E(t)>1/(12H^2)\},\qquad h_i=g_{i,H}\one_{V_H}$.
The weak maximal theorem gives $|V_H|\lesssim H^2|E|$. If $|t-c_J|\le HR_J$, then
\begin{align*}
 E_{J,j}&\subseteq[t-(H+2)R_J,t+(H+2)R_J],\\
 M\one_E(t)&\ge\frac{|E\cap E_{J,j}|}{2(H+2)R_J}\ge\frac1{2H(H+2)}\ge\frac1{6H^2}.
\end{align*}
Thus the interval $|t-c_J|\le HR_J$ is contained in $V_H$. The difference $g_{i,H}-h_i$ is supported outside that interval. Using \eqref{multi:tail} and the telescoping identity in the remaining factors gives
\[
 \sum_J\int_{E\cap E_{J,j}}|T_\Omega(b_J,(g_{i,H})_{i=2}^m)-T_\Omega(b_J,\vec h)|\lesssim_m H^{-1}\Lambda,
\]
where the sum is over the retained intervals.

For each retained $J$, choose $x_J\in E\cap E_{J,j}\subseteq F^c$. By \eqref{multi:smallamp}, $(M(|h_i|^2)(x_J))^{1/2}\le H\qquad(2\le i\le m)$.
Using $|V_H|\lesssim H^2|E|$ and $\norm{g_i}_{p_i}\le1$, we obtain
\begin{align*}
 \norm{h_i}_2&\le H^{1-p_i/2}\norm{g_i}_{p_i}^{p_i/2}\le H &&(1<p_i<2),\\
 \norm{h_i}_2&\le |V_H|^{1/2-1/p_i}\norm{g_i}_{p_i}
 \lesssim H(1+|E|^{1/2}) &&(2\le p_i\le\infty).
\end{align*}
At $p_i=2$ the second estimate means $\norm{h_i}_2\le1$. Consequently,
\begin{equation}\label{multi:localized-l2}
 \norm{h_i}_2\lesssim H(1+|E|^{1/2})\qquad(2\le i\le m).
\end{equation}
By \Propref{multi:quadratic-local}, with $A_i=H$ and $\Lambda\le1$,
\begin{align*}
 \sum_J\int_{E\cap E_{J,j}}|T_\Omega(b_J,\vec h)|\dd x
 &\lesssim_m r^{-1/2}\sqrt\Lambda\sum_{i=2}^m\norm{h_i}_2 H^{m-2}\\
 &\lesssim_m r^{-1/2}H^{m-1}(1+|E|^{1/2})\\
 &\le r^{-1/4}C_m(1+|E|^{1/2}).
\end{align*}
Combining \eqref{multi:amp-error}, the two localization errors of order $H^{-1}\Lambda$, and the application of \eqref{multi:quadratic-local-est} gives
\begin{align}
 \sum_J\int_{E\cap E_{J,j}}|T_\Omega(b_J,\vec g)(x)|\dd x
 &\lesssim_m\Lambda\left(H^{-1}+\sum_{i:p_i<2}H^{1-p_i}\right)
     +r^{-1/4}(1+|E|^{1/2})\notag\\
 &\lesssim_{m,\vec p}2^{-j\delta}(1+|E|^{1/2}).\notag
\end{align}
with $\delta$ as in \eqref{multi:delta}. This proves \eqref{multi:deep-restricted}. 
The constant is independent of the finite family, so monotone convergence gives \eqref{multi:deep-restricted} for a countable family.
\end{proof}

\medskip
\noindent{\bf Funding }
Not applicable.
\medskip

\noindent{\bf Data Availability} This manuscript has no associated data.

\medskip
\noindent{\bf\Large Declarations}\par
\nopagebreak[4]
\medskip
\nopagebreak[4]

\noindent\textbf{Conflicts of Interest}\space The author declares no conflicts of interest.

\medskip
\noindent{\bf AI disclosure}
During the preparation of this manuscript, the author used ChatGPT and Codex to discuss possible proof strategies, assist in drafting and checking parts of the mathematical arguments, organize references, and improve the clarity and readability of the exposition. The author is responsible for checking the mathematical statements and proofs and for the final content of this manuscript.

\end{document}